\documentclass[11pt,reqno]{amsart}
\usepackage{lmodern}
\usepackage[T1]{fontenc}
\usepackage{textcomp}
\usepackage[utf8]{inputenc}
\usepackage{amstext}
\usepackage{amsthm}
\usepackage{amssymb}
\usepackage[letterpaper]{geometry}
\usepackage[unicode=true,
 bookmarks=true,bookmarksnumbered=false,bookmarksopen=false,
 breaklinks=false,pdfborder={0 0 1},backref=false,colorlinks=false]
 {hyperref}
\hypersetup{pdftitle={Vanishing of the first L2-Betti number and W*-equivalence},
 hidelinks}

\makeatletter
\numberwithin{equation}{section}
\numberwithin{figure}{section}
\newtheoremstyle{mainresultstyle}{}{}{\itshape}{}{\bfseries}{.}{.5em}
  {\thmname{#1}\thmnumber{ #2}\thmnote{ {\normalfont[#3]}}}
\theoremstyle{mainresultstyle}
\newtheorem{mainresult}{Theorem}

\theoremstyle{plain}
\newtheorem{thm}{\protect\theoremname}[section]
\let\c@subsection\c@thm
\theoremstyle{plain}
\newtheorem{prop}[thm]{\protect\propositionname}
\theoremstyle{plain}
\newtheorem{lem}[thm]{\protect\lemmaname}
\theoremstyle{plain}
\newtheorem{cor}[thm]{\protect\corollaryname}
\theoremstyle{remark}
\newtheorem{rem}[thm]{\protect\remarkname}

\@ifundefined{date}{}{\date{}}
\usepackage{fullpage}
\usepackage[expansion=false]{microtype}
\allowdisplaybreaks[1]

\makeatother

\providecommand{\corollaryname}{Corollary}
\providecommand{\lemmaname}{Lemma}
\providecommand{\propositionname}{Proposition}
\providecommand{\remarkname}{Remark}
\providecommand{\theoremname}{Theorem}

\begin{document}
\title[The first $L^{2}$-Betti number and $W^{*}$-equivalence]{Vanishing of the first $L^{2}$-Betti number and $W^{*}$-equivalence}
\date{\today}
\author{Dima Shlyakhtenko}
\address{Department of Mathematics, UCLA, Los Angeles, CA 90095}
\email{shlyakht@math.ucla.edu}
\begin{abstract}
We use free stochastic calculus to show that the free entropy dimension
formula $\delta_{0}(\mathbb{C}G)=1+\beta_{1}^{(2)}(G)$ holds for
every infinite finitely presented group $G$ for which $L(G)$ embeds
into $R^{\omega}$. We deduce that for finitely presented sofic groups,
vanishing of the first $L^{2}$-Betti number is invariant under stable
$W^{*}$-equivalence. In fact, for an infinite group $G$ in this
class, $\beta_{1}^{(2)}(G)=0$ if and only if $L(G)$ is strongly
$1$-bounded. Finite generation alone does not suffice for this invariance.
We construct a non-treeable finitely generated sofic ICC group $\Lambda$
such that $\beta_{1}^{(2)}(\Lambda)=0$ and $L(\Lambda)\cong L(\mathbb{F}_{2})$.
We also show that if $G$ is a finitely presented ICC group with $\beta_{1}^{(2)}(G)>0$,
then $C_{r}^{*}(G)$ is isomorphic to its reduced free product with
the $C^{*}$-algebra generated by a countably infinite free semicircular
family, and $L(G)\cong L(G)*L(\mathbb{F}_{\infty})$. For every infinite
finitely presented sofic ICC group $G$, $L(G)$ is a nontrivial tracial
free product if and only if $\beta_{1}^{(2)}(G)>0$.
\end{abstract}

\maketitle

\section{Introduction}

Let $G,G'$ be discrete groups. Recall that $G$ and $G'$ are called
$W^{*}$-equivalent if there is a trace-preserving isomorphism $L(G)\cong L(G')$
(see \cite[Section~4]{Pet} and \cite[Section~4.1]{PS}). OpenAI's
proof of the isomorphism of free group factors \cite{Iso} ruled out
the possibility (see e.g. \cite{CS}) that even the first $L^{2}$-Betti
number can be an invariant of $W^{*}$-equivalence. Indeed, the free
groups $\mathbb{F}_{n}$, $2\leq n\leq\infty$, are all $W^{*}$-equivalent,
and $\beta_{1}^{(2)}(\mathbb{F}_{n})=n-1$ \cite[Example~1.6]{Gab}.

Nonetheless, this left open the question, raised in \cite[p.~2]{Semicirc},
whether the first $L^{2}$-Betti numbers of $W^{*}$-equivalent groups
must vanish simultaneously. Our first result, Theorem~\ref{thm:invariance},
gives an affirmative answer for finitely presented sofic groups.
\begin{mainresult}
\label{thm:invariance} Let $G$ and $G'$ be (stably) $W^{*}$-equivalent
finitely presented sofic groups. Then 
\[
\beta_{1}^{(2)}(G)=0\quad\Longleftrightarrow\quad\beta_{1}^{(2)}(G')=0.
\]
In fact, for every infinite finitely presented sofic group $G$, 
\[
\beta_{1}^{(2)}(G)=0\quad\Longleftrightarrow\quad L(G)\text{ is strongly \ensuremath{1}-bounded}.
\]
\end{mainresult}

Here $G$ and $G'$ are stably $W^{*}$-equivalent if the semifinite
von Neumann algebras $L(G)\mathbin{\overline{\otimes}}B(\ell^{2}(\mathbb{N}))$
and $L(G')\mathbin{\overline{\otimes}}B(\ell^{2}(\mathbb{N}))$ are
isomorphic.

In Section~\ref{sec:applications} we give a finite-index version
of Theorem~\ref{thm:invariance} for ICC groups and apply it to Kleinian
groups and one-relator groups.

Our second result, Theorem~\ref{thm:counter}, gives a negative answer
if we do not require finite presentation, even for finitely generated
sofic ICC groups.
\begin{mainresult}[Theorem~\ref{thm:examples}]
\label{thm:counter} There exist countable ICC groups $\Lambda$
and $\Gamma$ with the following properties.
\begin{itemize}
\item $L(\Lambda)\cong L(\Gamma)\cong L(\mathbb{F}_{2})$, yet $\beta_{1}^{(2)}(\Lambda)=\beta_{1}^{(2)}(\Gamma)=0$.
\item Both $\Lambda$ and $\Gamma$ are locally embeddable into finite groups
and hence sofic.
\item Neither $\Lambda$ nor $\Gamma$ is treeable.
\item $\Lambda$ is finitely generated but not finitely presented.
\item $\Gamma$ is a strictly increasing union of finitely generated virtually
free groups.
\end{itemize}
\end{mainresult}

It follows that there can be no cohomology theory for tracial von
Neumann algebras which, when applied to $L(G)$, detects even the
vanishing of $\beta_{1}^{(2)}(G)$ for all finitely generated sofic
groups $G$. Theorem~\ref{thm:invariance} leaves this possibility
open for finitely presented sofic groups.

Theorem~\ref{thm:counter} also answers a question raised in \cite[Sections~4.4--4.6]{PS}.
Both $\Gamma$ and $\Lambda$ are $W^{*}$-free, yet neither is treeable.
Indeed, a treeable group with vanishing first $L^{2}$-Betti number
cannot be non-amenable \cite[Proposition~6.10]{Gab}. The group $\Gamma$
is thus non-treeable even though every finitely generated subgroup
of $\Gamma$ is strongly treeable \cite[Theorem~B.3(10)]{CGMTD}.
Indeed, any such subgroup lies in a single stage of the increasing
union and is therefore virtually free. (See also \cite[Theorem~1.3]{PP}.)

A natural question left open by the present paper is whether, for
a large class of groups (e.g., sofic groups admitting a finite classifying
space), the vanishing of the $n$-th $L^{2}$-Betti number is a $W^{*}$-equivalence
invariant for every $n$.

We prove Theorem~\ref{thm:counter} in Section~\ref{sec:examples}.
Following the strategy outlined in \cite[Remark~3.7]{Sh}, we deduce
Theorem~\ref{thm:invariance} from Theorem~\ref{thm:main} below,
which proves \cite[Conjecture~3.6]{Sh}.

Let $F$ be a finite symmetric generating set of $G$. We identify
$G$ with the canonical basis of its group algebra $\mathbb{C}G$.
We write $g$ both for an element of $G$ and for the corresponding
unitary. Put 
\[
U=(g)_{g\in F},\qquad X=(\operatorname{Re}U,\operatorname{Im}U).
\]
Recall that Voiculescu's free entropy dimension $\delta_{0}(X)$ \cite{VoiII,VoiIII}
depends only on the unital $*$-algebra generated by $X$ \cite{Voi},
which in our case is $\mathbb{C}G$. We use Jung's formulation in
terms of packing numbers \cite[Corollary~2.4]{Jung}.
\begin{mainresult}[Theorem~\ref{thm:dimension}]
\label{thm:main} Let $G$ be an infinite finitely presented group.
Assume that $L(G)$ embeds, trace preservingly, into an ultrapower
of the hyperfinite $\mathrm{II}_{1}$ factor. Then 
\[
\delta_{0}(X)=\delta_{0}(\mathbb{C}G)=1+\beta_{1}^{(2)}(G).
\]
\end{mainresult}

\begin{proof}[Proof of Theorem~\ref{thm:invariance}]
Let $G$ be an infinite finitely presented sofic group. If $\beta_{1}^{(2)}(G)=0$,
then $L(G)$ is strongly $1$-bounded by \cite[Theorem~3.2]{Sh} (see
also \cite{HJK}). Conversely, if $L(G)$ is strongly $1$-bounded,
then $\delta_{0}(X)\leq1$ by \cite{J2}. Since $G$ is sofic, $L(G)$
embeds into $R^{\omega}$ by \cite{ES}, so Theorem~\ref{thm:main}
gives $\beta_{1}^{(2)}(G)=0$.

In fact, $\beta_{1}^{(2)}(G)=0$ if and only if every factor summand
of $L(G)$ is strongly $1$-bounded. Necessity follows from \cite[Lemma~4.2]{HJKT}.
Conversely, the remaining summand, if any, has diffuse center and
is strongly $1$-bounded \cite[Section~2.3]{HJKT}. Thus $\delta_{0}(X)\leq1$
by \cite[Corollary~4.9]{HJKT}, and we again apply Theorem~\ref{thm:main}.

For the first assertion we may assume that both groups are infinite,
since stable isomorphism preserves the existence of minimal projections.
Stable isomorphism pairs the factor summands up to amplification,
which preserves strong $1$-boundedness \cite[Proposition~1.3]{HJKT}.
\end{proof}
For the group $\Lambda$ of Theorem~\ref{thm:counter} we have 
\[
1\leq\delta_{0}(\mathbb{C}\Lambda)\leq\delta^{*}(\mathbb{C}\Lambda)=1+\beta_{1}^{(2)}(\Lambda)=1
\]
by \cite{BCG,Jdiff,MS}, whereas $\delta_{0}(\mathbb{C}\mathbb{F}_{2})=2$
by Theorem~\ref{thm:main}. Thus it is the implication from vanishing
to strong $1$-boundedness in Theorem~\ref{thm:invariance} that
fails for $\Lambda$.

We next consider the case of positive first $L^{2}$-Betti number.
Here we do not need to assume that $G$ is sofic. Let $\mathcal{Q}=C^{*}(S_{1},S_{2},\ldots)$
be generated by a standard free semicircular family. We take reduced
free products with respect to the canonical traces.
\begin{mainresult}[Theorem~\ref{thm:absorption}]
\label{thm:free} Let $G$ be an infinite finitely presented ICC
group with $\beta_{1}^{(2)}(G)>0$. Then 
\[
C_{r}^{*}(G)\cong C_{r}^{*}(G)*\mathcal{Q}.
\]
 In fact, the canonical inclusion is a point-norm limit of trace-preserving
isomorphisms.
\end{mainresult}

In particular, taking weak closures in the trace representations gives
\[
L(G)\cong L(G)*L(\mathbb{F}_{\infty}).
\]
Combining Theorems~\ref{thm:invariance} and~\ref{thm:free}, we
obtain a characterization of positivity of the first $L^{2}$-Betti
number. All free products are taken with respect to faithful traces
and all isomorphisms preserve the traces. A free product is nontrivial
if neither component is scalar.
\begin{mainresult}
\label{thm:decomposition} Let $G$ be an infinite finitely presented
sofic ICC group. The following conditions are equivalent.
\begin{enumerate}
\item $\beta_{1}^{(2)}(G)>0$.
\item $L(G)$ is a nontrivial free product.
\item $L(G)\cong L(G)*L(\mathbb{F}_{\infty})$.
\item $C_{r}^{*}(G)$ is a nontrivial reduced free product.
\item $C_{r}^{*}(G)\cong C_{r}^{*}(G)*\mathcal{Z}$, where $\mathcal{Z}$
is the Jiang--Su algebra.
\end{enumerate}
\end{mainresult}

In (5) we may replace $\mathcal{Z}$ by $C([-2,2])$ with the semicircular
measure, or by any nonempty finite or countable reduced free product
of copies of these two algebras. Similarly, in (3) we may replace
$L(\mathbb{F}_{\infty})$ by $L(\mathbb{Z})$.
\begin{proof}
Put $A=C_{r}^{*}(G)$. By Theorem~\ref{thm:free}, (1) implies (3)
and $A\cong A*\mathcal{Q}$. Since $\mathcal{Q}$ is the reduced free
product of countably many copies of $C([-2,2])$ and also of countably
many copies of $\mathcal{Z}$ \cite[Section~5]{Semicirc}, splitting
$\mathcal{Q}$ as $\mathcal{Q}*\mathcal{Q}$ gives $\mathcal{Q}*B\cong\mathcal{Q}$
for any $B$ as above. Thus
\[
A*B\cong A*(\mathcal{Q}*B)\cong A*\mathcal{Q}\cong A.
\]
This gives (5) and, on taking weak closures for $B=C([-2,2])$, also
$L(G)\cong L(G)*L(\mathbb{Z})$. Clearly (3) implies (2) and (5) implies
(4). Taking weak closures gives (4) $\Rightarrow$ (2).

For (2) $\Rightarrow$ (1), we adapt the proof of Jung \cite[Lemma~3.7]{J2},
allowing the free components to have atoms and dropping the assumption
that they are finitely generated. Suppose that $L(G)=M_{1}*M_{2}$
with $M_{i}\ne\mathbb{C}$. In each $M_{i}$ retain the atomic summand
and replace the diffuse summand, if present, by a diffuse abelian
subalgebra. Denote the resulting algebra by $D_{i}$. Since $G$ is
ICC, $L(G)$ is a $\mathrm{II}_{1}$ factor. It follows that
\[
\dim D_{1}+\dim D_{2}\geq5.
\]
Indeed, each $D_{i}$ has dimension at least two. If $M_{i}$ has
a nonzero diffuse summand, then $D_{i}$ is infinite dimensional.
Thus $\dim D_{i}=2$ implies $M_{i}=D_{i}\cong\mathbb{C}^{2}$. If
both algebras had dimension two, $L(G)$ would be generated by two
projections and hence would be of type I. By Dykema's free product
formula \cite[Theorem~4.6]{DyFree}, the free dimensions satisfy
\[
\operatorname{fdim}(D_{1})+\operatorname{fdim}(D_{2})>1.
\]
Indeed, the unit of any matrix summand of $D_{1}*D_{2}$ is supported
on the atomic part of each $M_{i}$, where $D_{i}$ and $M_{i}$ agree.
It would therefore be central in $L(G)$. Thus $D_{1}*D_{2}$ is an
interpolated free group factor of parameter greater than one.

By finite dimensional approximation \cite[proof of Theorem~4.6]{DyFree},
choose unital finite dimensional $B_{i}\subset D_{i}$ with $d_{1}+d_{2}>1$,
where $d_{i}=\operatorname{fdim}(B_{i})$. Let $Y_{i}$ be self-adjoint
generating tuples for $B_{i}$. For the tuple $X$ of Theorem~\ref{thm:main}
we have
\[
\delta_{0}(X,Y_{1},Y_{2})\geq d_{1}+d_{2}.
\]
Indeed, since $G$ is sofic, we can take matrix approximants for countable
generating families of the $M_{i}$ containing $Y_{i}$. Conjugate
the two families by independent Haar unitaries. By asymptotic freeness
\cite{Voi}, the resulting pair of approximants for $Y_{1},Y_{2}$
extends with probability tending to one to a microstate for $(X,Y_{1},Y_{2})$
of any prescribed accuracy, since $X$ can be approximated in $L^{2}$
by uniformly bounded polynomials in the two families. We take these
polynomials to be self-adjoint and, if necessary, truncate their matrix
evaluations by functional calculus to $[-R,R]$, for a fixed $R>\max_{i}\|X_{i}\|$.
Fix $d<d_{1}+d_{2}$. By invariance and Jung's orbit packing estimate
\cite[Corollary~5.6]{Jdiff}, every $2\varepsilon$-ball in the product
of the two orbits has probability at most $\varepsilon^{dN^{2}}$
for small $\varepsilon$ and sufficiently large matrix size $N$.
Covering the pairs which extend thus requires at least $\frac{1}{2}\varepsilon^{-dN^{2}}$
such balls. The inequality follows from Jung's packing formula \cite[Corollary~2.4]{Jung}.
Thus $L(G)$ is not strongly $1$-bounded \cite{J2}, and Theorem~\ref{thm:invariance}
gives (1).
\end{proof}

\subsection*{Notation}

Write $|g|_{F}$ for word length. We identify $\mathbb{C}G$ with
its canonical images in $C_{\max}^{*}(G)$, $C_{r}^{*}(G)$ and $L(G)$.
In the left regular representation $g$ acts by $\lambda_{g}$, where
$(\lambda_{g}\xi)(h)=\xi(g^{-1}h)$. The canonical trace on $L(G)$
is given by $\tau(a)=\langle a\delta_{e},\delta_{e}\rangle$, where
$(\delta_{g})_{g\in G}$ is the standard orthonormal basis of $\ell^{2}(G)$.
We identify $L^{2}(L(G),\tau)$ with $\ell^{2}(G)$ by $a\mapsto a\delta_{e}$.
For $a\in L^{2}(L(G),\tau)$ the expansion $a=\sum_{g}a(g)g$ converges
in $L^{2}$.

For a finite set $J$ we identify $\ell^{2}(G\times J,\mathbb{R})$
with $\ell^{2}(G,\mathbb{R}^{J})$ and write $|\cdot|$ for the Euclidean
norm on $\mathbb{R}^{J}$. Thus for $c=(c_{j})_{j\in J}:G\to\ell^{2}(G,\mathbb{R}^{J})$
we have 
\[
|c(g)(h)|^{2}=\sum_{j\in J}|c_{j}(g)(h)|^{2},\qquad\|c(g)\|^{2}=\sum_{h\in G}|c(g)(h)|^{2}.
\]

For a finite set $I$ we write $M_{I}(L(G))$ for the algebra of $|I|\times|I|$
matrices over $L(G)$ indexed by $I$. We use the trace $\operatorname{Tr}_{G}=\operatorname{Tr}_{M_{I}}\otimes\tau$,
where $\operatorname{Tr}_{M_{I}}$ is the unnormalized trace on $M_{I}(\mathbb{C})$.
We omit the subscript $M_{I}$ when the index set is clear. Thus $\operatorname{Tr}_{G}(A)=\sum_{i\in I}\tau(A_{i,i})$
for $A=(A_{i,j})\in M_{I}(L(G))$, and in particular $\operatorname{Tr}_{G}(1)=|I|$.
We write 
\[
A_{i,j}(g)=\tau(A_{i,j}g^{*}),\qquad\|A\|_{2}^{2}=\operatorname{Tr}_{G}(A^{*}A)=\sum_{i,j,g}|A_{i,j}(g)|^{2}.
\]
We call $A$ real if $A_{i,j}(g)\in\mathbb{R}$ for all $i,j\in I$
and $g\in G$.

For a tracial von Neumann algebra $M$ we write $b^{\mathrm{op}}=J_{M}bJ_{M}$
for right multiplication by $b^{*}$ on $L^{2}(M)$. With this convention
$b\mapsto b^{\mathrm{op}}$ is conjugate-linear and 
\[
(a\otimes b^{\mathrm{op}})\#Y=aYb^{*}.
\]
The unitaries $g\otimes g^{\mathrm{op}}$, $g\in G$, form a representation
of $G$ with the canonical trace. We denote the resulting trace-preserving
embedding by 
\[
\Delta:L(G)\longrightarrow L(G)\mathbin{\overline{\otimes}}L(G)^{\mathrm{op}},\qquad\Delta(g)=g\otimes g^{\mathrm{op}}\quad(g\in G).
\]
We also write $\Delta$ for its isometric extension to $\ell^{2}(G)$.
In $L(G)*L(\mathbb{F}_{\infty})$ let $S=(S_{j})_{j\in J}$ be a finite
subfamily of the standard free semicircular generators of the second
factor. For $c,c_{j}\in\ell^{2}(G)$ we have 
\[
\Delta(c)\#S_{j}=\sum_{g\in G}c(g)gS_{j}g^{*},\qquad\left\Vert \sum_{j}\Delta(c_{j})\#S_{j}\right\Vert _{2}^{2}=\sum_{j}\|c_{j}\|_{2}^{2}.
\]
Indeed, the $gS_{j}g^{*}$ form an orthonormal family by freeness,
so the sums converge in $L^{2}$.

\subsection*{Outline of the proof of Theorem~\ref{thm:main}}

For infinite $G$, the computation of the nonmicrostates free entropy
dimension in \cite[Theorem~4.1]{MS} and the inequality of \cite{BCG}
give 
\[
\delta_{0}(X)\leq\delta^{*}(X)=1+\beta_{1}^{(2)}(G).
\]
We need to prove the reverse inequality.

Suppose that one can find a one-parameter family $(U_{g}(t))_{g\in F}$
of unitaries in the free product $L(G)*L(\mathbb{F}_{\infty})$ such
that 
\begin{align}
(U_{g}(t))_{g\in F} & \ \text{has the same \ensuremath{*}-distribution as }(g)_{g\in F},\nonumber \\
U_{g}(t) & =g+\mathrm{i}\sqrt{t}\,\sum_{j}(\Delta(c_{j}(g))\#S_{j})g+O(t)\quad\text{in }L^{2},\quad g\in F.\label{eq:intro}
\end{align}
Here $c_{j}(g)\in\ell^{2}(G,\mathbb{R})$. The idea is to obtain $(U_{g}(t))_{g\in F}$
by integrating an $\ell^{2}$ group cocycle. We first explain how
to integrate the cocycle and then how to choose it so that the microstates
estimate of Proposition~\ref{prop:packing} gives the required lower
bound for $\delta_{0}(X)$.

In Guichardet's construction \cite{Guichardet}, the normalized exponential
vectors corresponding to $\xi$ and $\eta$ in a real Hilbert space
have inner product $e^{-\|\xi-\eta\|^{2}/2}$. Parthasarathy and Schmidt
showed how to integrate an additive cocycle to a circle-valued cocycle
for the Gaussian action (see \cite[Section~4]{PetSin}). To see this
in our case, let $c=(c_{j})_{j\in J}$ be a cocycle for the action
of $G$ by left translation on the first coordinate of $\ell^{2}(G\times J,\mathbb{R})$.
Let $B_{t}(\xi)$ be a standard cylindrical Brownian motion on this
space and let $\sigma_{g}(B_{t}(\xi))=B_{t}(\lambda_{g}\xi)$. Since
$c(gh)=c(g)+\lambda_{g}c(h)$, 
\[
Z_{g}(t)=\exp(\mathrm{i}B_{t}(c(g)))\qquad\text{satisfies}\qquad Z_{gh}(t)=Z_{g}(t)\sigma_{g}(Z_{h}(t)).
\]
The $Z_{g}(t)$ realize the normalized exponential vectors corresponding
to $\sqrt{t}\,c(g)$. Indeed, 
\[
\mathbb{E}(\overline{Z_{g}(t)}Z_{h}(t))=e^{-t\|c(g)-c(h)\|^{2}/2}.
\]
By the cocycle identity, $g\mapsto Z_{g}(t)g$ gives a trace-preserving
embedding of $L(G)$ into the crossed product of the Gaussian algebra
by $G$.

In Section~\ref{sec:sde} we give a free analogue of the Parthasarathy--Schmidt
construction. For each $g$, $Z_{g}(t)$ is Brownian motion on the
circle run at speed $\|c(g)\|^{2}$. We replace it by free unitary
Brownian motion at the same speed. Using a single family of freely
independent free Brownian motions $(\widetilde{S}_{h,j})_{h\in G,j\in J}$
for all $g$, we put 
\[
dV_{g}=\mathrm{i}\sum_{h,j}c_{j}(g)(h)\,d\widetilde{S}_{h,j}\,V_{g}-\tfrac{1}{2}\|c(g)\|^{2}V_{g}\,dt,\qquad V_{g}(0)=1.
\]
For $t>0$ the $V_{g}(t)$ are unitaries in the free group factor
$\mathcal{W}_{t}\cong L(\mathbb{F}_{\infty})$ generated by these
Brownian motions up to time $t$. They have the same Gram matrix as
the $Z_{g}(t)$.

The free Itô formula gives an action $\sigma$ of $G$ satisfying
\[
V_{gh}=V_{g}\sigma_{g}(V_{h}),\qquad\sigma_{g}(d\widetilde{S}_{h,j})=V_{g}^{*}\,d\widetilde{S}_{gh,j}\,V_{g}.
\]
To remove the conjugation we rotate the increments, setting 
\[
dS_{h,j}(t)=V_{h}(t)^{*}\,d\widetilde{S}_{h,j}(t)\,V_{h}(t),\qquad S_{h,j}(0)=0.
\]
The $S_{h,j}$ are freely independent free Brownian motions and $\sigma_{g}(S_{h,j})=S_{gh,j}$.
Thus if $\mathcal{B}_{t}$ is the algebra generated by the $S_{h,j}$
up to time $t$, we have 
\[
\mathcal{B}_{t}\rtimes_{\sigma}G=L(G)*W^{*}(S_{e,j}(s):s\leq t,\ j\in J).
\]
Suppose that we can recover the $V_{g}(t)$ from the rotated free
Brownian motion alone, i.e., that 
\begin{equation}
V_{g}(t)\in\mathcal{B}_{t},\qquad g\in G,\quad t>0.\label{eq:recover}
\end{equation}
The map $g\mapsto V_{g}(t)g$ then extends to a trace-preserving embedding
of $L(G)$ into this free product.

For each $t>0$, we identify $t^{-1/2}S_{e,j}(t)$ with $S_{j}$,
keeping $L(G)$ fixed. Thus $S_{h,j}(t)=\sqrt{t}\,hS_{j}h^{*}$. To
obtain \eqref{eq:intro} for $U_{g}(t)=V_{g}(t)g$, it suffices to
control the error in replacing $\widetilde{S}_{h,j}$ by $S_{h,j}$
in the term of order $\sqrt{t}$. We need 
\begin{equation}
\varepsilon_{g}(t)=\left\Vert \sum_{h,j}c_{j}(g)(h)\big(\widetilde{S}_{h,j}(t)-S_{h,j}(t)\big)\right\Vert _{2}=O(t),\qquad g\in F,\quad t\downarrow0.\label{eq:rotation}
\end{equation}

Both \eqref{eq:recover} and \eqref{eq:rotation} are implied by the
following operator inequality. For $0\leq\nu\in\ell^{1}(G)$ let $\mathcal{L}_{\nu}=\sum_{g}\nu(g)(1-g)^{*}(1-g)$
and $\mathcal{L}_{F}=\mathcal{L}_{\mathbf{1}_{F}}$. We shall choose
the cocycles so that for some $K<\infty$
\begin{equation}
\mathcal{L}_{\mu}\leq K\mathcal{L}_{F}\quad\text{in }C_{\max}^{*}(G),\qquad\mu(h)=\sum_{g\in F}|c(g)(h)|^{2}.\label{eq:estimate}
\end{equation}

We apply \eqref{eq:estimate} to the Jones projections for two inclusions
(Lemma~\ref{lem:jones}). For $\mathcal{B}_{t}\subset\mathcal{W}_{t}$,
Gronwall's inequality gives \eqref{eq:recover} on $F$ and hence
on $G$ by induction on word length. For $\mathbb{C}1\subset\mathcal{W}_{t}$,
the free Itô isometry gives \eqref{eq:rotation}.

It remains to choose the cocycles. Finite presentation allows us to
write the space of cocycles as the kernel of a finite matrix $\mathcal{J}$
over $\mathbb{R}G$ (compare \cite{Sh}). Let $P$ be the kernel projection.
Take $J=F$. In Proposition~\ref{prop:kernel} we construct a real
matrix $A=(A_{g,j})\in M_{F}(L(G))$ with $0\leq A\leq P$ and with
support projection $P$, for which \eqref{eq:estimate} holds with
$\mu(h)=\mu_{A}(h)=\sum_{g,j\in F}|A_{g,j}(h)|^{2}$. 

By Hahn--Banach separation we may test \eqref{eq:estimate} one vector
at a time, allowing the matrix $0\leq A'\leq P$ to depend on the
vector, provided $\operatorname{Tr}_{G}(P-A')=O(1/K)$ uniformly.
We obtain $A'$ by applying an operator-valued weight to the intersection
of $P$ with $1_{F}\otimes p$, where $p$ is the indicator of the
subgraph of a squared Gaussian exponential vector. 

Since $PA=A$, the columns of $A$ give cocycles $c_{j}(g)=A_{g,j}$.
Applying Proposition~\ref{prop:packing} to \eqref{eq:intro} gives
$\delta_{0}(X)\geq\operatorname{rank}_{L(G)}A=\operatorname{Tr}_{G}P=1+\beta_{1}^{(2)}(G)$. 

\subsection*{Outline of the proof of Theorem~\ref{thm:counter}}

Generalizing a construction of Hjorth \cite{Hjo}, Popa and the author
\cite[Sections~2--3]{PS} obtained strongly treeable groups generating
interpolated free group factors. We use groups of the same form at
the finite stages. The main difference lies in the choice of the homomorphisms
connecting successive stages.

We shall construct $\Lambda$ and $\Gamma$ as inductive limits of
the same sequence of finitely generated virtually free groups $G_{n}$.
The connecting maps $G_{n}\to G_{n+1}$ are surjective for $\Lambda$
and injective with proper image for $\Gamma$. In particular $\Lambda$
is a quotient of $G_{0}$ and hence finitely generated.

The group $G_{n}$ is generated by a finite subgroup $A_{n}$ and
six additional letters. In either case $A_{n}$ embeds in the limit,
which we denote here by $G$. Given a cocycle $b$ on $G_{n}$ with
coefficients in $\ell^{2}(G)$, we may subtract an inner cocycle to
make $b$ vanish on $A_{n}$. Each additional letter $g$ commutes
with a subgroup $D\subset A_{n}$ of order at least $2^{n}$. Hence
$b(g)$ lies in the space of $D$-fixed vectors, of von Neumann dimension
at most $2^{-n}$. Restricting cocycles on $G$ to the images of the
$G_{n}$ and letting $n\to\infty$ gives $\beta_{1}^{(2)}(G)=0$.

By \cite{Dy,Iso}, $L(G_{n})\cong L(\mathbb{F}_{2})$ for every $n$.
The key point is to retain this isomorphism in the limit. Given a
finite set $E\subset\mathbb{C}G_{n}$ and $\varepsilon>0$, we choose
$\rho_{n}:G_{n}\to G_{n+1}$ and an isomorphism $\sigma_{n}:L(G_{n})\to L(G_{n+1})$
so that 
\[
\max_{x\in E}\|\rho_{n}(x)-\sigma_{n}(x)\|_{2}<\varepsilon,
\]
where we extend $\rho_{n}$ by linearity. In Subsection~\ref{sec:words}
we prove a form of the relative automorphism approximation property
(AAP) of \cite{Semicirc} in which the new free generators can be
approximated by images of group words. The two formulas for $\rho_{n}$
differ only by a final permutation in the images of three generators.
We choose the finite sets inductively and take the errors to be summable.
Approximate intertwining then gives $L(\Lambda)\cong L(\Gamma)\cong L(\mathbb{F}_{2})$.

\subsection*{Outline of the proof of Theorem~\ref{thm:free}}

We begin by proving a $C^{*}$-algebra analog of Theorem~\ref{thm:flow},
giving a way to exponentiate group cocycles to embeddings $\Phi_{t}$
of $C_{r}^{*}(G)$ into $C_{r}^{*}(G)*\mathcal{Q}$, where $\mathcal{Q}$
is the $C^{*}$-algebra generated by a countably infinite semicircular
family. The key observation is that the map $\Phi_{t}:C_{r}^{*}(G)\to C_{r}^{*}(G)*\mathcal{Q}$
actually extends to an automorphism of $C_{r}^{*}(G)*\mathcal{Q}$.
Our next step is to argue that the inclusion $C_{r}^{*}(G)\subset C_{r}^{*}(G)*\mathcal{Q}$
has the CAAP property of \cite{Semicirc}. As in \cite[Proposition~1.2]{Semicirc},
it suffices to find an automorphism which moves each of finitely many
circular variables arbitrarily close to $C_{r}^{*}(G)$ while moving
a prescribed finite set in $C_{r}^{*}(G)$ arbitrarily little. The
extension of $\Phi_{t}$ fixes $\mathcal{Q}$ pointwise. To move a
circular variable $Z$, we first change coordinates, writing $Z=C_{e}w$,
where $w\in G$ is a long word chosen using a nonzero harmonic cocycle.
In these coordinates the automorphism fixes $C_{e}$ and moves $w$.
By composing such automorphisms on several free families of semicircular
variables we obtain an infinitesimal motion of $Z$ with derivative
$-w$. By averaging over conjugates and using a fresh family of semicircular
variables at each step, we are able to iterate these moves while controlling
the accumulated error in operator norm.

\subsection*{AI Use.}

We used OpenAI's ChatGPT Astra 6.3 to investigate whether one can
always find a family of $\ell^{2}$-cocycles of maximal rank for which
Dąbrowski's continuous-time Markov chain is nonexplosive. Our initial
idea was to use the work of Gaboriau and Lyons \cite{GL} on the measurable
version of von Neumann's problem to induce cocycles from the free
group, exploiting the tree structure of its Cayley graph. This led
to a proof, using Gaussian processes, of an equivalent formulation
of \eqref{eq:estimate} in terms of conditionally negative definite
functions. After recognizing the connection with Guichardet's work
\cite{Guichardet} and the Parthasarathy--Schmidt cocycles, we recast
the argument in the form given in Section~\ref{sec:coc}. The counterexamples
in Section~\ref{sec:examples} were found by ChatGPT. We also used
ChatGPT to develop the proof of Theorem~\ref{thm:free}.

\subsection*{Acknowledgements}

This research was sponsored in part by the Army Research Office and
was accomplished under Grant Number W911NF-25-1-0075. The views and
conclusions contained in this document are those of the authors and
should not be interpreted as representing the official policies, either
expressed or implied, of the Army Research Office or the U.S. Government.
The U.S. Government is authorized to reproduce and distribute reprints
for Government purposes notwithstanding any copyright notation herein.
Research was also supported in part by NSF grant DMS-2348633.

\section{Cocycles with values in the regular representation}

\label{sec:coc}

\subsection{The cocycle space}

Recall that a $1$-cocycle $b:G\to\ell^{2}(G)$ satisfies 
\[
b(gh)=b(g)+\lambda_{g}b(h)
\]
and is therefore determined by its values $(b(g))_{g\in F}$ on the
generators. We thus identify the space $Z^{1}(G,\lambda)$ of $1$-cocycles
with a subspace of $(\ell^{2}(G))^{F}$.

We write words in the alphabet $F$, without using formal inverses.
For a word $w=g_{1}\cdots g_{m}$ put 
\begin{equation}
\mathcal{J}_{w}\xi=\sum_{i=1}^{m}\lambda_{g_{1}\cdots g_{i-1}}\xi_{g_{i}},\qquad\xi=(\xi_{g})_{g\in F}.\label{eq:fox}
\end{equation}

Suppose that $G$ is infinite and finitely presented, and let $\mathcal{R}$
be a finite set of words in $F$ giving a presentation of $G$. Then
\begin{equation}
Z^{1}(G,\lambda)=\ker\mathcal{J},\qquad\mathcal{J}=(\mathcal{J}_{w})_{w\in\mathcal{R}}.\label{eq:finite}
\end{equation}
Indeed, $g\mapsto\xi_{g}$ extends uniquely to a cocycle $b_{\xi}$
for the representation $g\mapsto\lambda_{g}$ of the free group on
$F$. Since $b_{\xi}(w)=\mathcal{J}_{w}\xi$, this cocycle descends
to $G$ if and only if $\mathcal{J}\xi=0$.

Let $P$ be the orthogonal projection onto $Z^{1}(G,\lambda)$. Then
$P$ is a real element of $M_{F}(L(G))$. Since $G$ is infinite,
the map 
\[
\partial:\ell^{2}(G)\longrightarrow(\ell^{2}(G))^{F},\qquad\partial\xi=((\lambda_{g}-1)\xi)_{g\in F}
\]
is injective. The definition of reduced $L^{2}$-cohomology gives
\begin{equation}
\operatorname{Tr}_{G}P=\dim_{L(G)}\overline{\operatorname{ran}\partial}+\dim_{L(G)}(\ker\mathcal{J}\cap\ker\partial^{*})=1+\beta_{1}^{(2)}(G).\label{eq:dimension}
\end{equation}

Suppose that $A\in M_{F}(L(G))$ is real. Then $PA=A$ if and only
if each column of $A$ belongs to $Z^{1}(G,\lambda)$. If $0\leq A\leq P$,
then $PA=A$, so there are real cocycles $(c_{j})_{j\in F}$ with
\begin{equation}
c_{j}(g)=A_{g,j},\qquad g,j\in F.\label{eq:columns}
\end{equation}
If in addition $\operatorname{supp}A=P$, then \eqref{eq:dimension}
gives $\operatorname{rank}_{L(G)}A=1+\beta_{1}^{(2)}(G)$, where $\operatorname{rank}_{L(G)}A=\operatorname{Tr}_{G}(\operatorname{supp}|A|)$.

\subsection{A universal operator inequality}

For $0\leq\mu\in\ell^{1}(G)$ define $\mathcal{L}_{\mu},\mathcal{L}_{F}\in C_{\max}^{*}(G)$
by 
\[
\mathcal{L}_{\mu}=\sum_{g\in G}\mu(g)(1-g)^{*}(1-g),\qquad\mathcal{L}_{F}=\sum_{h\in F}(1-h)^{*}(1-h).
\]
The sum defining $\mathcal{L}_{\mu}$ converges in norm since $\|1-g\|\leq2$.

For $X\in L^{2}(M_{F}(L(G)))$ write 
\[
X=\sum_{h\in G}X(h)h,\qquad\mu_{X}(h)=\operatorname{Tr}(X(h)^{*}X(h))=\sum_{g,j\in F}|X_{g,j}(h)|^{2},
\]
where $X(h)=(X_{g,j}(h))_{g,j\in F}$ is an $|F|\times|F|$ complex
matrix. Thus $\|\mu_{X}\|_{1}=\sum_{g\in G}\Vert X(g)\Vert_{2}^{2}=\|X\|_{2}^{2}$.
\begin{prop}
\label{prop:kernel} Let $I$ be a finite set, let $\mathcal{J}\in M_{I\times F}(\mathbb{R}G)$
and let $P\in M_{F}(L(G))$ be the projection onto $\ker\mathcal{J}$.
There is a constant $C_{\mathcal{J}}<\infty$ such that for each $K>0$
there is a real $A\in M_{F}(L(G))$ of support $P$ with 
\begin{equation}
0\leq A\leq P,\qquad\mathcal{L}_{\mu_{A}}\leq K\mathcal{L}_{F},\qquad\operatorname{Tr}_{G}(P-A)\leq C_{\mathcal{J}}/K.\label{eq:kernelbound}
\end{equation}
\end{prop}

We divide the proof of Proposition~\ref{prop:kernel} into four lemmas.
The first lemma shows that it suffices to test the operator inequality
in \eqref{eq:kernelbound} one vector at a time. 

Put $M=M_{F}(L(G))$.
\begin{lem}
\label{lem:separate} Let $K>0$ and let $\mathcal{C}\subset\{X:0\leq X\leq P\}$
be a nonempty convex set, weakly compact in $L^{2}(M)$. Suppose that
for every orthogonal representation $\pi$ of $G$ and every vector
$\xi$ there is an $X\in\mathcal{C}$ such that 
\[
\sum_{g\in G}\psi(g)\mu_{X}(g)\leq K\sum_{h\in F}\psi(h),\qquad\psi(g)=\|\pi(g)\xi-\xi\|^{2}.
\]
Then there is an $X\in\mathcal{C}$ such that $\mathcal{L}_{\mu_{X}}\leq K\mathcal{L}_{F}$.
\end{lem}

\begin{proof}
For every state $\varphi$ on $C_{\max}^{*}(G)$, the function $X\mapsto\varphi(\mathcal{L}_{\mu_{X}})$
is a sum of nonnegative multiples of squared absolute values of coefficients
of $X$, hence convex and weakly lower semicontinuous. Since states
detect positivity, the set 
\[
\{(X,b)\in\mathcal{C}\times C_{\max}^{*}(G)_{\mathrm{sa}}:\mathcal{L}_{\mu_{X}}\leq b\}
\]
is convex and weakly closed. Its projection onto the second factor,
\[
\mathcal{U}=\{\mathcal{L}_{\mu_{X}}:X\in\mathcal{C}\}+C_{\max}^{*}(G)_{+},
\]
is convex and, by weak compactness of $\mathcal{C}$, weakly closed.

Suppose that $K\mathcal{L}_{F}\notin\mathcal{U}$. By the Hahn--Banach
theorem there is a continuous real-linear functional $\varphi$ on
$C_{\max}^{*}(G)_{\mathrm{sa}}$ such that 
\[
K\varphi(\mathcal{L}_{F})<\inf_{b\in\mathcal{U}}\varphi(b).
\]
Since $\mathcal{U}+C_{\max}^{*}(G)_{+}=\mathcal{U}$, $\varphi$ is
positive. Applying the GNS construction to its complex-linear extension
and passing to the underlying real Hilbert space gives an orthogonal
representation $\pi$ of $G$ and a vector $\xi$ with 
\[
\varphi((1-g)^{*}(1-g))=\|\pi(g)\xi-\xi\|^{2}.
\]
By hypothesis there is an $X\in\mathcal{C}$ such that 
\[
\varphi(\mathcal{L}_{\mu_{X}})=\sum_{g\in G}\psi(g)\mu_{X}(g)\leq K\sum_{h\in F}\psi(h)=K\varphi(\mathcal{L}_{F}).
\]
Since $\mathcal{L}_{\mu_{X}}\in\mathcal{U}$, this contradicts the
strict separation above.
\end{proof}
For a given $\psi$ in Lemma~\ref{lem:separate}, we construct $X$
from a projection whose overlaps with its translates are controlled
by $\psi$.

Let $L(G)\subset\mathcal{N}$ be a unital inclusion into a von Neumann
algebra with a faithful normal semifinite trace $\operatorname{Tr}_{\mathcal{N}}$.
Let $p\in\mathcal{N}$ be a projection with $\operatorname{Tr}_{\mathcal{N}}(p)=1$
and put $q_{g}=\operatorname{Tr}_{\mathcal{N}}(p\ gpg^{*})$. We shall
require that 
\begin{equation}
\operatorname{Tr}_{\mathcal{N}}(a\,pgpg^{*})=q_{g}\tau(a),\qquad a\in L(G),\quad g\in G.\label{eq:overlap}
\end{equation}
Taking $g=e$ gives $\operatorname{Tr}_{\mathcal{N}}(ap)=\tau(a)$,
so $\operatorname{Tr}_{\mathcal{N}}(a\ gpg^{*})=\tau(g^{*}ag)=\tau(a)$
as well. In particular, $(\operatorname{Tr}_{M_{F}}\otimes\operatorname{Tr}_{\mathcal{N}})(1_{F}\otimes p)=|F|$.

Put $Q=P\wedge(1_{F}\otimes p)$ and define $X\in M_{F}(L(G))$ by
\[
\operatorname{Tr}_{G}(Xa)=(\operatorname{Tr}_{M_{F}}\otimes\operatorname{Tr}_{\mathcal{N}})(Qa),\qquad\forall a\in M_{F}(L(G)).
\]
Since $Q\leq1_{F}\otimes p$, the functional on the right is positive
and dominated by $\operatorname{Tr}_{G}$. Thus $0\leq X\leq1$. Moreover,
$Q\leq P$, so $\operatorname{Tr}_{G}(X(1-P))=0$. Hence $0\leq X\leq P$
and thus $PX=X$.

Since $\psi(g)\leq e^{\psi(g)}-1$, the following lemma gives the
required estimate on $\sum_{g\in G}\psi(g)\mu_{X}(g)$.
\begin{lem}
\label{lem:cutenergy} Let $\psi:G\to[0,\infty)$ be given. Suppose
that $p$ is chosen so that \eqref{eq:overlap} holds and $q_{g}\leq e^{-\psi(g)}$
for all $g\in G$. Then 
\[
\sum_{g\in G}(e^{\psi(g)}-1)\mu_{X}(g)\leq\operatorname{Tr}_{G}(X-X^{2})\leq\operatorname{Tr}_{G}(P-X).
\]
\end{lem}

\begin{proof}
For $g,j\in F$ and $h\in G$ we have 
\[
X_{g,j}(h)=\operatorname{Tr}_{\mathcal{N}}(Q_{g,j}h^{*})=\langle Q_{g,j},php\rangle_{\operatorname{Tr}_{\mathcal{N}}}.
\]
Since 
\[
\langle php,ph'p\rangle_{\operatorname{Tr}_{\mathcal{N}}}=\operatorname{Tr}_{\mathcal{N}}(h(h')^{*}phph^{*})=\mathbf{1}_{\{h=h'\}}q_{h},
\]
the hypothesis implies that the vectors $\eta_{h}=e^{\psi(h)/2}php$
are orthogonal and of norm at most $1$. Recall that $\mu_{X}(h)=\sum_{g,j\in F}|X_{g,j}(h)|^{2}$.
Thus Bessel's inequality gives 
\begin{align*}
\sum_{h\in G}e^{\psi(h)}\mu_{X}(h) & =\sum_{g,j\in F}\sum_{h\in G}\left|\left\langle Q_{g,j},\eta_{h}\right\rangle _{\operatorname{Tr}_{\mathcal{N}}}\right|^{2}\\
 & \leq(\operatorname{Tr}_{M_{F}}\otimes\operatorname{Tr}_{\mathcal{N}})(Q)=\operatorname{Tr}_{G}X.
\end{align*}
Subtracting $\sum_{h}\mu_{X}(h)=\operatorname{Tr}_{G}(X^{2})$ from
both sides and using $X-X^{2}\leq P-X$ completes the proof.
\end{proof}
Since $p$ has trace one, $1-q_{g}=\tfrac{1}{2}\|p-gpg^{*}\|_{2,\operatorname{Tr}_{\mathcal{N}}}^{2}$.
Thus $g\mapsto1-q_{g}$ is conditionally negative definite. To control
$\operatorname{Tr}_{G}(P-X)$ we need upper bounds on these squared
displacements, but only for $g$ in the finite support of $\mathcal{J}$.
\begin{lem}
\label{lem:cuttrace} Suppose that \eqref{eq:overlap} holds and that
the translates $gpg^{*}$, $g\in G$, commute. Write $\mathcal{J}=\sum_{g\in Y}\mathcal{J}(g)g$,
where $Y$ is a nonempty finite subset of $G$, and put $r=\operatorname{Tr}_{G}(1-P)$.
Then 
\[
\operatorname{Tr}_{G}(P-X)\leq r\sum_{g\in Y}(1-q_{g}).
\]
\end{lem}

\begin{proof}
Let $R$ and $R_{p}$ be the range projections of $\mathcal{J}$ and
$\mathcal{J}(1_{F}\otimes p)$, respectively. The corresponding initial
projections are $1-P$ and $1_{F}\otimes p-Q$. By \eqref{eq:overlap}
and polar decomposition, 
\[
(\operatorname{Tr}_{M_{I}}\otimes\operatorname{Tr}_{\mathcal{N}})\big(R(1_{I}\otimes p)R\big)=\operatorname{Tr}_{G}R=\operatorname{Tr}_{G}(1-P)=r.
\]
Consequently, 
\begin{align*}
\operatorname{Tr}_{G}(P-X) & =(\operatorname{Tr}_{M_{F}}\otimes\operatorname{Tr}_{\mathcal{N}})\big((1_{F}\otimes p)P(1_{F}\otimes p)-Q\big)\\
 & =(\operatorname{Tr}_{M_{I}}\otimes\operatorname{Tr}_{\mathcal{N}})\big(R_{p}-R(1_{I}\otimes p)R\big).
\end{align*}
Since $R_{p}=RR_{p}R$ and $R_{p}\leq1_{I}\otimes\bigvee_{g\in Y}gpg^{*}$,
commutativity of the translates gives 
\begin{align*}
R_{p}-R(1_{I}\otimes p)R & \leq R\Big(1_{I}\otimes\Big(\bigvee_{g\in Y}gpg^{*}-p\Big)\Big)R\\
 & \leq\sum_{g\in Y}R\big(1_{I}\otimes((1-p)gpg^{*})\big)R.
\end{align*}
By traciality and \eqref{eq:overlap}, 
\[
(\operatorname{Tr}_{M_{I}}\otimes\operatorname{Tr}_{\mathcal{N}})\Big(R\big(1_{I}\otimes((1-p)gpg^{*})\big)R\Big)=\operatorname{Tr}_{G}(R)(1-q_{g})=r(1-q_{g}),
\]
giving the desired inequality.
\end{proof}
We now produce the projections required by the previous two lemmas.
We realize $e^{-\psi(g)}$ as the inner product of two positive exponential
vectors. 
\begin{lem}
\label{lem:exponential} Let $\pi:G\to O(H)$ be an orthogonal representation,
$\xi\in H$ and $\psi(g)=\|\pi(g)\xi-\xi\|^{2}$. One can choose $\mathcal{N}$
and $p$ as above so that \eqref{eq:overlap} holds, the translates
$gpg^{*}$ commute and 
\[
1-e^{-\psi(g)}\leq\tfrac{1}{2}\|p-gpg^{*}\|_{2,\operatorname{Tr}_{\mathcal{N}}}^{2}\leq\sqrt{2\psi(g)}\qquad(g\in G).
\]
\end{lem}

\begin{proof}
Let $W$ be a standard real Gaussian process on $H$, realized on
a probability space $(\Omega,\mathbb{P})$ with the Gaussian action
$\sigma$ given by $\sigma_{g}(W(\eta))=W(\pi(g)\eta)$. We use the
positive realization of Guichardet's normalized exponential vectors
\cite{Guichardet}. For $\eta\in H$ put 
\[
v_{\eta}=\exp\big(W(\eta)-\|\eta\|^{2}\big).
\]
The Gaussian moment formula gives 
\[
\langle v_{\eta},v_{\eta'}\rangle=e^{\|\eta+\eta'\|^{2}/2-\|\eta\|^{2}-\|\eta'\|^{2}}=e^{-\|\eta-\eta'\|^{2}/2}.
\]
Thus $\|v_{\eta}\|_{2}=1$. Also, $\sigma_{g}(v_{\eta})=v_{\pi(g)\eta}$.

Extend the action trivially on $\mathbb{R}_{+}$ and put 
\[
\mathcal{N}=L^{\infty}(\Omega\times\mathbb{R}_{+})\rtimes_{\sigma}G,\qquad p(\omega,x)=\mathbf{1}_{\{0\leq x\leq v_{\sqrt{2}\,\xi}(\omega)^{2}\}}.
\]
With the canonical semifinite trace induced by $\mathbb{P}$ and Lebesgue
measure we have $\operatorname{Tr}_{\mathcal{N}}(p)=\mathbb{E}v_{\sqrt{2}\,\xi}^{2}=1$.
The translates $gpg^{*}$ belong to $L^{\infty}(\Omega\times\mathbb{R}_{+})$
and hence commute. The canonical conditional expectation onto this
algebra sends $a\in L(G)$ to $\tau(a)1$, which gives \eqref{eq:overlap}.

Since $gpg^{*}$ is the indicator of the subgraph of $v_{\sqrt{2}\,\pi(g)\xi}^{2}$,
\[
q_{g}=\mathbb{E}\min\{v_{\sqrt{2}\,\xi}^{2},v_{\sqrt{2}\,\pi(g)\xi}^{2}\}\leq\langle v_{\sqrt{2}\,\xi},v_{\sqrt{2}\,\pi(g)\xi}\rangle=e^{-\psi(g)}.
\]
On the other hand, by Cauchy--Schwarz, 
\begin{align*}
1-q_{g} & =\tfrac{1}{2}\|v_{\sqrt{2}\,\xi}^{2}-v_{\sqrt{2}\,\pi(g)\xi}^{2}\|_{1}\\
 & \leq\tfrac{1}{2}\|v_{\sqrt{2}\,\xi}-v_{\sqrt{2}\,\pi(g)\xi}\|_{2}\,\|v_{\sqrt{2}\,\xi}+v_{\sqrt{2}\,\pi(g)\xi}\|_{2}\\
 & =\sqrt{1-e^{-2\psi(g)}}\leq\sqrt{2\psi(g)}.
\end{align*}
\end{proof}
\begin{proof}[Proof of Proposition~\ref{prop:kernel}]
With $Y$ and $r$ as in Lemma~\ref{lem:cuttrace}, put $C=1+\sqrt{2}\,r\sum_{g\in Y}|g|_{F}$.
Fix $K>0$ and consider the weakly compact convex subset of $L^{2}(M)$
given by 
\[
\mathcal{C}_{K}=\{X\in M:X\text{ is real},\ 0\leq X\leq P,\ \operatorname{Tr}_{G}(P-X)\leq C^{2}/K\}.
\]

We verify the hypothesis of Lemma~\ref{lem:separate} for $\mathcal{C}_{K}$.
Given an orthogonal representation $\pi:G\to O(H)$ and a vector $\xi\in H$,
put $\psi(g)=\|\pi(g)\xi-\xi\|^{2}$. If $\sum_{g\in F}\psi(g)=0$,
then $\xi$ is $G$-invariant and we can take $X=P$. Otherwise, by
homogeneity we may normalize $\xi$ so that 
\[
\sum_{g\in F}\psi(g)=\frac{C^{2}}{K^{2}}.
\]
Let $\mathcal{N}$ and $p$ be as in the proof of Lemma~\ref{lem:exponential}.
Then \eqref{eq:overlap} holds, the translates of $p$ commute and
\[
q_{g}\leq e^{-\psi(g)},\qquad1-q_{g}\leq\sqrt{2\psi(g)}\leq\frac{\sqrt{2}\,C}{K}|g|_{F},
\]
where the last inequality follows from the triangle inequality.

Recall that $X\in M_{F}(L(G))$ is determined by 
\[
\operatorname{Tr}_{G}(Xa)=(\operatorname{Tr}_{M_{F}}\otimes\operatorname{Tr}_{\mathcal{N}})\big((P\wedge(1_{F}\otimes p))a\big),\qquad\forall a\in M_{F}(L(G)).
\]
Coefficientwise complex conjugation on the Gaussian crossed product
fixes $p$ and, since $\mathcal{J}$ is real, also $P$. Thus $X$
is real. Since $\psi(g)\leq e^{\psi(g)}-1$, Lemmas~\ref{lem:cutenergy}
and~\ref{lem:cuttrace} give 
\[
\sum_{g\in G}\psi(g)\mu_{X}(g)\leq\operatorname{Tr}_{G}(P-X)\leq\frac{\sqrt{2}\,Cr}{K}\sum_{g\in Y}|g|_{F}\leq\frac{C^{2}}{K}=K\sum_{h\in F}\psi(h).
\]
Thus $X\in\mathcal{C}_{K}$ and the required inequality holds.

Lemma~\ref{lem:separate} now gives an $X_{K}\in\mathcal{C}_{K}$
with $\mathcal{L}_{\mu_{X_{K}}}\leq K\mathcal{L}_{F}$. It remains
to arrange that $A$ has support $P$. Put $A=\sum_{n\geq1}2^{-n}X_{nK/2}$.
Then $A$ is real, $0\leq A\leq P$ and by convexity 
\[
\mathcal{L}_{\mu_{A}}\leq\sum_{n\geq1}2^{-n}\mathcal{L}_{\mu_{X_{nK/2}}}\leq\sum_{n\geq1}2^{-n}(nK/2)\mathcal{L}_{F}=K\mathcal{L}_{F}.
\]
The bound $\operatorname{Tr}_{G}(P-X_{nK/2})\leq2C^{2}/(nK)$ gives
$\operatorname{Tr}_{G}(P-A)\leq2C^{2}/K$. Since $\operatorname{supp}A\geq\operatorname{supp}X_{nK/2}\geq X_{nK/2}$
for every $n$, the same bound gives $\operatorname{supp}A=P$ on
letting $n\to\infty$. This proves \eqref{eq:kernelbound} with $C_{\mathcal{J}}=2C^{2}$.
\end{proof}
We now apply Proposition~\ref{prop:kernel} to $\mathcal{J}$ in
\eqref{eq:finite} with $K=1$. By \eqref{eq:columns}, $\mu_{A}(h)=\sum_{g\in F}|c(g)(h)|^{2}$.
Thus \eqref{eq:kernelbound} and \eqref{eq:dimension} give the following.
\begin{cor}
\label{cor:cocycles} If $G$ is infinite and finitely presented,
there exist real cocycles $(c_{j})_{j\in F}$ satisfying \eqref{eq:estimate}
for which $A=(c_{j}(g))_{g,j\in F}\in M_{F}(L(G))$ is positive and
has rank $1+\beta_{1}^{(2)}(G)$. 
\end{cor}

\begin{rem}
\label{rem:stability} We record a stability property of \eqref{eq:estimate}.
For $x\in L(G)$ put $\mu_{x}(h)=|x(h)|^{2}$. Denote by $\mathcal{A}_{F}$
the set of all $x\in L(G)$ for which $\mathcal{L}_{\mu_{x}}\leq K_{x}\mathcal{L}_{F}$
in $C_{\max}^{*}(G)$ for some $K_{x}<\infty$. Then $\mathcal{A}_{F}$
is a $*$-algebra containing $\mathbb{C}G$.

Indeed, let $\pi$ be a unitary representation of $G$ on a Hilbert
space $H$ and let $\xi\in H$. On $\ell^{2}(G)\otimes H$ let $L(G)$
act on the left by $\lambda\otimes\pi$ and on the right by right
multiplication on the first factor. The left action is normal since
$\delta_{h}\otimes v\mapsto\delta_{h}\otimes\pi(h)v$ intertwines
$\lambda\otimes1$ and $\lambda\otimes\pi$. For $\zeta=\delta_{e}\otimes\xi$
put 
\[
p_{\xi}(x)^{2}=\|x\zeta-\zeta x\|^{2}=\sum_{h\in G}|x(h)|^{2}\|\pi(h)\xi-\xi\|^{2}.
\]
 Inversion gives $p_{\xi}(x^{*})=p_{\xi}(x)$, and the Leibniz rule
gives 
\[
p_{\xi}(xy)\leq\|x\|p_{\xi}(y)+p_{\xi}(x)\|y\|.
\]
 The claim follows since the condition on $x$ is precisely that $p_{\xi}(x)^{2}\leq K_{x}\sum_{s\in F}p_{\xi}(s)^{2}$
uniformly in $\pi$ and $\xi$, and it holds for each $s\in F$.

In particular, suppose that $c:G\to\ell^{2}(G,\mathbb{R})$ is a cocycle
satisfying \eqref{eq:estimate} and that $c(s)\in L(G)$ for $s\in F$.
Then $c(s)\in\mathcal{A}_{F}$ for $s\in F$, and hence $c(w)\in\mathcal{A}_{F}$
for every $w\in G$ by the cocycle identity. Right multiplication
by $c(w)^{*}$ commutes with left translations and preserves real
coefficients. Hence $g\mapsto c(g)c(w)^{*}$ is again a real cocycle,
and summing the estimates for $c(s)c(w)^{*}$ over $s\in F$ gives
\eqref{eq:estimate} with a constant that may depend on $w$.
\end{rem}

\section{Integration of cocycles and recovery of the filtration}

\label{sec:sde}

In this section $G$ is any group generated by a finite symmetric
set $F$ and 
\[
c=(c_{j})_{j\in J}:G\longrightarrow\ell^{2}(G,\mathbb{R}^{J})
\]
is a cocycle for a finite multiple of $\lambda$, $1\leq|J|<\infty$.
We shall use the identities 
\begin{equation}
c(g^{-1})(g^{-1}h)=-c(g)(h),\qquad\|c(g^{-1}h)\|^{2}=\|c(h)-c(g)\|^{2}.\label{eq:iden}
\end{equation}

\begin{thm}
\label{thm:flow} Assume that $c$ satisfies \eqref{eq:estimate}.
Let $(S_{j})_{j\in J}$ be part of a countably infinite standard free
semicircular family generating $L(\mathbb{F}_{\infty})$. There are
trace-preserving embeddings 
\[
\Phi_{t}:L(G)\longrightarrow L(G)*L(\mathbb{F}_{\infty}),\qquad t>0,
\]
such that, as $t\downarrow0$, 
\begin{equation}
\left\Vert \Phi_{t}(g)-g-\mathrm{i}\sqrt{t}\sum_{j}(\Delta(c_{j}(g))\#S_{j})g\right\Vert _{2}=O(t),\qquad g\in F.\label{eq:flow}
\end{equation}
\end{thm}

We divide the proof of Theorem~\ref{thm:flow} into three lemmas.
We first construct the unitaries $V_{g}(t)$ without assuming \eqref{eq:estimate}.

Let $(\widetilde{S}_{h,j})_{h\in G,j\in J}$ be freely independent
free Brownian motions generating $\mathcal{W}_{t}$ up to time $t$.
For each $g$ take the free unitary Brownian motion of speed $\|c(g)\|^{2}$
given by 
\[
dV_{g}=\mathrm{i}\sum_{h,j}c_{j}(g)(h)\,d\widetilde{S}_{h,j}\,V_{g}-\tfrac{1}{2}\|c(g)\|^{2}V_{g}\,dt,\qquad V_{g}(0)=1.
\]
Put 
\[
S_{h,j}(t)=\int_{0}^{t}V_{h}(s)^{*}\,d\widetilde{S}_{h,j}(s)\,V_{h}(s),\qquad\mathcal{B}_{t}=W^{*}(S_{h,j}(s):s\leq t,\ h\in G,\ j\in J).
\]

\begin{lem}
\label{lem:unitary} The $S_{h,j}$ are freely independent free Brownian
motions for the filtration $(\mathcal{W}_{t})_{t}$. There is a trace-preserving
action $\sigma$ of $G$ on $\bigvee_{t\geq0}\mathcal{W}_{t}$ leaving
each $\mathcal{W}_{t}$ invariant such that 
\[
\sigma_{g}(S_{h,j})=S_{gh,j},\qquad V_{gh}(t)=V_{g}(t)\sigma_{g}(V_{h}(t)).
\]
For each $t>0$ the map $g\mapsto V_{g}(t)g$ gives a trace-preserving
embedding of $L(G)$ into $\mathcal{W}_{t}\rtimes_{\sigma}G$. Moreover,
\[
\mathcal{B}_{t}\rtimes_{\sigma}G=L(G)*W^{*}(S_{e,j}(s):s\leq t,\ j\in J),
\]
where the identification fixes $L(G)$ pointwise.
\end{lem}

\begin{proof}
The first assertion follows from freeness, since conjugating each
increment by a unitary in the past preserves the joint law of the
increments and the past.

For each $g\in G$ the same argument gives compatible trace-preserving
endomorphisms $\sigma_{g}$ of the algebras $\mathcal{W}_{t}$, determined
by 
\[
\sigma_{g}(d\widetilde{S}_{h,j})=V_{g}^{*}\,d\widetilde{S}_{gh,j}\,V_{g}.
\]
By the free Itô formula \cite{BS} and $c(gh)-c(g)=\lambda_{g}c(h)$,
the process $V_{g}^{*}V_{gh}$ satisfies the equation for $V_{h}$
with $d\widetilde{S}_{h',j}$ replaced by $\sigma_{g}(d\widetilde{S}_{h',j})$.
Uniqueness for this linear equation gives $\sigma_{g}(V_{h})=V_{g}^{*}V_{gh}$.
Substituting in the defining formulas gives $\sigma_{g}\sigma_{h}=\sigma_{gh}$
and $\sigma_{g}(S_{h,j})=S_{gh,j}$. In particular,
\[
\tau(V_{g}(t)^{*}V_{h}(t))=\tau(V_{g^{-1}h}(t))=e^{-t\|c(g^{-1}h)\|^{2}/2}.
\]
It follows that the map $g\mapsto V_{g}(t)g\in\mathcal{W}_{t}\rtimes_{\sigma}G$
is a unitary representation of $G$, and $\tau(V_{g}(t)g)=0$ for
$g\ne e$. Since $S_{h,j}=hS_{e,j}h^{*}$, the $G$-translates of
$W^{*}(S_{e,j}(s):s\leq t,\ j\in J)$ are freely independent and generate
$\mathcal{B}_{t}$. Thus $L(G)$ and $W^{*}(S_{e,j}(s):s\leq t,\ j\in J)$
are free and generate $\mathcal{B}_{t}\rtimes_{\sigma}G$.
\end{proof}
To prove Theorem~\ref{thm:flow}, we would like to take $\Phi_{t}(g)=V_{g}(t)g$.
The $S_{h,j}$ are freely independent free Brownian motions, but a
priori $\mathcal{B}_{t}$ could be a proper subalgebra of $\mathcal{W}_{t}$.
If it were to happen that $V_{g}(t)\notin\mathcal{B}_{t}$, then $V_{g}(t)g$
would lie outside the free product in Lemma~\ref{lem:unitary}, since
$(\mathcal{B}_{t}\rtimes_{\sigma}G)\cap\mathcal{W}_{t}=\mathcal{B}_{t}$.
Our aim is to prove that this cannot happen.

Recall that $\mu(h)=\sum_{g\in F}|c(g)(h)|^{2}$. In the proof of
Theorem~\ref{thm:flow} we use the following estimate first with
$\mathcal{D}=\mathcal{B}_{t}$ to prove $\mathcal{B}_{t}=\mathcal{W}_{t}$
and another time with $\mathcal{D}=\mathbb{C}1$ to prove \eqref{eq:rotation}.
\begin{lem}
\label{lem:jones} Assume that the cocycle $c$ satisfies \eqref{eq:estimate}.
Fix $t\geq0$ and suppose that $\sigma$ extends to a trace-preserving
action of $G$ on a tracial von Neumann algebra $\widehat{\mathcal{W}}_{t}\supseteq\mathcal{W}_{t}$
with the same trace on $\mathcal{W}_{t}$. For every $G$-invariant
von Neumann subalgebra $\mathcal{D}\subset\widehat{\mathcal{W}}_{t}$
the function $g\mapsto\operatorname{dist}_{2}(V_{g}(t),\mathcal{D})$
is symmetric and subadditive. Moreover,
\begin{equation}
\sum_{g\in G}\mu(g)\operatorname{dist}_{2}(V_{g}(t),\mathcal{D})^{2}\leq K\sum_{h\in F}\operatorname{dist}_{2}(V_{h}(t),\mathcal{D})^{2}.\label{eq:jones}
\end{equation}
\end{lem}

\begin{proof}
The $G$-action $\sigma$ extends to the basic construction $\mathcal{D}\subset\widehat{\mathcal{W}}_{t}\subset\langle\widehat{\mathcal{W}}_{t},e_{\mathcal{D}}\rangle$,
fixing the Jones projection $e_{\mathcal{D}}$ and preserving the
canonical trace $\operatorname{Tr}$. By the identity for $V_{gh}$
in Lemma~\ref{lem:unitary},
\[
\rho_{t,\mathcal{D}}(g)T=V_{g}(t)\sigma_{g}(T)V_{g}(t)^{*}
\]
gives a unitary representation of $G$ on $L^{2}(\langle\widehat{\mathcal{W}}_{t},e_{\mathcal{D}}\rangle,\operatorname{Tr})$.
Since $e_{\mathcal{D}}V_{g}(t)e_{\mathcal{D}}=E_{\mathcal{D}}(V_{g}(t))e_{\mathcal{D}}$
and $\operatorname{Tr}(xe_{\mathcal{D}})=\tau(x)$ for $x\in\widehat{\mathcal{W}}_{t}$,
\begin{align*}
\tfrac{1}{2}\|\rho_{t,\mathcal{D}}(g)e_{\mathcal{D}}-e_{\mathcal{D}}\|_{2,\operatorname{Tr}}^{2} & =1-\langle\rho_{t,\mathcal{D}}(g)e_{\mathcal{D}},e_{\mathcal{D}}\rangle_{\operatorname{Tr}}\\
 & =1-\|E_{\mathcal{D}}(V_{g}(t))\|_{2}^{2}=\operatorname{dist}_{2}(V_{g}(t),\mathcal{D})^{2}.
\end{align*}
This proves symmetry. Subadditivity follows from unitarity and the
triangle inequality for the three points $e_{\mathcal{D}}$, $\rho_{t,\mathcal{D}}(g)e_{\mathcal{D}}$
and $\rho_{t,\mathcal{D}}(gh)e_{\mathcal{D}}$. Applying \eqref{eq:estimate}
to $e_{\mathcal{D}}$ in this representation gives 
\[
\tfrac{1}{2}\sum_{g\in G}\mu(g)\|\rho_{t,\mathcal{D}}(g)e_{\mathcal{D}}-e_{\mathcal{D}}\|_{2,\operatorname{Tr}}^{2}\leq\tfrac{K}{2}\sum_{h\in F}\|\rho_{t,\mathcal{D}}(h)e_{\mathcal{D}}-e_{\mathcal{D}}\|_{2,\operatorname{Tr}}^{2},
\]
which is precisely \eqref{eq:jones}.
\end{proof}
\begin{lem}
\label{lem:ident} Assume that \eqref{eq:estimate} holds. Then $\mathcal{B}_{t}=\mathcal{W}_{t}$
for every $t\geq0$.
\end{lem}

\begin{proof}
Put 
\[
X_{g}(t)=E_{\mathcal{B}_{t}}(V_{g}(t)),\qquad q_{t}(g)=\|V_{g}(t)-X_{g}(t)\|_{2}^{2}=1-\|X_{g}(t)\|_{2}^{2}.
\]
We shall show that $q_{t}(g)=0$ for every $g\in G$ and $t\geq0$.

Since $d\widetilde{S}_{h,j}=V_{h}\,dS_{h,j}\,V_{h}^{*}$ and $V_{h}^{*}V_{g}=\sigma_{h}(V_{h^{-1}g})$,
projecting the integral equation for $V_{g}$ onto $\mathcal{B}_{t}$
gives 
\begin{equation}
X_{g}(t)=e^{-t\|c(g)\|^{2}/2}1+\mathrm{i}\sum_{h,j}c_{j}(g)(h)\int_{0}^{t}e^{-(t-s)\|c(g)\|^{2}/2}X_{h}(s)\,dS_{h,j}(s)\,\sigma_{h}(X_{h^{-1}g}(s)).\label{eq:projected}
\end{equation}
Indeed, for $D,D'\in\mathcal{W}_{s}$ and an increment $\delta S_{h,j}$
in $(s,t]$, freeness implies
\[
E_{\mathcal{B}_{t}}(D)=E_{\mathcal{B}_{s}}(D),\qquad E_{\mathcal{B}_{t}}(D\,\delta S_{h,j}\,D')=E_{\mathcal{B}_{s}}(D)\,\delta S_{h,j}\,E_{\mathcal{B}_{s}}(D').
\]
Applying these identities to step-function approximations and using
the equivariance of $E_{\mathcal{B}_{s}}$ and the free Itô isometry,
we obtain \eqref{eq:projected}.

Applying the free Itô isometry to the difference between the integral
equation for $V_{g}$ and its projection \eqref{eq:projected} gives
\begin{align}
q_{t}(g) & =\int_{0}^{t}e^{-(t-s)\|c(g)\|^{2}}\sum_{h}|c(g)(h)|^{2}\big[1-(1-q_{s}(h))(1-q_{s}(h^{-1}g))\big]\,ds\nonumber \\
 & \leq\int_{0}^{t}\sum_{h}|c(g)(h)|^{2}\big(q_{s}(h)+q_{s}(h^{-1}g)\big)\,ds.\label{eq:split}
\end{align}

By Lemma~\ref{lem:jones} with $\mathcal{D}=\mathcal{B}_{t}$, the
function $q_{t}(g)=\operatorname{dist}_{2}(V_{g}(t),\mathcal{B}_{t})^{2}$
is symmetric. Put $D(t)=\sum_{g\in F}q_{t}(g)$. Summing \eqref{eq:split}
over $g\in F$ gives 
\begin{align*}
D(t) & \leq\int_{0}^{t}\sum_{g\in F,h\in G}|c(g)(h)|^{2}\big(q_{s}(h)+q_{s}(h^{-1}g)\big)\,ds\\
 & =2\int_{0}^{t}\sum_{h}\mu(h)q_{s}(h)\,ds\leq2K\int_{0}^{t}D(s)\,ds.
\end{align*}
The first equality follows from \eqref{eq:iden} and the symmetry
of $F$ and $q_{s}$, and the last inequality from \eqref{eq:jones}.
The integral form of Gronwall's inequality now gives $D(t)=0$. Thus
$V_{h}(t)\in\mathcal{B}_{t}$ for every $h\in F$. Since $\mathcal{B}_{t}$
is $\sigma$-invariant, the identity $V_{gh}(t)=V_{g}(t)\sigma_{g}(V_{h}(t))$
gives \eqref{eq:recover} by induction on word length. Finally, $d\widetilde{S}_{h,j}=V_{h}\,dS_{h,j}\,V_{h}^{*}$
gives $\mathcal{W}_{t}=\mathcal{B}_{t}$.
\end{proof}
\begin{proof}[Proof of Theorem~\ref{thm:flow}]
Fix $t>0$. By Lemmas~\ref{lem:unitary} and~\ref{lem:ident} we
may identify $\mathcal{W}_{t}\rtimes_{\sigma}G$ with $L(G)*L(\mathbb{F}_{\infty})$,
fixing $L(G)$ pointwise and sending $t^{-1/2}S_{e,j}(t)$ to $S_{j}$.
Indeed, extend the orthonormal family $(t^{-1/2}\mathbf{1}_{[0,t]}\otimes e_{j})_{j\in J}$
to an orthonormal basis of $L^{2}([0,t];\mathbb{R}^{J})$. Under this
identification put $\Phi_{t}(g)=V_{g}(t)g$.

Since $\|V_{g}(s)-1\|_{2}^{2}=2(1-e^{-s\|c(g)\|^{2}/2})\leq s\|c(g)\|^{2}$,
the equation for $V_{g}$ and the free Itô isometry give 
\[
\Phi_{t}(g)=g+\mathrm{i}\sum_{h,j}c_{j}(g)(h)\widetilde{S}_{h,j}(t)g+O(t)\quad\text{in }L^{2},\qquad g\in F.
\]
Indeed, the drift has norm at most $t\|c(g)\|^{2}/2$ and the squared
$L^{2}$-norm of the stochastic remainder is $\|c(g)\|^{2}\int_{0}^{t}\|V_{g}(s)-1\|_{2}^{2}\,ds$.

Since $S_{h,j}(t)=\sqrt{t}\,hS_{j}h^{*}$, \eqref{eq:flow} is equivalent
to the same estimate with $S_{h,j}(t)$ in place of $\widetilde{S}_{h,j}(t)$.
It is therefore sufficient to show that
\[
\varepsilon_{g}(t)=\left\Vert \sum_{h,j}c_{j}(g)(h)\big(\widetilde{S}_{h,j}(t)-S_{h,j}(t)\big)\right\Vert _{2}=O(t),\qquad g\in F.
\]
Since $\tau(d\widetilde{S}_{h,j}\,dS_{h,j})=|\tau(V_{h})|^{2}\,dt$
and $\operatorname{dist}_{2}(V_{h}(s),\mathbb{C}1)^{2}=1-|\tau(V_{h}(s))|^{2}=1-e^{-s\|c(h)\|^{2}}$,
the free Itô isometry and Lemma~\ref{lem:jones} with $\mathcal{D}=\mathbb{C}1$
give 
\begin{align*}
\sum_{g\in F}\varepsilon_{g}(t)^{2} & =2\int_{0}^{t}\sum_{h}\mu(h)\operatorname{dist}_{2}(V_{h}(s),\mathbb{C}1)^{2}\,ds\\
 & \leq2K\int_{0}^{t}\sum_{g\in F}(1-e^{-s\|c(g)\|^{2}})\,ds\leq Kt^{2}\sum_{g\in F}\|c(g)\|^{2},
\end{align*}
as claimed.
\end{proof}
\begin{rem}
\label{rem:splits}Consider the continuous-time Markov process on
finite sequences in $G$ in which each entry $g$ splits into $(h,h^{-1}g)$
at rate $|c(g)(h)|^{2}$, with independent Poisson clocks. Each split
preserves the ordered product. Deleting identity entries and suppressing
splits that insert them gives Dąbrowski's chain \cite[Notation~40 and Corollary~41]{D}.
Under $\mathbb{P}_{g}$ the process starts at $(g)$. Let $J_{t}$
count the splits by time $t$, with $J_{t}=\infty$ in case of explosion.

For $n\geq0$, $\mathbb{P}_{g}(J_{t}=n)$ is the squared $L^{2}$-norm
of the component of $X_{g}(t)$ in the $n$-th Wigner chaos of $(S_{h,j})_{h,j}$
(see \cite{BS}). Indeed, in \eqref{eq:projected} the constant term
has squared norm $e^{-t\|c(g)\|^{2}}$, the probability of no split.
If $A,B\in L^{2}(\mathcal{B}_{s})$ belong to the Wigner chaoses of
degrees $a$ and $b$, respectively, the increment $A\,dS_{h,j}(s)\,B$
gives a component of degree $a+1+b$ with the latest time $s$ in
position $a+1$. Different positions give orthogonal contributions.
Since $\sigma_{h}$ preserves each Wigner chaos, the Itô isometry
gives the same recursion for the squared norms of the Wigner chaos
components as conditioning on the first split at time $t-s$ gives
for $\mathbb{P}_{g}(J_{t}=n)$. Summing over $n$, we obtain 
\[
\|E_{\mathcal{B}_{t}}(V_{g}(t))\|_{2}^{2}=\mathbb{P}_{g}(J_{t}<\infty).
\]
Thus, (without relying on \eqref{eq:estimate}), 
\begin{equation}
\mathbb{P}_{g}(J_{t}=\infty)=q_{t}(g)=\operatorname{dist}_{2}(V_{g}(t),\mathcal{B}_{t})^{2}.\label{eq:survive}
\end{equation}
In particular, \eqref{eq:recover} is equivalent to nonexplosion for
every initial $g\in G$.
\end{rem}

\section{Proof of Theorem~\ref{thm:main}}\label{sec:pack}

Given the results of \S\ref{sec:sde}, Theorem~\ref{thm:main} can
be deduced from \cite[Theorem~16]{Lower}. For completeness, we give
a self-contained proof using the following packing estimate.
\begin{prop}
\label{prop:packing} Let $X=(X_{i})_{i=1}^{n}$ be a self-adjoint
tuple such that $M=W^{*}(X)$ embeds trace preservingly into $R^{\omega}$.
Put $B=M\mathbin{\overline{\otimes}}M^{\mathrm{op}}$ with its product
trace $\tau_{B}$. Let $S=(S_{j})_{j\geq1}$ be a standard free semicircular
family free from $M$. For $T\in M_{n\times\ell}(B)$ put $V_{i}=\sum_{j=1}^{\ell}T_{i,j}\#S_{j}$.
Suppose that for some $C<\infty$ and every sufficiently small $\varepsilon>0$
there is a self-adjoint tuple $Y_{\varepsilon}\in W^{*}(X,S)^{n}$
with the same joint law as $X$ and
\[
\|Y_{\varepsilon}-X-\varepsilon V\|_{2}\leq C\varepsilon^{2}.
\]
Then
\[
\delta_{0}(X)\geq\dim_{B}\overline{\sum_{i=1}^{n}MV_{i}M}^{\,L^{2}}=\operatorname{rank}_{B}T.
\]
\end{prop}

\begin{proof}
By freeness the map $(b_{j})_{j=1}^{\ell}\mapsto\sum_{j=1}^{\ell}b_{j}\#S_{j}$
is an isometry from $L^{2}(B)^{\ell}$ onto the closed $M$-bimodule
generated by $S_{1},\ldots,S_{\ell}$. It identifies the closed bimodule
generated by the $V_{i}$ with the closed left $B$-span of the rows
of $T$, of dimension $(\operatorname{Tr}\otimes\tau_{B})(\operatorname{supp}|T|)=\operatorname{rank}_{B}T$.

Fix $R_{0}>\max\{2,\|X_{1}\|,\ldots,\|X_{n}\|\}$. Denote by $\operatorname{tr}_{N}$
the normalized trace on $N\times N$ matrices. For $m\in\mathbb{N}$
and $\gamma>0$ let 
\[
\Gamma_{R_{0}}(X;m,N,\gamma)=\bigcap_{k=1}^{m}\ \bigcap_{\substack{p\ \mathrm{monomial}\\
\deg p=k
}
}\left\{ x\in(M_{N}(\mathbb{C})_{\mathrm{sa}})_{\|\cdot\|\leq R_{0}}^{n}:\left|\operatorname{tr}_{N}(p(x))-\tau(p(X))\right|<\gamma\right\} 
\]
be Voiculescu's microstate space. Following \cite[Definition~2.1]{Jung},
write $P_{a}(E)$ for the maximum number of pairwise disjoint open
balls of radius $a$ with centers in $E$, using the norm $\|x\|_{2}=(\sum_{i}\operatorname{tr}_{N}(x_{i}^{2}))^{1/2}$.
Put
\[
\mathbb{P}_{a,R_{0}}(X)=\inf_{m\in\mathbb{N},\,\gamma>0}\limsup_{N\to\infty}N^{-2}\log P_{a}(\Gamma_{R_{0}}(X;m,N,\gamma)).
\]
By Jung's packing formula \cite[Remark~2.3 and Corollary~2.4]{Jung},
\[
\delta_{0}(X)=\limsup_{a\downarrow0}\frac{\mathbb{P}_{a,R_{0}}(X)}{|\log a|}.
\]
By embeddability, $0\leq\delta_{0}(X)\leq n$. It suffices to show
that for each $0<d<\operatorname{rank}_{B}T$ there are $b,c>0$ such
that for all sufficiently small $\varepsilon$,
\begin{equation}
\mathbb{P}_{\varepsilon^{2},R_{0}}(X)\geq\mathbb{P}_{b\varepsilon,R_{0}}(X)+d\log(c/\varepsilon).\label{eq:packing}
\end{equation}
Indeed, since $|\log(b\varepsilon)|\sim\log(c/\varepsilon)\sim|\log\varepsilon|$
as $\varepsilon\downarrow0$,
\[
2\delta_{0}(X)=\limsup_{\varepsilon\downarrow0}\frac{\mathbb{P}_{\varepsilon^{2},R_{0}}(X)}{|\log\varepsilon|}\geq\limsup_{\varepsilon\downarrow0}\frac{\mathbb{P}_{b\varepsilon,R_{0}}(X)}{|\log\varepsilon|}+d=\delta_{0}(X)+d,
\]
whence $\delta_{0}(X)\geq d$.

Choose $\lambda>0$ so that $e_{T}=\mathbf{1}_{(2\lambda,\infty)}(|T|)$
satisfies $(\operatorname{Tr}\otimes\tau_{B})(e_{T})>d$. Choose a
matrix $Q=Q_{\varepsilon}$ of polynomial tensors in $X$ with $\|Q(X)-T\|_{2}<\varepsilon$.
Since $V$ is the $L^{2}$-limit of $(Y_{\varepsilon}-X)/\varepsilon$,
it is self-adjoint. Thus each entry of $T$ is fixed by the conjugate-linear
involution $a\otimes b^{\mathrm{op}}\mapsto b\otimes a^{\mathrm{op}}$.
Symmetrizing $Q$ entrywise, we may therefore assume that $Q(x)\#H$
is self-adjoint for all self-adjoint $x,H$.

Put $e_{Q}=\mathbf{1}_{(\lambda,\infty)}(|Q(X)|)$ and $e_{0}=e_{T}\wedge(1-e_{Q})$.
Since $\lambda\|e_{0}\|_{2}\leq\|(T-Q(X))e_{0}\|_{2}<\varepsilon$,
we have for small $\varepsilon$
\[
(\operatorname{Tr}\otimes\tau_{B})(e_{Q})\geq(\operatorname{Tr}\otimes\tau_{B})(e_{T})-\|e_{0}\|_{2}^{2}\geq(\operatorname{Tr}\otimes\tau_{B})(e_{T})-\varepsilon^{2}/\lambda^{2}>d.
\]
It follows that for sufficiently accurate microstates $x$ of $X$,
the real-linear map
\[
Q_{x}:(M_{N}(\mathbb{C})_{\mathrm{sa}})^{\ell}\longrightarrow(M_{N}(\mathbb{C})_{\mathrm{sa}})^{n},\qquad H\longmapsto Q(x)\#H
\]
has at least $dN^{2}$ singular values greater than $\lambda$. Indeed,
for fixed $Q$ the moments of $Q_{x}^{*}Q_{x}$ with respect to $N^{-2}\operatorname{Tr}$
converge to those of $Q(X)^{*}Q(X)$ as $x$ tends to $X$ in moments.
To see this, complexify $Q_{x}$ and use the fact that the normalized
trace of $y\mapsto ayb^{*}$ on $M_{N}(\mathbb{C})$ is $\operatorname{tr}_{N}(a)\operatorname{tr}_{N}(b^{*})$.
Since the cutoff bounds $\|Q_{x}\|$ for fixed $Q$, the spectral
measures of $|Q_{x}|$ converge weakly to that of $|Q(X)|$. The assertion
follows by considering the open interval $(\lambda,\infty)$.

For each $N$ let $(H_{j})_{j\geq1}$ be independent $N\times N$
GUE matrices normalized by $\mathbb{E}\operatorname{tr}_{N}(H_{j}^{2})=1$.
The tuple $H=(H_{1},\ldots,H_{\ell})$ has covariance $N^{-2}I$ in
the above norm. Projecting onto $p=\lceil dN^{2}\rceil$ of the corresponding
left singular directions and bounding the Gaussian density by its
maximum gives, for every center $z$ and radius $r>0$,
\[
\Pr(\|Q_{x}H-z\|_{2}\leq r)\leq\left(\frac{N}{\lambda\sqrt{2\pi}}\right)^{p}\frac{\pi^{p/2}r^{p}}{\Gamma(1+p/2)}\leq\left(\frac{\sqrt{e}\,r}{\lambda\sqrt{d}}\right)^{p}.
\]

Fix $m\in\mathbb{N}$ and $\gamma>0$. We claim that for some $r\geq\ell$
and all $N\geq r$, each $(x,H_{1},\ldots,H_{r})\in\Gamma_{R_{0}}(X,S_{1},\ldots,S_{r};r,N,1/r)$
admits $y\in\Gamma_{R_{0}}(X;m,N,\gamma)$ such that
\[
\|y-x-\varepsilon Q_{x}H\|_{2}\leq(C+2)\varepsilon^{2},\qquad\|y-x\|_{2}\leq L\varepsilon,\qquad L=\|V\|_{2}+2.
\]
Otherwise, for each $r\geq\ell$ choose a counterexample $(x^{(r)},H_{1}^{(r)},\ldots,H_{r}^{(r)})$
of size $N_{r}\geq r$, setting $H_{j}^{(r)}=0$ for $j>r$. Fix a
free ultrafilter $\omega$. The map $X\mapsto(x^{(r)})_{\omega},\quad S_{j}\mapsto(H_{j}^{(r)})_{\omega}$
then gives a trace-preserving embedding $W^{*}(X,S)\hookrightarrow\prod_{\omega}M_{N_{r}}(\mathbb{C})$
into the tracial ultraproduct of matrices. Since $Y_{\varepsilon}$
has the same law as $X$, we may represent its image by self-adjoint
tuples $y^{(r)}$ with $\|y_{i}^{(r)}\|\leq R_{0}$. Now
\[
\|Y_{\varepsilon}-X-\varepsilon Q(X)\#(S_{j})_{j=1}^{\ell}\|_{2}\leq(C+1)\varepsilon^{2},\qquad\|Y_{\varepsilon}-X\|_{2}\leq\varepsilon\|V\|_{2}+C\varepsilon^{2}<L\varepsilon.
\]
Thus for $\omega$-almost all $r$ we have $y^{(r)}\in\Gamma_{R_{0}}(X;m,N_{r},\gamma)$
satisfying both estimates, a contradiction. With $r$ now fixed, take
$m'$ sufficiently large and $\gamma'>0$ sufficiently small. For
all sufficiently large $N$ and for every $x\in\Gamma_{R_{0}}(X;m',N,\gamma')$
the tuple $(x,H_{1},\ldots,H_{r})$ satisfies the joint microstate
condition above with probability at least $1/2$. Indeed, otherwise
we could choose a sequence of uniformly bounded tuples converging
to $X$ in moments, with matrix sizes tending to infinity, for which
these probabilities remain below $1/2$, contradicting asymptotic
freeness \cite[Section~4.2]{MingoSp} and the Bai--Yin theorem $(\|H_{j}\|\to2<R_{0})$.

We now prove \eqref{eq:packing}. Fix $N$ sufficiently large and
$x\in\Gamma_{R_{0}}(X;m',N,\gamma')$. Take a maximal family of disjoint
open balls of radius $\varepsilon^{2}$ with centers in $\Gamma_{R_{0}}(X;m,N,\gamma)$
within $L\varepsilon$ of $x$. Write $\mathcal{Y}_{x}$ for the set
of centers. By maximality, every $y\in\Gamma_{R_{0}}(X;m,N,\gamma)$
within $L\varepsilon$ of $x$ lies within $2\varepsilon^{2}$ of
some $y_{0}\in\mathcal{Y}_{x}$. The union bound and the Gaussian
estimate for each fixed $y_{0}$ give
\[
\frac{1}{2}\leq\sum_{y_{0}\in\mathcal{Y}_{x}}\Pr\left(\left\Vert Q_{x}H-\frac{y_{0}-x}{\varepsilon}\right\Vert _{2}\leq(C+4)\varepsilon\right)\leq|\mathcal{Y}_{x}|\left(\frac{\varepsilon}{c}\right)^{dN^{2}},
\]
where $c=\lambda\sqrt{d/e}/(C+4)$. Thus $|\mathcal{Y}_{x}|\geq\tfrac{1}{2}(c/\varepsilon)^{dN^{2}}$.
Take $b=2L+2$ and let $x$ run over the centers of a largest family
of disjoint open balls of radius $b\varepsilon$ with centers in $\Gamma_{R_{0}}(X;m',N,\gamma')$.
These centers are at least $b\varepsilon$ apart, so all the resulting
$\varepsilon^{2}$-balls are pairwise disjoint. Thus
\[
P_{\varepsilon^{2}}(\Gamma_{R_{0}}(X;m,N,\gamma))\geq\tfrac{1}{2}(c/\varepsilon)^{dN^{2}}P_{b\varepsilon}(\Gamma_{R_{0}}(X;m',N,\gamma')).
\]
Hence
\begin{align*}
 & \limsup_{N\to\infty}N^{-2}\log P_{\varepsilon^{2}}(\Gamma_{R_{0}}(X;m,N,\gamma))\\
 & \quad\geq\limsup_{N\to\infty}N^{-2}\log P_{b\varepsilon}(\Gamma_{R_{0}}(X;m',N,\gamma'))+d\log(c/\varepsilon)\\
 & \quad\geq\mathbb{P}_{b\varepsilon,R_{0}}(X)+d\log(c/\varepsilon).
\end{align*}
Taking the infimum over $m$ and $\gamma$ gives \eqref{eq:packing}.
\end{proof}
\begin{thm}
\label{thm:dimension} Let $G$ be an infinite finitely presented
group. Assume that $L(G)$ embeds, trace preservingly, into an ultrapower
of the hyperfinite $\mathrm{II}_{1}$ factor. For a finite symmetric
generating set $F$ of $G$, put $U=(g)_{g\in F}$ and $X=(\operatorname{Re}U,\operatorname{Im}U)$.
Then 
\[
\delta_{0}(X)=\delta_{0}(\mathbb{C}G)=1+\beta_{1}^{(2)}(G).
\]
\end{thm}

\begin{proof}
Put $M=L(G)$ and $B=M\mathbin{\overline{\otimes}}M^{\mathrm{op}}$
with its product trace $\tau_{B}$. Take $A$ and the cocycles of
Corollary~\ref{cor:cocycles} and let $(S_{j})_{j\in F}$ be as in
Theorem~\ref{thm:flow}. For $g\in F$ put 
\[
D_{g}=\sum_{j\in F}\Delta(A_{g,j})\#S_{j},\qquad Z_{g}=\mathrm{i}D_{g}g.
\]
Since $A$ is real, $D_{g}=D_{g}^{*}$. By Theorem~\ref{thm:flow}
the tuple $\Phi_{\varepsilon^{2}}(X)$ has the same joint law as $X$
and 
\[
\Phi_{\varepsilon^{2}}(X)=X+\varepsilon(\operatorname{Re}Z,\operatorname{Im}Z)+O(\varepsilon^{2})\quad\text{in }L^{2}.
\]
The entries of $(\operatorname{Re}Z,\operatorname{Im}Z)$ are linear
combinations of the $S_{j}$ with coefficients in $B$ acting by $\#$.
Since $M=W^{*}(X)$ embeds into $R^{\omega}$, Proposition~\ref{prop:packing}
gives
\[
\delta_{0}(X)\geq\dim_{B}\mathcal{H},
\]
where $\mathcal{H}$ is the closed $M$-bimodule generated by the
entries of $(\operatorname{Re}Z,\operatorname{Im}Z)$. This is also
the bimodule generated by the $D_{g}$, since $Z_{g}^{*}=-\mathrm{i}g^{*}D_{g}$
and $D_{g}=-\mathrm{i}Z_{g}g^{*}$.

The isometry in the proof of Proposition~\ref{prop:packing} identifies
$\mathcal{H}$ with the closed left $B$-span of the rows of $\Delta(A)$,
where $\Delta$ acts entrywise. Since $A\geq0$, this is $L^{2}(B)^{F}\Delta(\operatorname{supp}A)$.
As $\Delta$ preserves the trace, we get 
\[
\dim_{B}\mathcal{H}=(\operatorname{Tr}\otimes\tau_{B})(\Delta(\operatorname{supp}A))=\operatorname{rank}_{L(G)}A=1+\beta_{1}^{(2)}(G).
\]
The reverse inequality follows from $\delta_{0}(X)\leq\delta^{*}(X)=1+\beta_{1}^{(2)}(G)$
by \cite{BCG,MS}. 
\end{proof}

\subsection{A weakening of the requirement of finite presentation}\label{sec:extensions}

The proofs of Corollary~\ref{cor:cocycles} and Theorem~\ref{thm:dimension}
use finite presentation of $G$ only to obtain \eqref{eq:finite}.
In both statements one may therefore replace finite presentation by
the assumption that $G$ is finitely generated and that \eqref{eq:finite}
holds for some finite set $\mathcal{R}$ of words representing the
identity in $G$. For example, this condition holds in either of the
following cases. 
\begin{enumerate}
\item Let $\mathbb{F}$ be the free group on $F$ and $N$ the kernel of
the natural map $\mathbb{F}\to G$. The relation module is the abelianization
$N_{{\rm ab}}=N/[N,N]$ with the action of $G$ induced by conjugation
in $\mathbb{F}$. Suppose that $N_{{\rm ab}}\otimes_{\mathbb{Z}}\mathbb{Q}$
is finitely generated as a $\mathbb{Q}G$-module. The restriction
to $N$ of any cocycle on $\mathbb{F}$ with coefficients pulled back
from $G$ induces a $G$-equivariant homomorphism on $N_{{\rm ab}}$.
Since $F$ is symmetric, the words in $F$ representing the identity
in $G$ normally generate $N$. Thus \eqref{eq:finite} holds for
any finite set $\mathcal{R}$ of such words whose images generate
$N_{{\rm ab}}\otimes_{\mathbb{Z}}\mathbb{Q}$ as a $\mathbb{Q}G$-module. 
\item Suppose that the von Neumann dimensions of kernels of matrices over
$\mathbb{Z}G$ belong to $m^{-1}\mathbb{Z}$ for some fixed positive
integer $m$ (for example, this is the case if the strong Atiyah conjecture
holds for $G$ and the orders of the finite subgroups of $G$ are
bounded). Exhausting the relators by finite sets gives a decreasing
sequence of kernel projections with infimum $P$. Their traces must
stabilize, and hence so must the projections. 
\end{enumerate}
\begin{cor}
\label{cor:det} Let $G$ be infinite and finitely generated. Suppose
that \eqref{eq:finite} holds, that $L(G)$ embeds into $R^{\omega}$
and that $G$ satisfies the determinant conjecture. Then 
\[
\beta_{1}^{(2)}(G)=0\quad\Longleftrightarrow\quad L(G)\text{ is strongly \ensuremath{1}-bounded}.
\]
\end{cor}

\begin{proof}
If $L(G)$ is strongly $1$-bounded, then $1+\beta_{1}^{(2)}(G)=\delta_{0}(X)\leq1$
by the preceding discussion and \cite{J2}.

For the converse we apply the argument of \cite[Theorem~3.2 and Remark~3.3]{Sh}.
Finite presentation is used there only to ensure that finitely many
relators determine the space of cocycles for the diagonal action on
the coarse bimodule. This follows from \eqref{eq:finite} since this
action is a multiple of $\lambda$. In the coordinates $(d(g)g^{*},g\,d(g^{*}))_{g\in F}$,
which differ from $dX$ by a scalar multiple of a unitary, the linearized
relations have coefficients in $\Delta(\mathbb{Z}G)$ by \eqref{eq:fox},
so the determinant conjecture for $G$ suffices.
\end{proof}

\section{Proof of Theorem~\ref{thm:counter}}\label{sec:examples}
\begin{thm}
\label{thm:examples} There exist countable ICC groups $\Lambda$
and $\Gamma$ with the following properties.
\begin{itemize}
\item $L(\Lambda)\cong L(\Gamma)\cong L(\mathbb{F}_{2})$, yet $\beta_{1}^{(2)}(\Lambda)=\beta_{1}^{(2)}(\Gamma)=0$.
\item Both $\Lambda$ and $\Gamma$ are locally embeddable into finite groups
and hence sofic.
\item Neither $\Lambda$ nor $\Gamma$ is treeable.
\item $\Lambda$ is finitely generated but not finitely presented.
\item $\Gamma$ is a strictly increasing union of finitely generated virtually
free groups.
\end{itemize}
\end{thm}

We shall construct $\Lambda$ and $\Gamma$ as inductive limits of
the same sequence of groups
\[
G_{n}=\langle A_{n},g,g'\mid[g,D_{n}]=[g',D_{n+1}]=1\rangle,\qquad n\geq0.
\]
Here $g,g'$ are triples of free letters. For a tuple $g$ and a subgroup
$D$, the notation $[g,D]=1$ means that each letter commutes with
every element of $D$. Put 
\[
A_{n}=\operatorname{Sym}\{1,\ldots,2n+6\},\qquad e_{j}=(2j-1,2j),\qquad D_{n}=\langle e_{1},\ldots,e_{n}\rangle,\quad D_{0}=\{e\}.
\]
In particular $D_{n+2}\subset A_{n}$ and $D_{n}\cong(\mathbb{Z}/2\mathbb{Z})^{n}$
has order $2^{n}$. Write $\iota_{n}:A_{n}\hookrightarrow A_{n+1}$
for the natural inclusion. We extend group homomorphisms by linearity
to the group algebras. We use surjective connecting maps for $\Lambda$
and injective connecting maps with proper image for $\Gamma$.

The key point is to choose the connecting maps so that the group von
Neumann algebra of each limit is still a free group factor. We ensure
this by arranging the connecting maps so that on any prescribed finite
set they are close in $L^{2}$ to an isomorphism of the two factors.
We now formulate three key lemmas that go into the proof of Theorem
\ref{thm:examples}. We postpone their proofs until later.
\begin{lem}[Connecting maps]
\label{lem:connecting} The groups $G_{n}$ are finitely generated
and virtually free, with $L(G_{n})\cong L(\mathbb{F}_{2})$. For every
$n$, every finite $E\subset\mathbb{C}G_{n}$ and every $\varepsilon>0$
there exist a homomorphism $\rho:G_{n}\to G_{n+1}$ extending $\iota_{n}$
and an isomorphism $\sigma:L(G_{n})\to L(G_{n+1})$ such that 
\begin{equation}
\max_{x\in E}\|\rho(x)-\sigma(x)\|_{2}<\varepsilon.\label{eq:step}
\end{equation}
We may choose $\rho$ to be surjective or to be injective with proper
image.
\end{lem}

\begin{lem}[Passage to the limit]
\label{lem:intertwine} The finite sets $E$ and tolerances $\varepsilon$
in Lemma~\ref{lem:connecting} can be chosen recursively so that
the resulting inductive limits satisfy 
\[
L(\Lambda)\cong L(\Gamma)\cong L(\mathbb{F}_{2}).
\]
\end{lem}

The cohomology calculation does not use \eqref{eq:step}.
\begin{lem}[Cohomology of the limits]
\label{lem:limitcohom} For any choice of the connecting maps as
in Lemma~\ref{lem:connecting}, 
\[
\beta_{1}^{(2)}(\Lambda)=\beta_{1}^{(2)}(\Gamma)=0.
\]
\end{lem}

\begin{proof}[Proof of Theorem~\ref{thm:examples}]
By Lemmas~\ref{lem:connecting} and~\ref{lem:intertwine} we can
choose the two sequences of connecting maps so that the limits satisfy
\[
L(\Lambda)\cong L(\Gamma)\cong L(\mathbb{F}_{2}).
\]
Thus both groups are ICC and nonamenable. By Lemma~\ref{lem:limitcohom}
their first $L^{2}$-Betti numbers vanish, so neither is treeable
\cite[Proposition~6.10]{Gab}.

Since direct limits of residually finite groups are locally embeddable
into finite groups, both $\Lambda$ and $\Gamma$ are locally embeddable
into finite groups and hence sofic.

As a quotient of $G_{0}$, $\Lambda$ is finitely generated. By Theorem~\ref{thm:invariance}
it is not finitely presented. The group $\Gamma$ is the strictly
increasing union of the images of the $G_{n}$.
\end{proof}
It remains to prove Lemmas~\ref{lem:limitcohom}, \ref{lem:intertwine}
and~\ref{lem:connecting}, in that order.

\subsection{Cohomology of the limits}
\begin{proof}[Proof of Lemma~\ref{lem:limitcohom}]
Let $G=\varinjlim(G_{n},\rho_{n})$ be either limit. Each $A_{n}$
embeds in $G$ since $\rho_{n}|_{A_{n}}=\iota_{n}$. Put $\mathcal{H}=\ell^{2}(G)$,
with $G_{n}$ acting via $G_{n}\to G$. By averaging, the restriction
of each cocycle to $A_{n}$ is inner, so the image of the restriction
map has $L(G)$-dimension at most one. A cocycle vanishing on $A_{n}$
is determined by its values on the six free letters. All six commute
with $D_{n}$, so these values lie in $\mathcal{H}^{D_{n}}$. The
projection onto this space is the average of the elements of $D_{n}$.
Thus 
\[
\dim_{L(G)}Z^{1}(G_{n},\mathcal{H})\leq1+6\dim_{L(G)}\mathcal{H}^{D_{n}}=1+6\cdot2^{-n}.
\]

Put $M=L(G)$ and let $E\simeq pM^{k}$ be a finitely generated projective
right $M$-submodule of $Z^{1}(G,\mathcal{H})$. The kernel of restriction
of $E$ to the image of $G_{n}$ is of the form $p_{n}M^{k}$ for
a projection $p_{n}\leq p$ in $M_{k}(M)$. Indeed, each evaluation
on $E$ is multiplication by a row $a$ over $L^{2}(M)$ with $ap=a$,
and its kernel is $(p-\operatorname{supp}(a^{*}a))M^{k}$. Since the
images of the $G_{n}$ increase to $G$, we have $p_{n}\downarrow0$.
Pullback along $G_{n}\to G$ embeds $E/p_{n}M^{k}$ into $Z^{1}(G_{n},\mathcal{H})$.
Thus by normality of the trace,
\[
\dim_{M}E=\lim_{n\to\infty}\dim_{M}(E/p_{n}M^{k})\leq\liminf_{n\to\infty}\dim_{M}Z^{1}(G_{n},\mathcal{H})\leq1.
\]
Taking the supremum over $E$ gives $\dim_{M}Z^{1}(G,\mathcal{H})\leq1$.
Since $G$ is infinite, the coboundaries have dimension one. By \cite[Theorem~2.2]{PetTh},
$\beta_{1}^{(2)}(G)=\dim_{M}H^{1}(G,\mathcal{H})=0$.
\end{proof}

\subsection{Passage to the limit}
\begin{proof}[Proof of Lemma~\ref{lem:intertwine}]
The argument is the same for both limits. We construct the homomorphisms
$\rho_{n}:G_{n}\to G_{n+1}$ and the isomorphisms $\pi_{n}:L(G_{n})\to L(\mathbb{F}_{2})$
recursively. Let $h_{1},h_{2}$ be the canonical free generators of
$L(\mathbb{F}_{2})$. Write $\rho_{k,n}=\rho_{n-1}\circ\cdots\circ\rho_{k}$
for $k<n$, and put $\rho_{n,n}=\operatorname{id}$.

Start with any isomorphism $\pi_{0}:L(G_{0})\to L(\mathbb{F}_{2})$.
Given an isomorphism $\pi_{n}:L(G_{n})\to L(\mathbb{F}_{2})$, choose
a finite set $E_{n}\subset\mathbb{C}G_{n}$ containing $A_{n}$ and
the six free letters. For $n>0$ also require $\rho_{n-1}(E_{n-1})\subset E_{n}$.
By $L^{2}$-density we may enlarge $E_{n}$ so that $\operatorname{dist}_{2}(h_{j},\pi_{n}(E_{n}))<2^{-n}$
for $j=1,2$. Choose $\rho_{n}$ and $\sigma_{n}$ as in Lemma~\ref{lem:connecting}
with $E=E_{n}$ and $\varepsilon=2^{-n}$, taking $\rho_{n}$ surjective
for $\Lambda$ and injective with proper image for $\Gamma$. Put
$\pi_{n+1}=\pi_{n}\circ\sigma_{n}^{-1}$. Then 
\[
\max_{a\in E_{n}}\|\pi_{n+1}(\rho_{n}(a))-\pi_{n}(a)\|_{2}<2^{-n}.
\]

For each $g$ in the chosen generating set of $G_{k}$ we have $\rho_{k,n}(g)\in E_{n}$
for all $n\geq k$, so $\pi_{n}(\rho_{k,n}(g))$ converges in $L^{2}$
to a unitary. By taking products and adjoints we obtain convergence
for every $g\in G_{k}$. These limits define a representation of $G=\varinjlim(G_{n},\rho_{n})$
in $L(\mathbb{F}_{2})$. Its trace at the image of $g$ is 
\[
\lim_{n}\mathbf{1}_{\{\rho_{k,n}(g)=e\}}=\mathbf{1}_{\{g\text{ represents the identity in }G\}}.
\]
Thus the representation generates a copy of $L(G)$. Since $\rho_{n}(E_{n})\subset E_{n+1}$,
the image of every $a\in E_{n}$ in this copy is within $\sum_{l\geq n}2^{-l}$
of $\pi_{n}(a)$ in $L^{2}$. Hence $\operatorname{dist}_{2}(h_{j},L(G))\leq3\cdot2^{-n}$
for $j=1,2$ and all $n$. Thus $h_{1},h_{2}\in L(G)$, so $L(G)=L(\mathbb{F}_{2})$.
\end{proof}

\subsection{The finite stages}

We verify the first assertion of Lemma~\ref{lem:connecting}.

For a finite group $A$ and subgroups $H_{1},\ldots,H_{\ell}\subset A$,
$\ell\geq1$, put 
\begin{equation}
G(A;H_{1},\ldots,H_{\ell})=\langle A,g^{(1)},\ldots,g^{(\ell)}\mid[g^{(j)},H_{j}]=1,\ 1\leq j\leq\ell\rangle,\label{eq:stages}
\end{equation}
where each $g^{(j)}$ consists of three free letters. The presentation
identifies this group with 
\[
\mathbb{F}\left(\bigsqcup_{j=1}^{\ell}\{1,2,3\}\times A/H_{j}\right)\rtimes A.
\]
Here $A$ acts by left multiplication on the cosets, and the generator
indexed by $(i,hH_{j})$ in the $j$-th summand corresponds to $hg_{i}^{(j)}h^{-1}$.
Whenever this action is faithful the group is ICC. Indeed, an element
with finite conjugacy class centralizes a positive power of each free
generator. Passing to the abelianization of the free group shows that
the permutation fixes each generator. The element thus belongs to
this free group and is trivial since it centralizes powers of two
distinct free generators. When the action is faithful and the $H_{j}$
are abelian, as in all our applications, successively amalgamating
$L(H_{j})\mathbin{\overline{\otimes}}L(\mathbb{F}_{3})$ over $L(H_{j})$,
starting with $L(A)$, gives $L(G(A;H_{1},\ldots,H_{\ell}))\cong L(\mathbb{F}_{\infty})$
by \cite{Dy,Iso}.

For $G_{n}=G(A_{n};D_{n},D_{n+1})$ the action on $A_{n}/D_{n}$ is
faithful since the intersection of the conjugates of $D_{n}$ is trivial.
Indeed, any nonidentity element of $D_{n}$ has a conjugate moving
a point outside $\{1,\ldots,2n\}$.

Thus $G_{n}$ is finitely generated and virtually free with $L(G_{n})\cong L(\mathbb{F}_{2})$.

\subsection{Approximation by group words}\label{sec:words}

We shall use the following observation twice.
\begin{lem}
\label{lem:finiteaap} Suppose that $P,Q\cong L(\mathbb{F}_{\infty})$
contain a common finite-dimensional algebra $B$ with the same trace.
Then the inclusion 
\[
J:Q\hookrightarrow P*_{B}Q
\]
is a pointwise $L^{2}$-limit of trace-preserving isomorphisms $Q\to P*_{B}Q$
fixing $B$ pointwise.
\end{lem}

\begin{proof}
By Dykema \cite[Proposition~4.1]{Dy} and unitary conjugacy of trace-preserving
embeddings of the finite-dimensional algebra $B$ into a finite factor,
$B$ is freely complemented in both $P$ and $Q$ by copies of $L(\mathbb{F}_{\infty})$.
Write 
\[
P=B*L(\mathbb{F}_{\infty}),\qquad Q=B*L(\mathbb{F}_{\infty}).
\]
For each $l$, fix $B$ and the first $l$ generators of the second
free group and map its remaining generators bijectively onto the remaining
generators of the two free groups. The resulting isomorphisms converge
pointwise in $L^{2}$ to $J$.
\end{proof}
To approximate the new generators by images of words we shall integrate
regular cocycles using the proof of \cite[Lemma~2.4]{Semicirc} with
the argument of a Haar unitary in place of the semicircular variable.
For related constructions see OpenAI \cite[Proposition~3.1]{Iso}
for free groups and Grabowski and Wirth \cite[Theorem~4.8 and Corollary~4.17]{GW}
for arbitrary finitely generated groups.

Let $K=\operatorname{Sym}\{1,2,3\}$ be the symmetric group on three
letters and $H=\langle(2\,3)\rangle$ the stabilizer of $1$. We use
the case $G_{*}=G(K;H)$ of \eqref{eq:stages}. Identifying $K/H$
with $\{1,2,3\}$ by $\sigma H\mapsto\sigma(1)$ and putting $I=\{1,2,3\}^{2}$,
we have
\begin{equation}
G_{*}=\mathbb{F}(I)\rtimes K=K*_{H}(H\times\mathbb{F}_{3}).\label{eq:localgroup}
\end{equation}
Write $g_{i,j}$ for the generator indexed by $(i,j)$.

The following lemma is a strengthened form of relative AAP \cite[Proposition~1.1 and Definition~1.3]{Semicirc}
in which the new free generators are approximated by images of group
words.
\begin{lem}
\label{lem:words} Write $N=L(G_{*})$, and let $\tilde{g}_{1},\tilde{g}_{2},\tilde{g}_{3}$
be the canonical generators of a free copy $M=L(\mathbb{F}_{3})$.
Given $\varepsilon>0$, there exist words $w_{1},w_{2},w_{3}$ in
$\mathbb{F}(I)$ and a trace-preserving isomorphism $\phi:N\to N*M$
fixing $L(K)$ pointwise such that 
\[
\max_{i}\|\phi(w_{i})-\tilde{g}_{i}\|_{2}<\varepsilon,\qquad\max_{i}\|\phi(g_{i,1})-g_{i,1}\|_{2}<\varepsilon.
\]
\end{lem}

\begin{proof}
Put
\[
x=g_{1,1},\qquad y=g_{2,1},\qquad h=g_{3,2},\qquad g=xhy.
\]
The elements $g,h$ freely generate since setting $y=e$ sends them
to $xh,h$, a free basis of $\langle x,h\rangle$. Write $\sigma=(2\,3)$
and $p_{H}=(1+\sigma)/2$. By \eqref{eq:localgroup}, for any $\xi,\zeta\in\ell^{2}(G_{*})$
there is a regular cocycle $c$ vanishing on $K$ and $g_{3,1}$ with
$c(x)=p_{H}\xi$ and $c(y)=p_{H}\zeta$. Thus $c(h)=0$ and
\[
c(g)=E\binom{\xi}{\zeta},\qquad E=(p_{H},\,xhp_{H}).
\]

We claim that $E$ has dense range. Indeed, any vector in the kernel
of $EE^{*}=p_{H}+xhp_{H}(xh)^{-1}$ is sent to its negative by both
$\sigma$ and $xh\sigma(xh)^{-1}$. It is therefore fixed by the infinite-order
element $\sigma xh\sigma(xh)^{-1}=xg_{3,3}g_{3,2}^{-1}x^{-1}$ and
so must be zero.

Let $v_{m}$ and $T_{m}$ be the words and operators of \cite[Lemma~4.3]{Semicirc}
for the free generators $g,h$. Since $c(h)=0$, we have
\[
c(v_{m})=T_{m}c(g)=T_{m}E\binom{\xi}{\zeta}.
\]
Since $E$ has dense range, we may argue as at the end of the proof
of that lemma, applying \cite[Lemma~4.2]{Semicirc} in $N$ with the
row $E$ in place of $1-\lambda(g)$. Thus, for every $\eta>0$ and
all sufficiently large $m$, we may choose finitely supported real
vectors $\xi,\zeta$ so that
\[
\max_{i,k}\|c(g_{i,k})\|_{2}<\eta,\qquad\|c(v_{m})-\delta_{e}\|_{2}<\eta.
\]

Put $\delta=\varepsilon/4$. Having chosen $w_{1},\ldots,w_{j-1}$,
choose $\eta>0$ sufficiently small in terms of $\delta$ and the
lengths of these words. Choose $m,c$ as above and put $w_{j}=v_{m}$.
Then
\[
\|c(w_{j})-\delta_{e}\|_{2}<\eta,\qquad\|c(w_{i})\|_{2}\leq|w_{i}|\eta\quad(i<j),
\]
where $|w_{i}|$ denotes word length in $\mathbb{F}(I)$.

Put $s=\arg\tilde{g}_{j}$. Then $s$ is uniformly distributed on
$[-\pi,\pi]$ and $W^{*}(s)=W^{*}(\tilde{g}_{j})$. The cocycle identity
and the reality of $c$ give a $*$-derivation $D$ of $\mathbb{C}G_{*}*\mathbb{C}[s]$
defined by
\[
D(s)=0,\qquad D(h)=\mathrm{i}(\Delta(c(h))\#s)h\qquad(h\in G_{*}).
\]
To see that $\tau\circ D=0$, it suffices by cyclicity to check the
two factors, where this is immediate, and words $h_{1}b_{1}\cdots h_{n}b_{n}$
with $h_{i}\in G_{*}\setminus\{e\}$ and $b_{i}\in\mathbb{C}[s]$
centered. In each term we replace some $h_{i}$ by $ksk^{-1}h_{i}$,
$k\in G_{*}$. Move this $s$ to the front by cyclicity. After omitting
identity letters, the remaining word is reduced and contains a nontrivial
group letter since $k$ and $k^{-1}h_{i}$ cannot both be $e$. It
is therefore orthogonal to $W^{*}(s)$.

Thus $D$ is skew-symmetric on $L^{2}$. Since $G_{*}$ is finitely
generated and $c$ has finitely supported values, $D$ maps a finite
set of generators to $*$-polynomials in these generators. The estimate
preceding \cite[Lemma~2.4]{Semicirc} gives a common positive radius
of convergence for the exponential series on polynomials. As in the
proof of that lemma, we exponentiate $D$ and extend normally to obtain
a one-parameter group $(\alpha_{t})$ of trace-preserving automorphisms
of $N*W^{*}(\tilde{g}_{j})$ fixing $s$ and $L(K)$ pointwise. For
$d=0,1$, integrating the derivative of $e^{-\mathrm{i}dts}\alpha_{t}(h)$
from $0$ to $1$ gives
\[
\|\alpha_{1}(h)-\tilde{g}_{j}^{d}h\|_{2}\leq\|\Delta(c(h)-d\delta_{e})\#s\|_{2}=\frac{\pi}{\sqrt{3}}\|c(h)-d\delta_{e}\|_{2},
\]
since the $ksk^{-1}$, $k\in G_{*}$, are free centered copies of
$s$.

Extend $\alpha_{1}$ by the identity on the remaining free factors
and compose on the left with the automorphism fixing $N$ and the
other $\tilde{g}_{i}$ and sending $\tilde{g}_{j}$ to $\tilde{g}_{j}w_{j}^{-1}$.
The resulting automorphism $\theta_{j}$ fixes $L(K)$ pointwise and
satisfies
\[
\|\theta_{j}(w_{j})-\tilde{g}_{j}\|_{2}<\delta,\qquad\|\theta_{j}(h)-h\|_{2}<\delta
\]
for $h=g_{i,1}$ $(1\leq i\leq3)$ and $h=w_{i}$ $(i<j)$.

Put $\theta=\theta_{1}\theta_{2}\theta_{3}$. By telescoping,
\[
\|\theta(g_{i,1})-g_{i,1}\|_{2}\leq3\delta,\qquad\|\theta(w_{j})-\tilde{g}_{j}\|_{2}\leq(4-j)\delta,
\]
since the factors to the right of $\theta_{j}$ move $w_{j}$ by less
than $\delta$ each and those to its left fix $\tilde{g}_{j}$.

Put $B=L(K)$. By the discussion following \eqref{eq:stages}, both
$N=L(G(K;H))$ and $B*M=L(G(K;\{e\}))$ are isomorphic to $L(\mathbb{F}_{\infty})$.
Since $(B*M)*_{B}N=N*M$, Lemma~\ref{lem:finiteaap} with $P=B*M$
and $Q=N$ gives a trace-preserving isomorphism $\phi_{0}:N\to N*M$
fixing $B$ pointwise and moving each $g_{i,1}$ and $w_{i}$ by less
than $\delta$ in $L^{2}$. Taking $\phi=\theta\circ\phi_{0}$ proves
the lemma since $4\delta=\varepsilon$.
\end{proof}

\subsection{Construction of the connecting maps}
\begin{proof}[Proof of Lemma~\ref{lem:connecting}]
Fix $n,E,\varepsilon$ as in the statement. Write $g,g'$ for the
two triples at stage $n$ and $g',g''$ for those at stage $n+1$.
Identify $K$ with the symmetric group on the ordered triple $(2n+5,2n+1,2n+2)$,
so that $D_{n}\times K\subset A_{n}$ and $D_{n+1}=D_{n}\times H$.
Put
\[
h=(2n+2,2n+7)(2n+4,2n+8).
\]
For any words $w_{i}$ in $K$ and $g'$ define
\begin{equation}
\rho|_{A_{n}}=\iota_{n},\qquad\rho(g'_{i})=g'_{i},\qquad\rho(g_{i})=w_{i}h_{i},\qquad h_{i}=\begin{cases}
hg''_{i} & \text{for }\Lambda,\\
hg''_{i}h^{-1} & \text{for }\Gamma.
\end{cases}\label{eq:quotient}
\end{equation}
Both choices give homomorphisms $G_{n}\to G_{n+1}$ since $w_{i}$
and $h_{i}$ commute with $D_{n}$. Moreover, $g_{i}\mapsto w_{i}g_{i}$
defines an automorphism of $G_{n}$ fixing $A_{n}$ and $g'$. Thus
we may take $w_{i}=e$ when checking surjectivity and injectivity.

The two transpositions
\[
he_{n+1}h^{-1}=(2n+1,2n+7),\qquad he_{n+2}h^{-1}=(2n+3,2n+8)
\]
together with $A_{n}$ generate $A_{n+1}$. In the first case $h_{1}e_{j}h_{1}^{-1}=he_{j}h^{-1}$
for $j=n+1,n+2$, since $g''_{1}$ commutes with $D_{n+2}\subset A_{n}$.
Thus both transpositions belong to the image of $\rho$. Hence the
image contains $A_{n+1}$ and all $g''_{i}=h^{-1}h_{i}$, proving
surjectivity.

In the second case the same two transpositions show that $A_{n}\cap hD_{n+2}h^{-1}=D_{n}$,
since each moves a different point outside $\{1,\ldots,2n+6\}$. In
the semidirect product description following \eqref{eq:stages}, the
map on free generators preserves the index $i$ and acts on the cosets
by
\[
h'D_{n}\longmapsto h'hD_{n+2},\qquad h'D_{n+1}\longmapsto h'D_{n+1}\qquad(h'\in A_{n}).
\]
Both maps are injective and their images lie in different summands.
Since $\rho$ is also injective on $A_{n}$, it is injective on $G_{n}$.
Its image is proper since it projects onto $A_{n}$ under the retraction
$G_{n+1}\to A_{n+1}$ killing both triples.

It remains to choose the $w_{i}$ so that \eqref{eq:step} holds.
Put
\[
P=\langle A_{n+1},g''\mid[g'',D_{n+2}]=1\rangle,\qquad\widehat{G}=P*_{A_{n}}G_{n},
\]
and let $J:G_{n}\hookrightarrow\widehat{G}$ denote the second inclusion.
The presentations give
\begin{align*}
G_{n+1} & =P*_{D_{n}\times K}(D_{n}\times G_{*}),\\
\widehat{G} & =P*_{D_{n}\times K}\big(D_{n}\times(G_{*}*\mathbb{F}_{3})\big).
\end{align*}
Here $g_{i,1}\in G_{*}$ corresponds to $g'_{i}$ in the first decomposition
and to $J(g'_{i})$ in the second. We take $\tilde{g}_{i}=J(g_{i})h_{i}^{-1}$
as the generators of $\mathbb{F}_{3}$. Indeed, adjoining the $J(g_{i})$
to $G_{n+1}$ imposes only the relations $[J(g_{i}),D_{n}]=1$. Since
$h_{i}\in P$ commutes with $D_{n}$, the substitution $J(g_{i})=\tilde{g}_{i}h_{i}$
gives exactly $[\tilde{g}_{i},D_{n}]=1$.

Choose $w_{i}$ and $\phi$ as in Lemma~\ref{lem:words} with tolerance
$\delta>0$. Since $\phi$ fixes $L(K)$ pointwise, the two decompositions
give an isomorphism
\[
\Phi=\mathrm{id}_{L(P)}*_{L(D_{n}\times K)}(\mathrm{id}_{L(D_{n})}\otimes\phi):L(G_{n+1})\longrightarrow L(\widehat{G}).
\]
It fixes $L(P)$ pointwise, and
\begin{align*}
\|\Phi(\rho(g_{i}))-J(g_{i})\|_{2} & =\|\phi(w_{i})h_{i}-\tilde{g}_{i}h_{i}\|_{2}<\delta,\\
\|\Phi(\rho(g'_{i}))-J(g'_{i})\|_{2} & =\|\phi(g_{i,1})-g_{i,1}\|_{2}<\delta.
\end{align*}
By telescoping and linearity, for $\delta$ sufficiently small we
have $\|\Phi(\rho(x))-J(x)\|_{2}<\varepsilon/2$ for all $x\in E$.

Since $D_{n+2}$ has trivial core in $A_{n+1}$, we have $L(P)\cong L(\mathbb{F}_{\infty})$
as for $L(G_{n})$. By Lemma~\ref{lem:finiteaap} we can approximate
$J:L(G_{n})\hookrightarrow L(\widehat{G})$ within $\varepsilon/2$
on $E$ by an isomorphism $\psi$. Thus $\sigma=\Phi^{-1}\circ\psi$
satisfies \eqref{eq:step}.
\end{proof}

\section{Free absorption for reduced group algebras}\label{sec:absorption}

Let $\mathcal{Q}=C^{*}(S_{1},S_{2},\ldots)$ for a standard free semicircular
family. In this section free products of $C^{*}$-algebras are reduced
free products with respect to the specified traces. All isomorphisms
and automorphisms preserve these traces. The main result of this section
is the following theorem:
\begin{thm}
\label{thm:absorption} Let $G$ be an infinite finitely presented
ICC group with $\beta_{1}^{(2)}(G)>0$. Then 
\[
C_{r}^{*}(G)\cong C_{r}^{*}(G)*\mathcal{Q}.
\]
 In fact, the canonical inclusion is a point-norm limit of trace-preserving
isomorphisms.
\end{thm}

Put $A=C_{r}^{*}(G)$. We aim to show that the CAAP property of \cite{Semicirc}
holds for the inclusion $A\subset A*\mathcal{Q}$. By \cite[Proposition~1.2]{Semicirc},
it suffices, given $y\in A*\mathcal{Q}$ and $\delta>0$, to find
an automorphism $\gamma$ of $A*\mathcal{Q}$ such that 
\begin{equation}
\max_{g\in F}\|\gamma(g)-g\|<\delta,\qquad\operatorname{dist}(\gamma(y),A)<\delta.\label{eq:caap}
\end{equation}
 We first do this for $Z=(S_{1}+\mathrm{i}S_{2})/\sqrt{2}$. We use
the embeddings of Theorem~\ref{thm:flow} to construct automorphisms
which move $Z$ a small distance towards a unitary in $A$. The main
difficulty is to control the errors in operator norm when we compose
many such automorphisms.

\subsection{Recovering the Brownian motions in operator norm}\label{sec:wigner}

We return to the setting of Section~\ref{sec:sde}. For the cocycle
$c:G\to\ell^{2}(G,\mathbb{R}^{J})$ and the rotated free Brownian
motions $S_{h,j}$, put $\psi(g)=\|c(g)\|^{2}$ and $\mathcal{D}_{t}=C^{*}(S_{h,j}(s):s\leq t,\ h\in G,\ j\in J)$.

Our first goal is to prove that an analog of Lemma~\ref{lem:ident}
holds in operator norm. Let $S'$ be a copy of $S=(S_{h,j}(s))_{h\in G,\,j\in J,\,s\geq0}$
free from $\bigvee_{t\geq0}\mathcal{W}_{t}$. Extend the $G$-action
$\sigma$ to $\widehat{\mathcal{W}}_{t}=\mathcal{W}_{t}*W^{*}(S'(s):s\leq t)$
by $\sigma_{g}(S'_{h,j})=S'_{gh,j}$. For $0\leq r\leq1$ put
\[
S^{(r)}=rS+\sqrt{1-r^{2}}\,S',\qquad\mathcal{B}_{t}^{(r)}=W^{*}(S^{(r)}(s):s\leq t),\qquad q_{t}^{r}(g)=\operatorname{dist}_{2}(V_{g}(t),\mathcal{B}_{t}^{(r)})^{2}.
\]
Each $\mathcal{B}_{t}^{(r)}$ is $G$-invariant. Note that $\mathcal{B}_{t}^{(1)}=\mathcal{B}_{t}$.
At $r=0$, the restriction of the conditional expectation $E_{\mathcal{B}_{t}^{(0)}}$
to $\mathcal{W}_{t}$ is $E_{\mathbb{C}1}=\tau$.

Let $\Theta_{r}:\mathcal{B}_{t}\to\mathcal{B}_{t}^{(r)}$ be the trace-preserving
isomorphism taking $S$ to $S^{(r)}$ up to time $t$. Consider the
unital completely positive maps $T_{r}:\mathcal{B}_{t}\to\mathcal{B}_{t}$
given by
\[
T_{r}=\Theta_{r}^{-1}\circ E_{\mathcal{B}_{t}^{(r)}}\big|_{\mathcal{B}_{t}}.
\]
These maps implement the free Ornstein-Uhlenbeck semigroup on $\mathcal{B}_{t}$.
Note that $T_{r}$ commutes with $\sigma$ and its restriction to
$\mathcal{B}_{s}$ is independent of $t\geq s$.

On the $n$-th Wigner chaos of $S$, $T_{r}$ acts by $r^{n}$. We
denote by $x_{n}$ the component of $x$ in the $n$-th Wigner chaos.
We identify the second Wigner chaos with the Hilbert space tensor
square of the first by
\[
(xy)_{2}=xy-\tau(xy)1\longleftrightarrow x\otimes y,
\]
where $x,y$ belong to the complex first Wigner chaos. Let $H_{1},H_{2}$
be orthogonal subspaces of the real first-degree Wigner chaos 
\[
\overline{\operatorname{span}_{\mathbb{R}}}\{S_{h,j}(s):h\in G,\ j\in J,\ 0\leq s\leq t\}.
\]
 If $a,c\in W^{*}(H_{1})$ and $b\in W^{*}(H_{2})$ with $\tau(b)=0$,
then 
\begin{equation}
T_{r}(abc)=T_{r}(a)T_{r}(b)T_{r}(c).\label{eq:ouincrement}
\end{equation}
Indeed, this is true if $a,b,c$ are Wick words. When they are multiplied,
orthogonality rules out contractions between adjacent factors. Since
$\tau(b)=0$, $b$ has positive degree, so there are no contractions
between $a$ and $c$ either. Thus the degrees add. The general case
follows by linearity and $L^{2}$-approximation.

Assume now that the cocycle $c$ satisfies \eqref{eq:estimate}. By
Lemma~\ref{lem:ident}, $\mathcal{W}_{t}=\mathcal{B}_{t}$, so $q_{t}^{r}(g)=1-\|T_{r}(V_{g}(t))\|_{2}^{2}$
is conditionally negative definite by the proof of Lemma~\ref{lem:jones}.
Applying $T_{r}$ to \eqref{eq:projected} with $X_{h}=V_{h}$, using
\eqref{eq:ouincrement} with $b$ a Brownian increment (so $T_{r}(b)=rb$)
and then the free Itô isometry, we obtain
\begin{equation}
q_{t}^{r}(g)=\int_{0}^{t}e^{-(t-s)\|c(g)\|^{2}}\sum_{h}|c(g)(h)|^{2}\big[1-r^{2}(1-q_{s}^{r}(h))(1-q_{s}^{r}(h^{-1}g))\big]\,ds.\label{eq:rsplit}
\end{equation}

\begin{lem}
\label{lem:quantitative} Assume that \eqref{eq:estimate} holds.
Then for each $g\in G$ and $t\geq0$ there is a constant $C_{g,t}<\infty$
such that
\[
q_{t}^{r}(g)\leq C_{g,t}(1-r^{2}),\qquad0\leq r\leq1.
\]
\end{lem}

\begin{proof}
For $0\leq a,b\leq1$, 
\[
1-r^{2}(1-a)(1-b)=1-r^{2}+r^{2}\big(a+(1-a)b\big)\leq1-r^{2}+a+b.
\]
Put $D_{r}(t)=\sum_{g\in F}q_{t}^{r}(g)$. Summing as in the proof
of Lemma~\ref{lem:ident} and applying Lemma~\ref{lem:jones} with
$\mathcal{D}=\mathcal{B}_{s}^{(r)}$, we obtain
\[
D_{r}(t)\leq(1-r^{2})t\sum_{g\in F}\|c(g)\|^{2}+2K\int_{0}^{t}D_{r}(s)\,ds.
\]
 Gronwall’s inequality now gives $D_{r}(t)\leq\textrm{(const)}\cdot(1-r^{2})$.
Since $\sqrt{q_{t}^{r}}$ is subadditive by Lemma~\ref{lem:jones}
and bounded by $\sqrt{D_{r}(t)}$ on $F$, we obtain $q_{t}^{r}(g)\leq|g|_{F}^{2}D_{r}(t)\leq C_{g,t}(1-r^{2})$,
as claimed.
\end{proof}
Consider now the seminorm
\[
p(x)=\limsup_{r\uparrow1}\|(1-T_{r})(x)\|,\qquad x\in\mathcal{B}_{t}.
\]
Then $p(x)$ is $2$-Lipschitz and invariant under $\sigma$. It vanishes
precisely on $\mathcal{D}_{t}$. Indeed, $T_{r}$ converges in norm
to the identity on each polynomial in $(S_{h,j}(s))_{j,h,s}$. Conversely,
$T_{r}(\mathcal{B}_{t})\subset\mathcal{D}_{t}$ for $r<1$. Indeed,
if $x\in\mathcal{B}_{t}$, then $x=\sum_{n\geq0}x_{n}$ is the orthogonal
$L^{2}$ sum of Wick words $x_{n}$ of degree $n$, and so $T_{r}(x)=\sum_{n}r^{n}x_{n}$.
By Haagerup’s inequality $\|x_{n}\|\leq(n+1)\|x\|_{2}$, which shows
that the sum $\sum_{n}r^{n}x_{n}$ converges to $T_{r}(x)$ in operator
norm. Since each $x_{n}\in\mathcal{D}_{t}$, it follows that $T_{r}(x)$
is as well.

We shall use the following row-column estimate. Let $(W_{k})$ be
a free semicircular family free from a tracial $C^{*}$-algebra $B$,
and let $E_{B}$ denote the trace-preserving conditional expectation
onto $B$ in their reduced free product. For every finite sum $y$
of terms $aW_{k}b$ with $a,b\in B$, 
\begin{equation}
\|y\|\leq\|E_{B}(y^{*}y)\|^{1/2}+\|E_{B}(yy^{*})\|^{1/2}.\label{eq:rowcolumn}
\end{equation}
The proof is the same as in \cite[Lemma~2.1]{Semicirc}.
\begin{lem}
\label{lem:noiseincrement} Let $H_{1},H_{2}$ be orthogonal subspaces
as in \eqref{eq:ouincrement}. Suppose that $x\in W^{*}(H_{1})$,
that $a_{k},b_{k}\in W^{*}(H_{1})$ are unitaries and that $(W_{k})_{k\geq1}$
is an orthogonal family in $H_{2}$ with $\sum_{k}\|W_{k}\|_{2}^{2}<\infty$.
Then the series $\sum_{k}a_{k}W_{k}b_{k}$ converges in operator norm
and satisfies 
\[
p\left(x+\sum_{k}a_{k}W_{k}b_{k}\right)^{2}\leq p(x)^{2}+\sum_{k}\|W_{k}\|_{2}^{2}\big(p(a_{k})^{2}+p(b_{k})^{2}\big).
\]
\end{lem}

\begin{proof}
Put $B=W^{*}(H_{1})$. For any finite set of indices $I$ and $y=\sum_{k\in I}a_{k}W_{k}b_{k}$,
freeness and unitarity give 
\[
E_{B}(y^{*}y)=E_{B}(yy^{*})=\left(\sum_{k\in I}\|W_{k}\|_{2}^{2}\right)1.
\]
 Thus the series converges in norm by \eqref{eq:rowcolumn}. For a
unit vector $W\in H_{2}$ and arbitrary $a,b\in B$, the same estimate
gives 
\[
\|aWb\|\leq\|a\|_{2}\|b\|+\|a\|\|b\|_{2}.
\]
 We first prove the inequality for a single unit vector $W$ and unitaries
$a,b$. Write $a_{r}=T_{r}(a)$ and similarly for $b,x$. By \eqref{eq:ouincrement}
and the fact that $T_{r}(W)=rW$, as $r\uparrow1$,
\[
(1-T_{r})(x+aWb)=D+R+C+o(1)
\]
 in norm, where $D=x-x_{r}$, $R=(a-a_{r})Wb$ and $C=a_{r}W(b-b_{r})$.

Since $D,a-a_{r},b-b_{r}$ tend to zero in $L^{2}$ and are bounded
in norm, the preceding estimate gives, in operator norm, 
\begin{align*}
RD^{*} & =(a-a_{r})WbD^{*}=o(1),\\
D^{*}C & =D^{*}a_{r}W(b-b_{r})=o(1),\\
RC^{*} & =(a-a_{r})Wb(b-b_{r})^{*}Wa_{r}^{*}=o(1).
\end{align*}
 For the last equality, apply the estimate to $(a-a_{r})Wb(b-b_{r})^{*}$
and use $\|Wa_{r}^{*}\|\leq2$.

Thus 
\begin{align*}
\Vert D+R+C\Vert^{2} & =\Vert(D+R+C)(D+R+C)^{*}\Vert\\
 & =\Vert DD^{*}+DR^{*}+DC^{*}+RD^{*}+RR^{*}+RC^{*}+CD^{*}+CR^{*}+CC^{*}\Vert\\
 & \leq\Vert(D+C)(D+C)^{*}\Vert+\Vert DR^{*}+CR^{*}\Vert+\Vert RR^{*}\Vert+\Vert RD^{*}\Vert+\Vert RC^{*}\Vert\\
 & \leq\Vert(D+C)^{*}(D+C)\Vert+\Vert(D+C)R^{*}\Vert+\Vert R\Vert^{2}+o(1)\\
 & \leq\Vert D^{*}D+C^{*}C\Vert+\Vert C^{*}D\Vert+\Vert D^{*}C\Vert+\Vert R(D+C)^{*}\Vert+\Vert R\Vert^{2}+o(1)\\
 & \leq\Vert D^{*}D\Vert+\Vert C^{*}C\Vert+2\Vert D^{*}C\Vert+\Vert R\Vert^{2}+o(1)\\
 & \leq\Vert D\Vert^{2}+\Vert C\Vert^{2}+\Vert R\Vert^{2}+o(1).
\end{align*}
 The same estimate gives $\|R\|\leq\|a-a_{r}\|\|b\|_{2}+o(1)$ and
$\|C\|\leq\|a\|_{2}\|b-b_{r}\|+o(1)$. Taking $\limsup$ proves the
assertion for a unit vector. For $W\ne0$, we can apply this inequality
to $x/\|W\|_{2}$ and $W/\|W\|_{2}$. Multiplying by $\|W\|_{2}^{2}$
and using the homogeneity of $p$ gives the desired estimate. For
a finite family we apply this inequality successively, adjoining each
noise direction to $H_{1}$ after it is used. The result now follows
by norm continuity of $p$.
\end{proof}
We are now ready to prove the operator norm analog of Lemma \ref{lem:ident}:
\begin{lem}
\label{lem:normrecover} Assume that \eqref{eq:estimate} holds for
the cocycle $c$. Then for all $g\in G$ and $t\geq0$,
\[
V_{g}(t)\in\mathcal{D}_{t}=C^{*}(\widetilde{S}_{h,j}(s):s\leq t,\ h\in G,\ j\in J).
\]
\end{lem}

\begin{proof}
Write $V_{g}(t)=\sum_{n\geq0}V_{g,n}(t)$ for the Wigner chaos decomposition
with respect to $S$. Then 
\[
r\mapsto\frac{q_{t}^{r}(g)}{1-r^{2}}=\sum_{n\geq1}(1+r^{2}+\cdots+r^{2n-2})\|V_{g,n}(t)\|_{2}^{2}
\]
is increasing and bounded by Lemma~\ref{lem:quantitative}. Thus
the limit $r\uparrow1$ exists and we can put 
\[
u_{g}(t)=\lim_{r\uparrow1}\frac{q_{t}^{r}(g)}{1-r^{2}}.
\]

Dividing \eqref{eq:rsplit} by $1-r^{2}$ and applying monotone convergence
gives 
\[
u_{g}(t)=\int_{0}^{t}e^{-(t-s)\psi(g)}\sum_{h}|c(g)(h)|^{2}\big(1+u_{h}(s)+u_{h^{-1}g}(s)\big)\,ds.
\]
 To see this, we use the expansion of $1-r^{2}(1-a)(1-b)$ in the
proof of Lemma~\ref{lem:quantitative}, together with $q_{s}^{r}(h)/(1-r^{2})\uparrow u_{h}(s)$
and $1-q_{s}^{r}(h)\uparrow1$ as $r\uparrow1$.

For a family $f=(f_{g})_{g\in G}$ of nonnegative functions of time,
put 
\[
(\mathcal{R}(f))_{g}(t)=\int_{0}^{t}e^{-(t-s)\psi(g)}\sum_{h}|c(g)(h)|^{2}\big(f_{h}(s)+f_{h^{-1}g}(s)\big)\,ds.
\]
 Thus $u=\mathcal{R}(u)+\frac{1}{2}\mathcal{R}(1)$. Iterating and
using positivity of $\mathcal{R}$ gives 
\[
\sum_{k=1}^{n}\mathcal{R}^{k}(1)\leq2u.
\]
 Since $u$ is finite at every $(g,t)$, it follows that $\mathcal{R}^{n}(1)\to0$
pointwise. We claim that $m_{g}(t)=p(V_{g}(t))^{2}$ satisfies the
corresponding homogeneous inequality 
\begin{equation}
m\leq\mathcal{R}(m).\label{eq:normcomparison}
\end{equation}
 This suffices, since $0\leq m\leq4$ by unitarity, so that $m\leq\mathcal{R}^{n}(m)\leq4\mathcal{R}^{n}(1)\to0$.
Thus $V_{g}(t)\in\mathcal{D}_{t}$.

It remains to prove \eqref{eq:normcomparison}. Fix $g\in G$ and
$t>0$. Since $X_{h}=V_{h}$ by Lemma~\ref{lem:ident}, \eqref{eq:projected}
gives 
\[
V_{g}(t)=e^{-t\psi(g)/2}1+\mathrm{i}\sum_{h,j}\int_{0}^{t}c_{j}(g)(h)e^{-(t-s)\psi(g)/2}V_{h}(s)\,dS_{h,j}(s)\,\sigma_{h}(V_{h^{-1}g}(s)).
\]

By \cite[Theorem~3.2.1]{BS} applied to the equation for $V_{h}$
driven by $\widetilde{S}$, 
\[
\|V_{h}(s+d)-V_{h}(s)\|\leq2\sqrt{2}\,\sqrt{d\psi(h)}+\tfrac{1}{2}d\psi(h).
\]
Thus the integrand in each coordinate $(h,j)$ is norm continuous
and bounded in norm by $|c_{j}(g)(h)|$. Since $\sum_{h,j}|c_{j}(g)(h)|^{2}=\psi(g)$,
the multivariable Biane--Speicher inequality \cite[Theorem~2.38]{JKN}
extends to this countable sum by completion. It follows by dominated
convergence that the left endpoint sums, including the scalar term,
converge in operator norm to $V_{g}(t)$ as the mesh tends to zero.

Consider the intervals of a partition of $[0,t]$ in chronological
order. On $[s,s+d]$ the preceding partial sum and the two unitaries
$V_{h}(s)$ and $\sigma_{h}(V_{h^{-1}g}(s))$ belong to $\mathcal{B}_{s}$.
The increments are mutually orthogonal and orthogonal to the first-degree
Wigner chaos up to time $s$. Applying Lemma~\ref{lem:noiseincrement}
to these increments and using the $G$-invariance of $p$, we see
that adding the terms for this interval increases the squared seminorm
of the partial sum by at most 
\[
d\,e^{-(t-s)\psi(g)}\sum_{h}|c(g)(h)|^{2}\big(m_{h}(s)+m_{h^{-1}g}(s)\big).
\]
 Since $p(1)=0$ and the functions $m_{h}$ are continuous and bounded
by $4$, summing over the intervals and letting the mesh tend to zero
gives \eqref{eq:normcomparison} by dominated convergence. Thus $V_{g}(t)\in\mathcal{D}_{t}$.

Since $d\widetilde{S}_{h,j}=V_{h}\,dS_{h,j}\,V_{h}^{*}$, taking norm
limits of adapted sums shows that $\widetilde{S}_{h,j}(t)\in\mathcal{D}_{t}$.
Conversely, multiplying $V_{g}(t)$ by $e^{t\psi(g)/2}$ removes the
drift and gives 
\[
e^{t\psi(g)/2}V_{g}(t)=1+\mathrm{i}\int_{0}^{t}\Big(\sum_{h,j}c_{j}(g)(h)\,d\widetilde{S}_{h,j}(s)\Big)e^{s\psi(g)/2}V_{g}(s).
\]
 By iteration and the Itô isometry on the simplex $0<s_{1}<\cdots<s_{n}<t$,
the $n$-th degree Wigner chaos component of $V_{g}(t)$ with respect
to the original motions $\widetilde{S}$ has $L^{2}$-norm 
\[
e^{-t\psi(g)/2}\frac{(t\psi(g))^{n/2}}{\sqrt{n!}}.
\]
 By Haagerup’s inequality the Wigner chaos expansion converges absolutely
in operator norm. Thus $V_{g}(t)$ belongs to the $C^{*}$-algebra
generated by the original motions up to time $t$. The reverse inclusion
now follows from the definition of $S_{h,j}$ and \cite[Theorem~3.2.1]{BS}.
\end{proof}

\subsection{Extension to an automorphism}

We now take $|J|=1$ and suppress the index $j$. Let $c:G\to\ell^{2}(G,\mathbb{R})$
be a cocycle satisfying \eqref{eq:estimate}. We continue to write
$\psi(g)=\|c(g)\|^{2}$.
\begin{lem}
\label{lem:extend} For fixed $t>0$ identify $\mathcal{Q}$ with
$C^{*}(S_{e}(s):0\leq s\leq t)$, taking $S=t^{-1/2}S_{e}(t)$ as
the first semicircular generator. The embedding in Theorem~\ref{thm:flow},
restricted to $A=C_{r}^{*}(G)$, extends to an automorphism $\widetilde{\Phi}_{t}$
of $A*\mathcal{Q}$ with 
\[
\widetilde{\Phi}_{t}(g)=V_{g}(t)g,\qquad\widetilde{\Phi}_{t}|_{\mathcal{Q}}=\mathrm{id}_{\mathcal{Q}}.
\]
 For each fixed $g$, in operator norm as $\varepsilon\downarrow0$,
\begin{equation}
\widetilde{\Phi}_{\varepsilon^{2}}(g)=g+\mathrm{i}\varepsilon(\Delta(c(g))\#S)g+O_{g}(\varepsilon^{2}).\label{eq:oplinear}
\end{equation}
\end{lem}

\begin{proof}
In $\mathcal{W}_{t}\rtimes_{\sigma}G$ we have $A*\mathcal{Q}=C^{*}(G,\mathcal{D}_{t})=C^{*}(G,S_{e}(s):0\leq s\leq t)$
since $gS_{e}(s)g^{*}=S_{g}(s)$ and these translates are freely independent
free Brownian motions. Put $U_{g}=V_{g}(t)g$. By Lemma~\ref{lem:unitary},
this is a representation of $G$. Moreover, $U_{h}S_{e}(s)U_{h}^{*}=V_{h}(t)S_{h}(s)V_{h}(t)^{*}$.
Denote this element by $Y_{h}(s)$. We will argue that the map $g\longmapsto U_{g},\ S_{h}(s)\longmapsto Y_{h}(s)$
gives an injective $*$-homomorphism of $A*\mathcal{Q}$ into itself,
which is surjective, i.e., an automorphism. This automorphism will
have the desired properties. To prove this we will show that the $Y_{h}$
are again freely independent free Brownian motions generating $\mathcal{D}_{t}$
in norm; this gives existence of the homomorphism and injectivity.
For surjectivity, the key point is that reversing time turns the $Y_{h}$
into the rotated motions for the cocycle $-c$, so we can apply Lemma~\ref{lem:normrecover}
a second time.

For $0\leq s\leq t$ put 
\[
R_{h}(s)=\widetilde{S}_{h}(t)-\widetilde{S}_{h}(t-s),\qquad B_{g}(s)=V_{g}(t-s)V_{g}(t)^{*}.
\]
By uniqueness, $B_{g}(s)^{*}=V_{g}(t)V_{g}(t-s)^{*}$ is also the
value at time $t$ of the solution of the equation for $V_{g}$ started
at $1$ at time $t-s$. Thus $B$ is adapted to the filtration generated
by $R$. We claim that $B$ solves the equation for $V$ with the
cocycle $c$ replaced by $-c$ and driving motions $R$, and that
the corresponding rotated motions are 
\begin{equation}
Y_{h}(t)-Y_{h}(t-s)=\int_{0}^{s}B_{h}(v)^{*}\,dR_{h}(v)\,B_{h}(v).\label{eq:reverse}
\end{equation}

We prove both assertions using right endpoint sums, which become left
endpoint sums under $v=t-u$ since $\widetilde{S}_{h}(b)-\widetilde{S}_{h}(a)=R_{h}(t-a)-R_{h}(t-b)$.
By the free Itô product rule \cite{BS}, passing from left to right
endpoints in the stochastic term of the equation for $V_{g}$ adds
\[
\mathrm{i}\sum_{h}c(g)(h)\,d\widetilde{S}_{h}\,dV_{g}=-\psi(g)V_{g}\,du.
\]
 Thus the drift with right endpoints is $+\tfrac{1}{2}\psi(g)V_{g}\,du$.
Integrating over $[t-s,t]$ and using $B_{g}(s)-1=-(V_{g}(t)-V_{g}(t-s))V_{g}(t)^{*}$
gives 
\[
B_{g}(s)=1-\mathrm{i}\sum_{h}c(g)(h)\int_{0}^{s}dR_{h}(v)\,B_{g}(v)-\tfrac{1}{2}\psi(g)\int_{0}^{s}B_{g}(v)\,dv.
\]

We now compute the integral defining $S_{h}(t)-S_{h}(t-s)$ using
right endpoints. Indeed, the two corrections sum to 
\[
dV_{h}^{*}\,d\widetilde{S}_{h}\,V_{h}+V_{h}^{*}\,d\widetilde{S}_{h}\,dV_{h}=-\mathrm{i}c(h)(h)\,du+\mathrm{i}c(h)(h)\,du=0.
\]
 Conjugating the right endpoint sums by $V_{h}(t)$ and reversing
time gives \eqref{eq:reverse}.

Consequently the $Y_{h}$ are freely independent free Brownian motions.
Lemma~\ref{lem:normrecover} applied to the cocycle $-c$ shows that
they generate $\mathcal{D}_{t}$ in norm. Since $U_{g}Y_{h}(s)U_{g}^{*}=Y_{gh}(s)$
and $\tau(xU_{g})=0$ for $x\in\mathcal{D}_{t}$, $g\ne e$, the map
\[
g\longmapsto U_{g},\qquad S_{h}(s)\longmapsto Y_{h}(s)
\]
 preserves all joint $*$-moments. Since the trace is faithful, this
map extends to an injective $*$-homomorphism of $A*\mathcal{Q}$
into itself. Its range contains $\mathcal{D}_{t}$ and hence $g=V_{g}(t)^{*}U_{g}$
for every $g\in G$. Thus the embedding is an automorphism $\widetilde{\Phi}_{t}$
of $A*\mathcal{Q}$. It fixes $\mathcal{Q}$ pointwise since $Y_{e}(s)=S_{e}(s)$.

It remains to prove \eqref{eq:oplinear}. Fix $g\in F$. We compare
$V_{g}$ with its first-order approximation $\widehat{V}_{g}$ by
writing both equations in integral form. Using $X_{h}=V_{h}$ in \eqref{eq:projected},
we have
\begin{align*}
V_{g}(t) & =1+\mathrm{i}\sum_{h}c(g)(h)\int_{0}^{t}V_{h}(s)\,dS_{h}(s)\,\sigma_{h}(V_{h^{-1}g}(s))-\frac{\psi(g)}{2}\int_{0}^{t}V_{g}(s)\,ds,\\
\widehat{V}_{g}(t) & =1+\mathrm{i}\sum_{h}c(g)(h)\int_{0}^{t}dS_{h}(s)=1+\mathrm{i}\sum_{h}c(g)(h)S_{h}(t).
\end{align*}
Subtracting gives
\begin{align*}
\widehat{V}_{g}(t)-V_{g}(t) & =\mathrm{i}\sum_{h}c(g)(h)\int_{0}^{t}\big[dS_{h}(s)-V_{h}(s)\,dS_{h}(s)\,\sigma_{h}(V_{h^{-1}g}(s))\big]\\
 & \quad+\frac{\psi(g)}{2}\int_{0}^{t}V_{g}(s)\,ds.
\end{align*}

Applying the multivariable Biane--Speicher inequality \cite[Theorem~2.38]{JKN},
we obtain
\begin{align*}
\|\widehat{V}_{g}(t)-V_{g}(t)\| & \leq4\left(\int_{0}^{t}\sum_{h}|c(g)(h)|^{2}\big(\|V_{h}(s)-1\|^{2}+\|V_{h^{-1}g}(s)-1\|^{2}\big)\,ds\right)^{1/2}+\frac{t\psi(g)}{2}\\
 & \leq8\sqrt{2}\,t\left(\sum_{h}|c(g)(h)|^{2}\big(\psi(h)+\psi(h^{-1}g)\big)\right)^{1/2}+\frac{t\psi(g)}{2}.
\end{align*}
In the second inequality we used $\|V_{h}(s)-1\|\leq4\sqrt{s\psi(h)}$,
which follows from the increment estimate in the proof of Lemma~\ref{lem:normrecover}
and unitarity. To check that the sum is finite, we use \eqref{eq:iden}
and the symmetry of $F$ and $\psi$ to obtain 
\[
\sum_{g\in F,h\in G}|c(g)(h)|^{2}\big(\psi(h)+\psi(h^{-1}g)\big)=2\sum_{h}\mu(h)\psi(h)\leq2K\sum_{g\in F}\psi(g).
\]
 The last inequality follows from \eqref{eq:jones} with $\mathcal{D}=\mathbb{C}1$
and by noting that $(1-e^{-s\psi(h)})/s\to\psi(h)$ as $s\downarrow0$.

Thus $\|\widehat{V}_{g}(t)-V_{g}(t)\|=O_{g}(t)$ for $g\in F$. Taking
$t=\varepsilon^{2}$ and using $S_{h}(t)=\varepsilon hSh^{*}$ gives
\eqref{eq:oplinear} on $F$. The formula extends to all $g\in G$
by multiplicativity, since the cocycle identity gives 
\[
\Delta(c(gh))\#S=\Delta(c(g))\#S+g\big(\Delta(c(h))\#S\big)g^{*}
\]
for all $g,h\in G$.
\end{proof}

\subsection{Moving a circular variable}

Recall that $Z=(S_{1}+\mathrm{i}S_{2})/\sqrt{2}$ is a standard circular
variable. Denote by $\mathcal{P}$ the $*$-algebra of polynomials
in $Z,Z^{*}$ and the elements of $G$. We shall use Lemma~\ref{lem:extend}
to construct automorphisms $\rho_{\varepsilon}$ of $A*\mathcal{Q}$
for which 
\[
\left.\frac{d}{d\varepsilon}\right|_{\varepsilon=0}\rho_{\varepsilon}(Z)=-w
\]
 for a suitable $w\in G$, and with $\rho_{\varepsilon}$ arbitrarily
close to the identity on $F$. All derivatives at zero are taken as
$\varepsilon\downarrow0$, in operator norm. We put $\rho_{0}=\mathrm{id}$.

We use the following observation. If a standard circular variable
$Y$ is free from a tracial $C^{*}$-algebra $B$ and $u,v\in B$
are unitaries, then $uYv^{*}$ is again standard circular and free
from $B$. Thus $Y\mapsto uYv^{*}$ extends to an automorphism of
$C^{*}(B,Y)$ fixing $B$ pointwise.

Let $d:G\to\ell^{2}(G,\mathbb{R})$ be a cocycle satisfying \eqref{eq:estimate}
and let $w\in G$. For $h\in G$, put 
\begin{align*}
C_{e} & =Zw^{*},\qquad C_{h}=hC_{e}h^{*},\qquad G_{h}=C_{h}-C_{h}^{*},\\
K_{g} & =\sum_{h\in G}d(g)(h)G_{h},\qquad T_{g}=K_{g}g,\qquad b=d(w).
\end{align*}
 Then $C_{h}$ form a free circular family, since $C_{e}$ is circular
and free from $A$. Note that if $x\in C^{*}(C_{h}:h\in G)$ then
$E_{A}(x)=\tau(x)1$. Since $G_{h}/(\mathrm{i}\sqrt{2})$ form a standard
free semicircular family, the sum defining $K_{g}$ converges in operator
norm and 
\[
\|T_{g}\|=\|K_{g}\|=2\sqrt{2}\,\|d(g)\|_{2}.
\]

\begin{lem}
\label{lem:block-motion} Suppose that $d$ satisfies \eqref{eq:estimate}
and $d(w)(e)=1$. There are automorphisms $\rho_{\varepsilon}$ of
$A*\mathcal{Q}$ such that 
\[
D(x)=\lim_{\varepsilon\downarrow0}\frac{\rho_{\varepsilon}(x)-x}{\varepsilon}
\]
 exists for each $x\in\mathcal{P}$ and defines a $*$-derivation
$D:\mathcal{P}\to C^{*}(A,Z)$ with 
\[
D(Z)=-w,\qquad D(g)=T_{g}\quad(g\in G).
\]
\end{lem}

\begin{proof}
By an orthogonal change of semicircular generators write $Z=m^{-1/2}\sum_{j=1}^{m}Z_{j}$,
where the $Z_{j}$ are standard free circular variables. Write $C_{j,h},G_{j,h},K_{g}^{(j)}$
for the expressions above with $Z$ replaced by $Z_{j}$. Since $C_{j,e}=Z_{j}w^{*}$
is circular and free from the algebra generated by $A$ and the other
circular variables, the circular variables $C_{j,h}$, $1\leq j\leq m$,
$h\in G$, are freely independent.

For each $j$ apply Lemma~\ref{lem:extend} to $d$ at time $2s^{2}$,
using $G_{j,e}/(\mathrm{i}\sqrt{2})$ as the first semicircular variable
and a separate infinite family of the remaining semicircular generators
for the Brownian motion to obtain an automorphism $\rho^{(j)}$. Extend
it by the identity on the real part of $C_{j,e}$ and the other free
semicircular variables. The resulting automorphism, which we also
denote $\rho^{(j)}$, fixes $C_{j,e}$ and $Z_{k}$ for $k\ne j$.
By \eqref{eq:oplinear} its derivatives at $s=0$ are 
\[
\dot{\rho}^{(j)}(g)=K_{g}^{(j)}g,\qquad\dot{\rho}^{(j)}(Z_{j})=C_{j,e}K_{w}^{(j)}w.
\]

Set $s=\varepsilon/\sqrt{m}$ and let $\Theta_{m,\varepsilon}=\rho^{(1)}\circ\cdots\circ\rho^{(m)}$.
For fixed $m$ the derivatives add, since each automorphism converges
pointwise in norm to the identity. Thus, writing $\dot{\Theta}_{m}$
for the derivative of $\Theta_{m,\varepsilon}$ at $\varepsilon=0$,
we have 
\[
\dot{\Theta}_{m}(g)=\frac{1}{\sqrt{m}}\sum_{j=1}^{m}K_{g}^{(j)}g=T_{g},\qquad\dot{\Theta}_{m}(Z)=\frac{1}{m}\sum_{j=1}^{m}C_{j,e}K_{w}^{(j)}w=-w+\frac{1}{m}\sum_{j=1}^{m}R_{j}w,
\]
 where $R_{j}=1+C_{j,e}K_{w}^{(j)}$. Since $\tau(C_{j,e}K_{w}^{(j)})=-1$,
$R_{j}$ belong to the second Wigner chaos. They are orthogonal and
identically distributed. By Haagerup’s inequality 
\[
\left\Vert \frac{1}{m}\sum_{j=1}^{m}R_{j}w\right\Vert \leq\frac{3}{m}\left\Vert \sum_{j=1}^{m}R_{j}\right\Vert _{2}=\frac{3}{\sqrt{m}}\|R_{1}\|_{2}.
\]

Choose a sequence $\varepsilon_{m}\downarrow0$ so that for $0<\varepsilon\leq\varepsilon_{m}$
we have 
\[
\max_{g\in F}\left\Vert \frac{\Theta_{m,\varepsilon}(g)-g}{\varepsilon}-T_{g}\right\Vert <\frac{1}{m}
\]
 and 
\[
\left\Vert \frac{\Theta_{m,\varepsilon}(Z)-Z}{\varepsilon}+w-\frac{1}{m}\sum_{j=1}^{m}R_{j}w\right\Vert <\frac{1}{m}.
\]
 For $\varepsilon_{m+1}<\varepsilon\leq\varepsilon_{m}$ put $\rho_{\varepsilon}=\Theta_{m,\varepsilon}$.
Since $\|m^{-1}\sum_{j=1}^{m}R_{j}w\|=O(m^{-1/2})$, the assertion
follows on $F\cup\{Z\}$, hence on $\mathcal{P}$ by the product rule.
In particular the assertion for all $g\in G$ follows from the cocycle
identity $K_{gh}=K_{g}+gK_{h}g^{*}$.
\end{proof}
We shall apply the preceding lemma with the cocycle $d$ chosen to
be small on $F$. However, even in this case $D(w)=\dot{\rho}(w)$
need not be small, since $w$ depends on $d$. Using the identities
$D(Z)=-w$ and $D(w)=T_{w}$, we shall construct for each sufficiently
small $t>0$ an automorphism $\alpha$ for which 
\[
\alpha(Z)=Z-tw-\frac{t^{2}}{2}T_{w}+O(t^{3}).
\]
 Since $b(e)=d(w)(e)=1$, we have
\[
T_{w}=Z+\sum_{g\ne e}b(g)\,gZw^{*}g^{*}w-\sum_{g\in G}b(g)\,gwZ^{*}g^{*}w.
\]
By freeness, the words $gZh^{*},gZ^{*}h^{*}$, $g,h\in G$, form an
orthonormal family. Thus both sums are orthogonal to $Z$, and the
coefficient of $Z$ in the expansion of $\alpha(Z)$ to second order
is $1-t^{2}/2$. It is this decrease that will allow us to bring $Z$
arbitrarily close to $A$ by successive applications of such automorphisms.

Both sums $\sum_{g\ne e}b(g)\,gZw^{*}g^{*}w-\sum_{g\in G}b(g)\,gwZ^{*}g^{*}w$
are norm limits of linear combinations of the form $gZh$ or $gZ^{*}h$,
$g,h\in G$. To iterate the construction we shall need to estimate
the effect of $\alpha$ on such linear combinations. Let $\mathcal{L}$
be the space of homogeneous polynomials of degree one in $X,X^{*}$
with coefficients in $\mathbb{C}G$, i.e.,
\[
\mathcal{L}=\operatorname{span}\{gXh^{*},gX^{*}h^{*}:g,h\in G\}.
\]
Since $D(Z)=-w$, differentiating the middle factor in each term of
$p(Z)$ gives $-p(w)\in A$. We shall choose the cocycle $d$ so that
the contribution from differentiating the coefficients is small for
any prescribed finite set of polynomials $p\in\mathcal{L}$.
\begin{lem}
\label{lem:cstar-small} There is a constant $C$ such that for $0<t<1$,
$\delta>0$ and a finite subset $\mathcal{S}\subset\mathcal{L}$ one
can find a real cocycle $d:G\to\ell^{2}(G,\mathbb{R})$ satisfying
\eqref{eq:estimate}, a word $w\in G\setminus\{e\}$ and an automorphism
$\alpha$ of $A*\mathcal{Q}$ such that 
\[
d(w)(e)=1,\qquad\|d(w)\|_{2}\leq C,\qquad\max_{g\in F}\|\alpha(g)-g\|<\delta
\]
 and 
\begin{align}
\left\Vert \alpha(Z)-Z+tw+\frac{t^{2}}{2}T_{w}\right\Vert  & \leq Ct^{3},\label{eq:motion-second}\\
\|\alpha(p(Z))-p(Z)+tp(w)\| & \leq Ct^{2}\|p(Z)\|+\delta\qquad(p\in\mathcal{S}).\label{eq:motion-old}
\end{align}
\end{lem}

We first give the two estimates on $D$ needed in the proof of Lemma~\ref{lem:cstar-small}.
We then choose the cocycle and the word so that both estimates are
uniform. Finally we apply Lemma~\ref{lem:block-motion} and sum the
increments.

\subsection{Estimates for the derivative}

To estimate the remainder in \eqref{eq:motion-second} we need to
bound the variation of $T_{w}$. Since $T_{w}$ need not belong to
$\mathcal{P}$ (the domain of $D$), we do this for its finite partial
sums.
\begin{lem}
\label{lem:deriv-word} Let $D$ be as in Lemma~\ref{lem:block-motion}
and put $T_{w,H}=\sum_{g\in H}b(g)G_{g}w$ for a finite set $H\subset G$.
Then 
\[
\|D(T_{w,H})\|\leq C\left(\|b\|_{2}^{2}+\Big(\sum_{g\in H}|b(g)|^{2}\|d(g)\|_{2}^{2}\Big)^{1/2}\right)
\]
 for an absolute constant $C$.
\end{lem}

\begin{proof}
Since 
\[
D(T_{w,H})=\sum_{g\in H}b(g)D(G_{g})w+\left(\sum_{g\in H}b(g)G_{g}\right)T_{w}.
\]
Since $D(C_{e})=D(Zw^{*})=-1-C_{e}K_{w}$ and $K_{g}^{*}=-K_{g}$,
we have 
\[
D(G_{g})=[K_{g},G_{g}]-g(C_{e}K_{w}+K_{w}C_{e}^{*})g^{*}.
\]
 Both terms are centered, since $\tau(C_{e}K_{w})=-1$ and $\tau(K_{w}C_{e}^{*})=1$.
They therefore belong to the second Wigner chaos of the family $(C_{g})_{g\in G}$.
As in §\ref{sec:wigner}, we identify this chaos with $\mathcal{H}\otimes\mathcal{H}$,
where $\mathcal{H}=\overline{\operatorname{span}}\{C_{g},C_{g}^{*}:g\in G\}$.

Expanding $K_{g}$ and $K_{w}$ and using $gG_{h}g^{*}=G_{gh}$, we
obtain in $\mathcal{H}\otimes\mathcal{H}$
\begin{align*}
[K_{g},G_{g}] & =\sum_{h}d(g)(h)\big(G_{h}\otimes G_{g}-G_{g}\otimes G_{h}\big),\\
g(C_{e}K_{w}+K_{w}C_{e}^{*})g^{*} & =\sum_{h}b(h)\big(C_{g}\otimes G_{gh}+G_{gh}\otimes C_{g}^{*}\big).
\end{align*}
In each of the four sums each term corresponds to a unique pair of
$g$ and $h$. Thus the tensors in each sum are pairwise orthogonal
as $g,h$ vary. By Haagerup’s inequality we get 
\begin{align*}
\left\Vert \sum_{g\in H}b(g)[K_{g},G_{g}]\right\Vert  & \leq C\Big(\sum_{g\in H}|b(g)|^{2}\|d(g)\|_{2}^{2}\Big)^{1/2},\\
\left\Vert \sum_{g\in H}b(g)g(C_{e}K_{w}+K_{w}C_{e}^{*})g^{*}\right\Vert  & \leq C\Big(\sum_{g\in H}|b(g)|^{2}\|b\|_{2}^{2}\Big)^{1/2}.
\end{align*}
 Finally, since the $G_{g}/(\mathrm{i}\sqrt{2})$ form a standard
free semicircular family and $\|T_{w}\|=2\sqrt{2}\,\|b\|_{2}$, we
have
\begin{align*}
\left\Vert \left(\sum_{g\in H}b(g)G_{g}\right)T_{w}\right\Vert  & \leq2\sqrt{2}\left(\sum_{g\in H}|b(g)|^{2}\right)^{1/2}\|T_{w}\|\\
 & \leq8\|b\|_{2}^{2}.
\end{align*}
Combining these estimates proves the lemma.
\end{proof}
In \eqref{eq:motion-old} we also need to estimate the change in $p(w)$.
Since $D(w)=T_{w}$, differentiating the middle factor in each term
of $p(w)$ gives $p(T_{w})$. We need a bound for $\|p(T_{w})\|$
in terms of $\|p(Z)\|$ independent of the number of terms in $p$.
\begin{lem}
\label{lem:deriv-linear} Suppose that $b=d(w)\in L(G)$. Then 
\[
\|p(T_{w})\|\leq4\|b\|\|p(Z)\|,\qquad p\in\mathcal{L}.
\]
\end{lem}

\begin{proof}
For $g\in G$ put $q_{g}(X)=gXw^{*}g^{*}$. The identities
\[
gXh^{*}=q_{g}(X)\,gwh^{*},\qquad gX^{*}h^{*}=q_{gw^{*}}(X)^{*}\,gw^{*}h^{*}
\]
show that every $p\in\mathcal{L}$ can be written as
\[
p(X)=\sum_{g}\big(q_{g}(X)\xi_{g}+q_{g}(X)^{*}\eta_{g}\big),\qquad\xi_{g},\eta_{g}\in\mathbb{C}G.
\]
Since $T_{w}w^{*}=K_{w}$ and $gG_{h}g^{*}=G_{gh}$, we have
\[
q_{g}(Z)=C_{g},\qquad q_{g}(T_{w})=gK_{w}g^{*}=\sum_{h}b(g^{-1}h)G_{h}.
\]
Thus, using $G_{h}^{*}=-G_{h}$, we get
\begin{align*}
p(Z) & =\sum_{g}(C_{g}\xi_{g}+C_{g}^{*}\eta_{g}),\\
p(T_{w}) & =\sum_{h}G_{h}r_{h},\qquad r_{h}=\sum_{g}b(g^{-1}h)(\xi_{g}-\eta_{g}).
\end{align*}
 Since $E_{A}(G_{h}^{*}G_{k})=2\delta_{h,k}1$, we need only estimate
the column $(r_{h})_{h\in G}$. The matrix $(b(g^{-1}h))_{h,g}$ is
that of right multiplication by $b$ on $\ell^{2}(G)$. Thus 
\begin{align*}
E_{A}(p(T_{w})^{*}p(T_{w})) & =2\sum_{h}r_{h}^{*}r_{h}\leq2\|b\|^{2}\sum_{g}(\xi_{g}-\eta_{g})^{*}(\xi_{g}-\eta_{g})\\
 & \leq4\|b\|^{2}\sum_{g}(\xi_{g}^{*}\xi_{g}+\eta_{g}^{*}\eta_{g})=4\|b\|^{2}E_{A}(p(Z)^{*}p(Z)).
\end{align*}
 Applying the same inequality to $p^{*}$, noting that $T_{w,H}\to T_{w}$
in operator norm, and using \eqref{eq:rowcolumn} with $B=A$ gives
the result.
\end{proof}

\subsection{Choice of the cocycle}

By Lemmas~\ref{lem:deriv-word} and~\ref{lem:deriv-linear} we need
a cocycle $d$ which is arbitrarily small on $F$, satisfies $d(w)(e)=1$,
and has uniform bounds on 
\begin{equation}
\|d(w)\|\quad\text{and}\quad\sum_{g\in G}|d(w)(g)|^{2}\|d(g)\|_{2}^{2}.\label{eq:cocycle-targets}
\end{equation}
 Here $\|x\|$ stands for the operator norm on $L(G)\subset\ell^{2}(G)$.

We now use the assumption $\beta_{1}^{(2)}(G)>0$. Recall that a cocycle
$c:G\to\ell^{2}(G)$ is \emph{harmonic} if $(c(h))_{h\in F}$ is orthogonal
to the range of the coboundary map 
\[
\partial:\ell^{2}(G)\longrightarrow(\ell^{2}(G))^{F},\qquad\partial\xi=((\lambda_{h}-1)\xi)_{h\in F}.
\]
 Since $F$ is symmetric and $\lambda_{h^{-1}}c(h)=-c(h^{-1})$, we
have 
\[
\partial^{*}c=\sum_{h\in F}(\lambda_{h^{-1}}-1)c(h)=-2\sum_{h\in F}c(h).
\]
 Thus, for a cocycle $c$, 
\[
c\text{ is harmonic}\quad\Longleftrightarrow\quad(c(h))_{h\in F}\in\ker\partial^{*}\quad\Longleftrightarrow\quad\sum_{h\in F}c(h)=0.
\]
 By \eqref{eq:dimension}, the kernel of the matrix $\hat{\mathcal{J}}$
obtained by appending the row $(1,\ldots,1)$ to $\mathcal{J}$ in
\eqref{eq:finite} has $L(G)$-dimension $\beta_{1}^{(2)}(G)>0$.
Fix $K>0$. Then Proposition~\ref{prop:kernel} applied to this matrix
gives a real positive matrix $X$ with support $P_{\ker\hat{\mathcal{J}}}$
and $\mathcal{L}_{\mu_{X}}\leq K\mathcal{L}_{F}$. Any nonzero column
of $X$ gives a real harmonic cocycle $c$ satisfying \eqref{eq:estimate}.
Indeed, 
\[
\mu(h)=\sum_{g\in F}|c(g)(h)|^{2}\leq\sum_{g,j\in F}|X_{g,j}(h)|^{2}=\mu_{X}(h),\qquad h\in G,
\]
 so $\mathcal{L}_{\mu}\leq\mathcal{L}_{\mu_{X}}\leq K\mathcal{L}_{F}$.
By construction, $c(g)\in L(G)$ for all $g$.

Put $\psi(g)=\|c(g)\|_{2}^{2}$. Rescale $c$ so that $|F|^{-1}\sum_{h\in F}\psi(h)=1$,
and let $K$ be a constant in \eqref{eq:estimate} after rescaling.
For $x\in L(G)$ put 
\begin{equation}
J(x)=\sum_{g\in G}\psi(g)|x(g)|^{2}.\label{eq:cocycle-J}
\end{equation}
 We first choose $w$. The fourth moment estimate below will be used
to normalize the cocycle and the estimate on $J(c(w))$ will be used
to bound the weighted sum in \eqref{eq:cocycle-targets}.
\begin{lem}
\label{lem:choose-word} There is a constant $C_{*}$ such that for
every $L>0$ there is a $w\in G$ with 
\begin{equation}
\psi(w)>L,\qquad\|c(w)\|_{4}^{4}+J(c(w))\leq C_{*}\psi(w)^{2}.\label{eq:cstar-choice-w}
\end{equation}
\end{lem}

\begin{proof}
We compare the average increases of $\psi(g)^{2}$, $\|c(g)\|_{4}^{4}$
and $J(c(g))$ under right multiplication by elements of $F$. Put
\[
X_{g}=c(g)^{*}c(g)\in L(G)_{+},\qquad M=\max_{h\in F}\|c(h)\|^{2}.
\]
 Thus
\[
\tau(X_{g})=\psi(g),\qquad\|X_{g}\|_{2}^{2}=\|c(g)\|_{4}^{4}.
\]

By harmonicity and the cocycle identity, 
\[
\frac{1}{|F|}\sum_{h\in F}(X_{gh}-X_{g})=\frac{1}{|F|}\sum_{h\in F}X_{h}\leq M\,1,\qquad\frac{1}{|F|}\sum_{h\in F}\psi(gh)=\psi(g)+1,
\]
 where the second identity follows by taking traces. Since 
\[
X_{gh}-X_{g}=c(gh)^{*}gc(h)+c(h)^{*}g^{*}c(g),
\]
 we have $\|X_{gh}-X_{g}\|_{2}^{2}\leq2M(\psi(gh)+\psi(g))$. Consequently,
\begin{align}
\frac{1}{|F|}\sum_{h\in F}\big(\|X_{gh}\|_{2}^{2}-\|X_{g}\|_{2}^{2}\big) & =\frac{1}{|F|}\sum_{h\in F}\big(2\tau(X_{g}(X_{gh}-X_{g}))+\|X_{gh}-X_{g}\|_{2}^{2}\big)\nonumber \\
 & \leq2M\psi(g)+2M(2\psi(g)+1)=6M\psi(g)+2M.\label{eq:c-fourth-average}
\end{align}

By convexity,
\begin{equation}
\frac{1}{|F|}\sum_{h\in F}\big(\psi(gh)^{2}-\psi(g)^{2}\big)\geq(\psi(g)+1)^{2}-\psi(g)^{2}=2\psi(g)+1.\label{eq:psi-square-average}
\end{equation}

As in the proof of Lemma~\ref{lem:extend}, apply \eqref{eq:jones}
with $\mathcal{D}=\mathbb{C}1$, divide by $s$ and let $s\downarrow0$.
Since $(1-e^{-s\psi(g)})/s$ increases to $\psi(g)$, we get 
\[
\frac{1}{|F|}\sum_{h\in F}J(c(h))\leq\frac{K}{|F|}\sum_{h\in F}\psi(h)=K.
\]

Since $\psi(gg')\leq2\psi(g)+2\psi(g')$, the cocycle identity gives
$J(c(g))<\infty$ for all $g$. Evaluating $c(gh)=c(g)+\lambda_{g}c(h)$
at $gg'$ gives
\[
c(gh)(gg')=c(g)(gg')+c(h)(g').
\]
Thus, indexing the sums defining $J$ by $gg'$ and expanding the
square, we get
\begin{align*}
J(c(gh))-J(c(g)) & =\sum_{g'\in G}\psi(gg')|c(h)(g')|^{2}\\
 & \quad+2\sum_{g'\in G}\psi(gg')c(g)(gg')c(h)(g').
\end{align*}
For each fixed $g'$, only the factor $c(h)(g')$ in the mixed term
depends on $h$. Since $c$ is harmonic,
\[
\sum_{h\in F}c(h)(g')=0,
\]
so the mixed term vanishes on averaging over $h\in F$. We obtain
\begin{equation}
\frac{1}{|F|}\sum_{h\in F}\big(J(c(gh))-J(c(g))\big)=\frac{1}{|F|}\sum_{h\in F}\sum_{g'\in G}\psi(gg')|c(h)(g')|^{2}\leq2\psi(g)+2K.\label{eq:motion-energy}
\end{equation}

Put $C_{*}=3M+2K+1$ and $f(g)=C_{*}\psi(g)^{2}-\|c(g)\|_{4}^{4}-J(c(g))$.
Multiplying \eqref{eq:psi-square-average} by $C_{*}$ and subtracting
\eqref{eq:c-fourth-average} and \eqref{eq:motion-energy} gives 
\[
\frac{1}{|F|}\sum_{h\in F}\big(f(gh)-f(g)\big)\geq C_{*}(2\psi(g)+1)-(6M+2)\psi(g)-2M-2K\geq M.
\]
 Thus for each $g\in G$ there is an $h\in F$ such that $f(gh)\geq f(g)+M$.
Since $M\geq1$, it follows that $f$ is unbounded from above. Taking
$f(w)>C_{*}L^{2}$ gives \eqref{eq:cstar-choice-w}.
\end{proof}
For $y=c(w)/\sqrt{\psi(w)}$ we have $\tau(yy^{*})=1$. Right multiplication
of $c/\sqrt{\psi(w)}$ by $y^{*}$ would give the desired normalization
at $w$, but we only have an $L^{2}$ bound on $yy^{*}$. We replace
$yy^{*}$ by $yy^{*}(1+yy^{*})^{-1}$ and divide by its trace. We
shall use the following observation; here $\mathcal{A}_{F}$ is the
algebra introduced in Remark~\ref{rem:stability}.
\begin{lem}
\label{lem:resolvent-energy} Let $y\in L(G)$ and $H_{y}=(1+yy^{*})^{-1}$.
Then $J(H_{y})\leq J(y)$. Moreover, if $y\in\mathcal{A}_{F}$, then
$H_{y}\in\mathcal{A}_{F}$.
\end{lem}

\begin{proof}
Let $\pi$ be a unitary representation of $G$ and $\xi$ a vector
in its representation space. As in Remark~\ref{rem:stability}, put
$\zeta=\delta_{e}\otimes\xi$ and recall that
\[
p_{\xi}(x)^{2}=\|x\zeta-\zeta x\|^{2}=\sum_{g\in G}|x(g)|^{2}\|\pi(g)\xi-\xi\|^{2}.
\]
Since $(1+yy^{*})H_{y}=1$, we have
\[
[H_{y},\zeta]=-H_{y}y[y^{*},\zeta]H_{y}-H_{y}[y,\zeta]y^{*}H_{y}.
\]
Using $\|H_{y}\|\leq1$ and $\|H_{y}y\|=\|y^{*}H_{y}\|\leq1/2$, we
get
\[
p_{\xi}(H_{y})\leq\tfrac{1}{2}p_{\xi}(y^{*})+\tfrac{1}{2}p_{\xi}(y)=p_{\xi}(y).
\]
Since this holds for every $\pi$ and $\xi$, it proves the second
assertion.

For the first assertion, take $s>0$ and $\mathcal{D}=\mathbb{C}1$.
With $\pi=\rho_{s,\mathcal{D}}$ and $\xi=e_{\mathcal{D}}$ as in
the proof of Lemma~\ref{lem:jones}, we have
\[
\tfrac{1}{2}\|\pi(g)\xi-\xi\|^{2}=1-|\tau(V_{g}(s))|^{2}=1-e^{-s\psi(g)}.
\]
Thus $p_{\xi}(H_{y})\leq p_{\xi}(y)$ gives
\[
\sum_{g\in G}|H_{y}(g)|^{2}(1-e^{-s\psi(g)})\leq\sum_{g\in G}|y(g)|^{2}(1-e^{-s\psi(g)}).
\]

Dividing by $s$ and letting $s\downarrow0$, we obtain $J(H_{y})\leq J(y)$
by monotone convergence.
\end{proof}
\begin{lem}
\label{lem:normalized-motion} There is a constant $C$ such that
for every $\eta>0$ there are a real cocycle $d:G\to\ell^{2}(G,\mathbb{R})$
satisfying \eqref{eq:estimate} and a word $w\in G\setminus\{e\}$
with 
\[
\max_{g\in F}\|d(g)\|_{2}<\eta,\qquad d(w)(e)=1,
\]
 
\begin{equation}
\|d(w)\|\leq C,\qquad\sum_{g\in G}|d(w)(g)|^{2}\|d(g)\|_{2}^{2}\leq C.\label{eq:motion-two-bounds}
\end{equation}
\end{lem}

\begin{proof}
Choose $w$ as in \eqref{eq:cstar-choice-w}, with $u=\psi(w)$ sufficiently
large as specified below. Set 
\[
y=\frac{c(w)}{\sqrt{u}},\qquad H_{y}=(1+yy^{*})^{-1},\qquad m=\tau(yy^{*}H_{y}),\qquad d(g)=\frac{c(g)y^{*}H_{y}}{m\sqrt{u}}.
\]
 The element $y^{*}H_{y}$ has real coefficients and right multiplication
by it commutes with left translations. Thus $d$ is a cocycle and
is real. Writing $b=d(w)=(1-H_{y})/m$, we have $b(e)=\tau(b)=1$.

By Remark~\ref{rem:stability}, $c(g)\in\mathcal{A}_{F}$ for every
$g\in G$. In particular $y\in\mathcal{A}_{F}$, so $H_{y}\in\mathcal{A}_{F}$
by Lemma~\ref{lem:resolvent-energy}. Since $\mathcal{A}_{F}$ is
a $*$-algebra, $d(g)\in\mathcal{A}_{F}$ for every $g\in G$. It
follows that $d$ satisfies \eqref{eq:estimate} with a constant which
may depend on $w$.

For the first estimate in \eqref{eq:motion-two-bounds} write $yy^{*}=(yy^{*}H_{y})^{1/2}(yy^{*}(1+yy^{*}))^{1/2}$.
Cauchy--Schwarz gives 
\[
1=\tau(yy^{*})^{2}\leq m\big(1+\|y\|_{4}^{4}\big)\leq m(1+C_{*}).
\]
 Thus $\|b\|\leq1/m\leq1+C_{*}$. Also $\|y^{*}H_{y}\|=\|H_{y}y\|\leq1/2$,
since $\sqrt{x}/(1+x)\leq1/2$ for $x\geq0$. Hence 
\[
\|d(g)\|_{2}\leq\frac{\sqrt{\psi(g)}}{2m\sqrt{u}}.
\]
 Thus $\max_{g\in F}\|d(g)\|_{2}<\eta$ for $u$ sufficiently large.

For the second estimate in \eqref{eq:motion-two-bounds} recall that
$J(x)=\sum_{g\in G}\psi(g)|x(g)|^{2}$. Since $\psi(e)=0$ and $b=(1-H_{y})/m$,
Lemma~\ref{lem:resolvent-energy} and \eqref{eq:cstar-choice-w}
give 
\[
\sum_{g\in G}|b(g)|^{2}\|d(g)\|_{2}^{2}\leq\frac{J(b)}{4m^{2}u}=\frac{J(H_{y})}{4m^{4}u}\leq\frac{J(c(w))}{4m^{4}u^{2}}\leq\frac{C_{*}}{4m^{4}}.
\]
\end{proof}

\subsection{Summing the increments}

Let $\rho_{\varepsilon}$ and $D$ be as in Lemma~\ref{lem:block-motion}.
To estimate $\rho_{t/n}^{n}(x)$ it suffices to find an approximate
solution of the differential equation $P'(s)=D(P(s))$ with $P(0)=x$.
\begin{lem}
\label{lem:sum-increments} Let $P(s)$ be a polynomial in $s$ with
coefficients in $\mathcal{P}$. For $t>0$ put $\alpha_{n}=\rho_{t/n}^{n}$.
Then 
\[
\limsup_{n\to\infty}\|\alpha_{n}(P(0))-P(t)\|\leq\int_{0}^{t}\|D(P(s))-P'(s)\|\,ds.
\]
\end{lem}

\begin{proof}
Put $\varepsilon=t/n$. Uniformly for $s\in[0,t]$ we have 
\[
\rho_{\varepsilon}(P(s))-P(s+\varepsilon)=\varepsilon\big(D(P(s))-P'(s)\big)+o(\varepsilon),
\]
 since there are only finitely many coefficients. Telescoping and
using that $\rho_{\varepsilon}$ is isometric, we get 
\[
\|\alpha_{n}(P(0))-P(t)\|\leq\sum_{k=0}^{n-1}\|\rho_{\varepsilon}(P(k\varepsilon))-P((k+1)\varepsilon)\|.
\]
 The assertion follows by letting $n\to\infty$.
\end{proof}
We apply this estimate to $g$, $Z$ and $p(Z)$ for $p\in\mathcal{S}$,
using polynomials of degree zero, two and one respectively.
\begin{proof}[Proof of Lemma~\ref{lem:cstar-small}]
Choose $d,w$ as in Lemma~\ref{lem:normalized-motion}, with $\eta>0$
to be specified below. Let $D$ be as in Lemma~\ref{lem:block-motion}
and put $\alpha_{n}=\rho_{t/n}^{n}$. Applying Lemma~\ref{lem:sum-increments}
to the constant polynomial $P(s)=g$ gives 
\[
\limsup_{n\to\infty}\max_{g\in F}\|\alpha_{n}(g)-g\|\leq t\max_{g\in F}\|T_{g}\|\leq2\sqrt{2}\,t\eta.
\]

Since $D(Z)=-w$ and $D(w)=T_{w}$, take 
\[
P(s)=Z-sw-\frac{s^{2}}{2}T_{w,H}.
\]
 Then 
\[
D(P(s))-P'(s)=s(T_{w,H}-T_{w})-\frac{s^{2}}{2}D(T_{w,H}).
\]
 By Lemma~\ref{lem:deriv-word} and \eqref{eq:motion-two-bounds},
$\|D(T_{w,H})\|\leq C$ independently of $H,w$ and $\eta$. Hence
Lemma~\ref{lem:sum-increments} gives 
\[
\limsup_{n\to\infty}\|\alpha_{n}(Z)-P(t)\|\leq\frac{t^{2}}{2}\|T_{w,H}-T_{w}\|+\frac{Ct^{3}}{6}.
\]
Since $T_{w,H}\to T_{w}$ in norm as $H$ increases to $G$, we obtain
\[
\limsup_{n\to\infty}\left\Vert \alpha_{n}(Z)-Z+tw+\frac{t^{2}}{2}T_{w}\right\Vert \leq\frac{Ct^{3}}{6}<Ct^{3}.
\]
Thus $\alpha_{n}$ satisfies \eqref{eq:motion-second} for all sufficiently
large $n$.

Finally, let $\mathcal{S}\subset\mathcal{L}$ be the finite set of
polynomials given in the statement of the lemma. For each $p\in\mathcal{S}$
take $P(s)=p(Z)-sp(w)$. We have 
\[
\|D(p(Z))+p(w)\|+\|D(p(w))-p(T_{w})\|\leq C_{\mathcal{S}}\eta.
\]
 Indeed, for a summand $gZh^{*}$, differentiation of the middle factor
gives $-gwh^{*}$, and for $gwh^{*}$ it gives $gT_{w}h^{*}$. The
same holds with adjoints. The remaining terms are bounded using $\|D(g)\|\leq2\sqrt{2}|g|_{F}\eta$.
Since $\mathcal{S}$ is finite, $C_{\mathcal{S}}$ can be chosen independently
of $w$. Thus 
\[
\|D(P(s))-P'(s)\|\leq s\|p(T_{w})\|+C_{\mathcal{S}}\eta,\qquad0\leq s\leq t.
\]
 By Lemmas~\ref{lem:deriv-linear} and~\ref{lem:sum-increments}
and \eqref{eq:motion-two-bounds}, 
\[
\limsup_{n\to\infty}\|\alpha_{n}(p(Z))-p(Z)+tp(w)\|\leq Ct^{2}\|p(Z)\|+C_{\mathcal{S}}t\eta.
\]
 Choosing $\eta$ sufficiently small and then $n$ sufficiently large
proves the lemma with $\alpha=\alpha_{n}$.
\end{proof}

\subsection{Orthogonalizing the errors by group translations}\label{sec:circavg}

The term of $T_{w}$ indexed by $e$ is $(C_{e}-C_{e}^{*})w=Z-wZ^{*}w$.
Thus, with $B_{w}=(Z-T_{w})/2$, Lemma~\ref{lem:cstar-small} gives
\[
\alpha(Z)=-tw+\left(1-\frac{t^{2}}{2}\right)Z+t^{2}B_{w}+O(t^{3}).
\]
 The coefficient of $wZ^{*}w$ in $B_{w}$ is $1/2$. In particular,
the error $t^{2}B_{w}$ has the same order as the decrease of $t^{2}/2$
in the coefficient of $Z$. The triangle inequality would give only
$O(1)$ after $O(t^{-2})$ steps. We shall replace $Z$ by $hZk^{*}$,
$h,k\in G$, at each step so as to make the sets of indices of the
successive errors disjoint, up to errors of order $t^{3}$.

Expanding $T_{w}$ gives 
\[
2B_{w}=-\sum_{g\neq e}d(w)(g)\,gZw^{*}g^{*}w+\sum_{g\in G}d(w)(g)\,gwZ^{*}g^{*}w.
\]
 For a linear combination $X$ of the words $gZh^{*}$ and $gZ^{*}h^{*}$
write
\begin{equation}
X=\sum_{g,h\in G}\big(X_{g,h}^{+}\,gZh^{*}+X_{g,h}^{-}\,gZ^{*}h^{*}\big).\label{eq:linear-coefficients}
\end{equation}
Thus the only possibly nonzero coefficients of $B_{w}$ are
\begin{align*}
(B_{w})_{g,w^{-1}gw}^{+} & =-\tfrac{1}{2}d(w)(g)\qquad(g\ne e),\\
(B_{w})_{gw,w^{-1}g}^{-} & =\phantom{-}\tfrac{1}{2}d(w)(g)\qquad(g\in G).
\end{align*}
In each of the two coefficient matrices $(B_{w})_{g,h}^{\pm}$ there
is at most one nonzero entry in each row and each column. Moreover,
$(B_{w})_{g,h}^{+}=0$ if $g=e$ or $h=e$.

More generally, suppose that $X$ is a finite sum of the form \eqref{eq:linear-coefficients}
and that each of the matrices $(X_{g,h}^{+})$ and $(X_{g,h}^{-})$
has at most one nonzero entry in each row and each column. Then 
\begin{equation}
E_{A}(X^{*}X)=E_{A}(XX^{*})=\|X\|_{2}^{2}1,\qquad\|X\|\leq2\|X\|_{2}.\label{eq:motion-graphs}
\end{equation}
 Indeed, by freeness,
\[
E_{A}(X^{*}X)=\sum_{\varepsilon=\pm}\sum_{g,h,k\in G}\overline{X_{g,h}^{\varepsilon}}X_{g,k}^{\varepsilon}\,hk^{*}.
\]
By the condition on the rows, only the terms with $h=k$ contribute.
The condition on the columns gives the same conclusion for $E_{A}(XX^{*})$.
The norm estimate follows from \eqref{eq:rowcolumn}. Applying it
to tails gives norm convergence for square-summable coefficients.

If $X$ and $Y$ are of the form \eqref{eq:linear-coefficients},
and their coefficient matrices are supported on disjoint sets of pairs
of indices $g,h\in G$, then $X$ and $Y$ are orthogonal. Suppose
now that for each sign $\varepsilon=\pm$ the matrices $(X_{g,h}^{\varepsilon})$
and $(Y_{g,h}^{\varepsilon})$ are supported on disjoint sets of row
indices and disjoint sets of column indices. If the coefficient matrices
of $X$ and $Y$ have at most one nonzero entry in each row and each
column, then the coefficient matrices of $X+Y$ have the same property.

For $h,k\in G$ let $\beta_{h,k}$ be the automorphism defined to
be identity on $A$, $\beta_{h,k}(Z)=hZk^{*}$, and fixing the remaining
free semicircular variables. Put 
\[
\mathcal{U}_{h,k}(x)=h^{*}\beta_{h,k}(x)k.
\]
 This map is an isometry for both the $L^{2}$-norm and the operator
norm. Moreover, $\mathcal{U}_{h,k}(Z)=Z.$ If $X$ is of the form
\eqref{eq:linear-coefficients}, so is $Y=\mathcal{U}_{h,k}(X)$,
and 
\begin{align*}
Y_{h^{-1}g'h,k^{-1}h'k}^{+} & =X_{g',h'}^{+},\\
Y_{h^{-1}g'k,k^{-1}h'h}^{-} & =X_{g',h'}^{-}.
\end{align*}
Thus in each coefficient matrix the rows and columns get permuted.
\begin{lem}
\label{lem:avoid-indices} Given a finite set $E\subset G$ and $\varepsilon>0$,
there is a finite set $H\subset G$ with the following property. Suppose
that $Y$ is of the form \eqref{eq:linear-coefficients} with square-summable
coefficients. Assume that each of the matrices $(Y_{g,h}^{+})$ and
$(Y_{g,h}^{-})$ has at most one nonzero entry in each row and each
column, and that $Y_{e,g}^{+}=Y_{g,e}^{+}=0$ for all $g\in G$. Then
there exist $h,k\in H$ and a finite set $\Omega\subset(G\setminus E)\times(G\setminus E)$
such that
\[
\|\mathcal{U}_{h,k}(Y)-B\|\leq\varepsilon\|Y\|_{2},
\]
where $B$ is defined by
\[
B_{g',h'}^{\pm}=\mathbf{1}_{\Omega}(g',h')\big(\mathcal{U}_{h,k}(Y)\big)_{g',h'}^{\pm},\qquad g',h'\in G.
\]
\end{lem}

\begin{proof}
Put $E_{0}=E\setminus\{e\}$. Given $N$, choose $N$ distinct elements
$h$ so that the sets $hE_{0}h^{-1}$ are pairwise disjoint. Indeed,
since $G$ is ICC, the element of least norm in the closed convex
hull of the conjugates of $\mathbf{1}_{E_{0}}$ in $\ell^{2}(G\setminus\{e\})$
is invariant and therefore zero. Thus some conjugate of $E_{0}$ misses
any prescribed finite set, since the cardinality of the intersection
can be made less than one. This gives the assertion by induction,
the case $E_{0}=\varnothing$ being immediate.

Let $H$ be the set of these elements. Fix a nonzero coefficient $Y_{g',h'}^{+}$.
Of the $N^{2}$ pairs $(h,k)\in H^{2}$, at most $2N$ move this coefficient
to a row or column indexed by an element of $E$. Indeed, since $g',h'\ne e$,
we have $h^{-1}g'h\in E$ for at most one $h$ and $k^{-1}h'k\in E$
for at most one $k$. For a nonzero coefficient $Y_{g',h'}^{-}$ there
are at most $2N|E|$ such pairs, since for fixed $h$ each of $h^{-1}g'k$
and $k^{-1}h'h$ determines $k$.

By orthogonality, the average squared $L^{2}$ norm of the sum of
terms having an index in $E$ is at most 
\[
\frac{2(1+|E|)}{N}\|Y\|_{2}^{2}.
\]
 Choose $N\geq32(1+|E|)/\varepsilon^{2}$ and a pair $(h,k)$ for
which this bound holds. Put $X=\mathcal{U}_{h,k}(Y)$. The terms of
$X$ with at least one index in $E$ have total squared $L^{2}$ norm
at most $\varepsilon^{2}\|Y\|_{2}^{2}/16$. By square summability
we can choose a finite set $\Omega\subset(G\setminus E)\times(G\setminus E)$
so that
\[
\|X-B\|_{2}^{2}=\sum_{(g',h')\notin\Omega}\big(|X_{g',h'}^{+}|^{2}+|X_{g',h'}^{-}|^{2}\big)\leq\frac{\varepsilon^{2}}{4}\|Y\|_{2}^{2}.
\]
Since deleting entries preserves the condition on the rows and columns,
\eqref{eq:motion-graphs} gives $\|X-B\|\leq2\|X-B\|_{2}\leq\varepsilon\|Y\|_{2}$.
\end{proof}
We apply this lemma to $Y=B_{w}$. Note that $\|B_{w}\|\leq(2+\|T_{w}\|)/2$
is bounded independently of the choices in Lemma~\ref{lem:cstar-small}.

The effect of changing the circular variable on the estimate for $\alpha(Z)$
is given by 
\[
\|(\beta_{h,k}\circ\alpha\circ\beta_{h,k}^{-1})(Z)-\mathcal{U}_{h,k}(\alpha(Z))\|\leq2\big(\|\alpha(h)-h\|+\|\alpha(k)-k\|\big).
\]
 Indeed, $\beta_{h,k}^{-1}(Z)=h^{*}Zk$ and $\|Z\|=2$.
\begin{lem}
\label{lem:cstar-conjugators} For every sufficiently small $t>0$,
every $\delta>0$, every finite set $E\subset G$ and every $p\in\mathcal{L}$,
there is an automorphism $\gamma$ of $A*\mathcal{Q}$, an element
$a\in A$ and a finite linear combination $B$ of the words $gZh^{*},gZ^{*}h^{*}$
such that 
\begin{align*}
\max_{g\in F}\|\gamma(g)-g\| & <\delta,\qquad\|B\|\leq C,\\
\left\Vert \gamma(Z)-a-\left(1-\frac{t^{2}}{2}\right)Z-t^{2}B\right\Vert  & \leq Ct^{3},\\
\operatorname{dist}(\gamma(p(Z))-p(Z),A) & \leq Ct^{2}\|p(Z)\|+\delta.
\end{align*}
 Each of the matrices $(B_{g,h}^{+})$ and $(B_{g,h}^{-})$ has at
most one nonzero entry in each row and each column, and $B_{g,h}^{\pm}=0$
whenever $g\in E$ or $h\in E$. The constant $C$ is independent
of $t,\delta,E$ and $p$.
\end{lem}

\begin{proof}
Choose $H$ as in Lemma~\ref{lem:avoid-indices} with $\varepsilon=t$.
Apply Lemma~\ref{lem:cstar-small} with the finite set $\mathcal{S}=\{p_{h,k}:h,k\in H\}\subset\mathcal{L}$,
where
\[
p_{h,k}(x)=p(h^{*}xk).
\]
 Take the tolerance less than $\delta$ and small enough that $\|\alpha(h)-h\|<t^{3}/4$
for $h\in H$. This is possible since $H$ is finite and $F$ generates
$G$.

Choose $h,k\in H$, $\Omega$ and the corresponding truncation $B$
as in Lemma~\ref{lem:avoid-indices} for $Y=B_{w}$. The hypotheses
hold by the formulas for the coefficients of $B_{w}$. Write $\beta=\beta_{h,k}$
and $\gamma=\beta\circ\alpha\circ\beta^{-1}$. Since $\mathcal{U}_{h,k}$
fixes $Z$, 
\begin{align*}
\gamma(Z) & =\mathcal{U}_{h,k}(\alpha(Z))+O(t^{3})\\
 & =-th^{*}wk+\left(1-\frac{t^{2}}{2}\right)Z+t^{2}\mathcal{U}_{h,k}(B_{w})+O(t^{3})\\
 & =-th^{*}wk+\left(1-\frac{t^{2}}{2}\right)Z+t^{2}B+O(t^{3}).
\end{align*}
 This gives the assertion for $Z$ with $a=-th^{*}wk$.

Since $\beta$ fixes $A$ pointwise, $\|\gamma(g)-g\|=\|\alpha(g)-g\|$
for $g\in F$. Finally, $p_{h,k}(Z)=\beta^{-1}(p(Z))$ and $p_{h,k}(w)\in A$.
Thus \eqref{eq:motion-old} gives 
\begin{align*}
\operatorname{dist}(\gamma(p(Z))-p(Z),A) & \leq\|\alpha(p_{h,k}(Z))-p_{h,k}(Z)+tp_{h,k}(w)\|\\
 & \leq Ct^{2}\|p(Z)\|+\delta.
\end{align*}
\end{proof}

\subsection{Iteration}
\begin{lem}
\label{lem:cstar-step} For all sufficiently small $t>0$, every positive
integer $n$ and every $\delta>0$, there exist an automorphism $\Gamma$
of $A*\mathcal{Q}$ and $a\in A$ such that, with $\lambda=1-t^{2}/2$,
\[
\max_{g\in F}\|\Gamma(g)-g\|<\delta,\qquad\|\Gamma(Z)-a-\lambda^{n}Z\|\leq C(t+nt^{3})+\delta,
\]
 where $C$ is independent of $t,n$ and $\delta$.
\end{lem}

\begin{proof}
Put $\Gamma_{0}=\mathrm{id}$, $p_{0}=0$ and $X_{0}=p_{0}(Z)$. We
shall construct $\Gamma_{i}=\gamma_{i}\circ\Gamma_{i-1}$ and $X_{i}=p_{i}(Z)$
with $p_{i}\in\mathcal{L}$ so that 
\[
\|X_{i}\|\leq Ct,\qquad e_{i}=\operatorname{dist}(\Gamma_{i}(Z)-\lambda^{i}Z-X_{i},A)\leq Cit^{3}+i\delta/n.
\]

Having chosen $\Gamma_{i-1}$ and $X_{i-1}$, choose $a\in A$ so
that 
\[
\|\Gamma_{i-1}(Z)-\lambda^{i-1}Z-X_{i-1}-a\|<e_{i-1}+\delta/(3n).
\]
 Apply Lemma~\ref{lem:cstar-conjugators} to $p_{i-1}$ with $E$
the set of indices used in $B_{1},\ldots,B_{i-1}$. Denote the resulting
automorphism and linear combination by $\gamma_{i}$ and $B_{i}$.
Take the tolerance less than $\delta/(3n)$ and small enough that
$\|\gamma_{i}(a)-a\|<\delta/(3n)$. This is possible since $F$ generates
$A$ as a $C^{*}$-algebra.

Put 
\[
X_{i}=X_{i-1}+t^{2}\lambda^{i-1}B_{i}=t^{2}\sum_{j=1}^{i}\lambda^{j-1}B_{j}.
\]
 The sets of indices are pairwise disjoint, so \eqref{eq:motion-graphs}
gives 
\[
\|X_{i}\|\leq2\|X_{i}\|_{2}=2t^{2}\left(\sum_{j=1}^{i}\lambda^{2(j-1)}\|B_{j}\|_{2}^{2}\right)^{1/2}\leq\frac{Ct^{2}}{\sqrt{1-\lambda^{2}}}\leq Ct.
\]

Put
\begin{align*}
R_{i} & =\gamma_{i}\big(\Gamma_{i-1}(Z)-\lambda^{i-1}Z-X_{i-1}-a\big)\\
 & =\Gamma_{i}(Z)-\lambda^{i-1}\gamma_{i}(Z)-\gamma_{i}(X_{i-1})-\gamma_{i}(a).
\end{align*}
Since $\gamma_{i}$ is isometric, our choice of $a$ gives
\[
\|R_{i}\|=\|\Gamma_{i-1}(Z)-\lambda^{i-1}Z-X_{i-1}-a\|<e_{i-1}+\frac{\delta}{3n}.
\]
Using $X_{i}=X_{i-1}+t^{2}\lambda^{i-1}B_{i}$, we can therefore write
\begin{align*}
\Gamma_{i}(Z)-\lambda^{i}Z-X_{i}-a & =R_{i}+\big(\gamma_{i}(a)-a\big)\\
 & \quad+\lambda^{i-1}\big(\gamma_{i}(Z)-\lambda Z-t^{2}B_{i}\big)\\
 & \quad+\big(\gamma_{i}(X_{i-1})-X_{i-1}\big).
\end{align*}
Since $a\in A$, we have
\begin{align*}
e_{i} & =\operatorname{dist}\big(\Gamma_{i}(Z)-\lambda^{i}Z-X_{i},A\big)\\
 & =\operatorname{dist}\big(\Gamma_{i}(Z)-\lambda^{i}Z-X_{i}-a,A\big).
\end{align*}
Since $X_{i-1}=p_{i-1}(Z)$, Lemma~\ref{lem:cstar-conjugators} and
our choice of tolerance give
\begin{align*}
\operatorname{dist}\big(\gamma_{i}(Z)-\lambda Z-t^{2}B_{i},A\big) & \leq Ct^{3},\\
\operatorname{dist}\big(\gamma_{i}(X_{i-1})-X_{i-1},A\big) & \leq Ct^{2}\|X_{i-1}\|+\frac{\delta}{3n}.
\end{align*}
Using the triangle inequality and $0<\lambda\leq1$, we obtain 
\begin{align*}
e_{i} & \leq e_{i-1}+\frac{\delta}{3n}+\|\gamma_{i}(a)-a\|\\
 & \quad+\lambda^{i-1}\operatorname{dist}(\gamma_{i}(Z)-\lambda Z-t^{2}B_{i},A)+\operatorname{dist}(\gamma_{i}(X_{i-1})-X_{i-1},A)\\
 & \leq e_{i-1}+\delta/n+Ct^{3}+Ct^{2}\|X_{i-1}\|\leq e_{i-1}+\delta/n+Ct^{3}.
\end{align*}
 This proves the induction. Since $\operatorname{dist}(\Gamma_{n}(Z)-\lambda^{n}Z,A)\leq e_{n}+\|X_{n}\|$
and each $\gamma_{i}$ moves every $g\in F$ by less than $\delta/(3n)$,
we obtain the result by starting with $\delta/2$ in place of $\delta$
and approximating the final distance within $\delta/2$.
\end{proof}

\subsection{Conclusion of the proof of Theorem~\ref{thm:absorption}}
\begin{proof}[Proof]
For the circular variable $Z$, Lemma~\ref{lem:cstar-step} gives
\[
\operatorname{dist}(\Gamma(Z),A)\leq2(1-t^{2}/2)^{n}+C(t+nt^{3})+\delta.
\]
 Take $n=\lceil L/t^{2}\rceil$. Then $(1-t^{2}/2)^{n}\leq e^{-L/2}$
and $nt^{3}\leq Lt+t^{3}$. Choosing first $L$ large, then $t$ small
and $\delta$ small proves \eqref{eq:caap} for $Z$.

Put $Z_{j}=(S_{2j-1}+\mathrm{i}S_{2j})/\sqrt{2}$, $j\geq1$. Fix
$m\geq1$ and $\varepsilon>0$. For $1\leq j\leq m$ we can apply
the argument for $Z$ to $Z_{j}$ in the free factor
\[
B_{j}=C^{*}(A,Z_{j},Z_{m+1},Z_{m+2},\ldots)\cong A*\mathcal{Q}
\]
and extend the resulting automorphism by the identity on the other
$Z_{k}$, $1\leq k\leq m$. Since $F$ generates $A$ as a $C^{*}$-algebra,
in applying \eqref{eq:caap} to $Z_{j}$ we may enlarge $F$ by any
finite subset of $A$. We can therefore choose, in succession, automorphisms
$\gamma_{j}$ of $A*\mathcal{Q}$ and elements $a_{j}\in A$ such
that
\begin{align*}
\|\gamma_{j}(Z_{j})-a_{j}\| & <\varepsilon/m,\qquad\gamma_{j}(Z_{k})=Z_{k}\quad(1\leq k\leq m,\ k\ne j),\\
\|\gamma_{j}(x)-x\| & <\varepsilon/m\quad(x\in F\cup\{a_{1},\ldots,a_{j-1}\}).
\end{align*}

Put $\gamma=\gamma_{m}\circ\cdots\circ\gamma_{1}$. Then $\|\gamma(g)-g\|<\varepsilon$
for $g\in F$ and, since $\gamma_{1},\ldots,\gamma_{j-1}$ fix $Z_{j}$,
\[
\|\gamma(Z_{j})-a_{j}\|\leq\|\gamma_{j}(Z_{j})-a_{j}\|+\sum_{k=j+1}^{m}\|\gamma_{k}(a_{j})-a_{j}\|<\varepsilon.
\]
Given $y\in A*\mathcal{Q}$, choose a $*$-polynomial $p$ such that
$\|y-p(F,Z_{1},\ldots,Z_{m})\|<\delta/2$. For $0<\varepsilon<\delta$
sufficiently small the above estimates give $\|\gamma(y)-p(F,a_{1},\ldots,a_{m})\|<\delta$,
proving \eqref{eq:caap}.
\end{proof}
\begin{rem}
The ICC hypothesis in Theorem \ref{thm:absorption} cannot be dropped.
The group $G=\mathbb{F}_{2}\times\mathbb{Z}/2\mathbb{Z}$ has first
$L^{2}$-Betti number $1/2$ since it contains $\mathbb{F}_{2}$ as
an index $2$ subgroup but $C_{r}^{*}(G)$ has a nonscalar central
projection. On the other hand, the reduced free product $C_{r}^{*}(G)*\mathcal{Q}$
has trivial center.
\end{rem}

\section{Applications}\label{sec:applications}

Following \cite[Section~4.1]{PS}, we call two ICC groups $G,G'$
virtually $W^{*}$-equivalent if $L(G)$ is isomorphic to a subfactor
of finite index in an amplification of $L(G')$. Since strong $1$-boundedness
is invariant under amplification \cite[Proposition~1.3]{HJKT} and
under finite-index inclusions of $\mathrm{II}_{1}$ factors \cite[Theorem~5.5]{BEHY},
we obtain the following corollary of Theorem~\ref{thm:invariance}.
\begin{cor}
\label{cor:virtual} Let $G$ and $G'$ be finitely presented sofic
ICC groups. If $G$ and $G'$ are virtually $W^{*}$-equivalent, then
$\beta_{1}^{(2)}(G)=0\Longleftrightarrow\beta_{1}^{(2)}(G')=0.$
\end{cor}

We give two immediate applications.
\begin{cor}[Kleinian groups]
\label{cor:kleinian} Among finitely generated non-elementary Kleinian
groups, finite covolume is invariant under virtual $W^{*}$-equivalence.
More precisely, for such a group $G\subset\operatorname{PSL}_{2}(\mathbb{C})$
we have
\[
\operatorname{vol}(G\backslash\mathbb{H}^{3})<\infty\quad\Longleftrightarrow\quad L(G)\text{ is strongly \ensuremath{1}-bounded}.
\]
In particular, if $\Gamma\subset\operatorname{PSL}_{2}(\mathbb{C})$
is a lattice and $G\subset\Gamma$ is a finitely generated non-elementary
subgroup, then
\[
[\Gamma:G]<\infty\quad\Longleftrightarrow\quad G\text{ and }\Gamma\text{ are virtually }W^{*}\text{-equivalent}.
\]
\end{cor}

\begin{proof}
Finitely generated Kleinian groups are finitely presented and, being
linear, are residually finite and hence sofic. A non-elementary Kleinian
group is ICC, since a nontrivial element with finite conjugacy class
would have a centralizer of finite index preserving its set of fixed
points on $\partial\mathbb{H}^{3}$. By \cite[Lemma~3.8]{BR}, $G$
has finite covolume if and only if $\beta_{1}^{(2)}(G)=0$. The first
two assertions now follow from Corollary~\ref{cor:virtual} and Theorem~\ref{thm:invariance}.
For the last assertion, if $[\Gamma:G]<\infty$ then $[L(\Gamma):L(G)]=[\Gamma:G]$.
Conversely, virtual $W^{*}$-equivalence implies that $\beta_{1}^{(2)}(G)=0$,
so $G$ has finite covolume and hence must be of finite index in $\Gamma$.
\end{proof}
For example, let $M$ be a compact connected orientable hyperbolic
$3$-manifold with nonempty totally geodesic boundary and let $DM$
be its double. Since $DM$ is a closed hyperbolic $3$-manifold, \cite[Theorem~0.1]{LL}
gives
\[
\beta_{1}^{(2)}(\pi_{1}(M))=-\tfrac{1}{2}\chi(\partial M)>0,\qquad\beta_{1}^{(2)}(\pi_{1}(DM))=0.
\]
Folding $DM$ onto $M$ exhibits $\pi_{1}(M)$ as a retract of $\pi_{1}(DM)$.
The two groups are not virtually $W^{*}$-equivalent by Corollary~\ref{cor:virtual},
and Theorem~\ref{thm:main} gives $\delta_{0}(\mathbb{C}\pi_{1}(M))=1-\tfrac{1}{2}\chi(\partial M)$.
\begin{cor}[One-relator groups]
\label{cor:onerelator} Let $G=\langle x_{1},\ldots,x_{n}\mid w^{m}\rangle$,
where $n\geq2$, $m\geq1$ and $w\in\mathbb{F}_{n}$ is nontrivial
and not a proper power. Then
\[
\delta_{0}(\mathbb{C}G)=n-\frac{1}{m}.
\]
If $n=2$, then $L(G)$ is strongly $1$-bounded if and only if $G$
is torsion-free. In particular, among groups admitting a two-generator
one-relator presentation with nontrivial relator, being torsion-free
is invariant under stable $W^{*}$-equivalence and, in the ICC case,
under virtual $W^{*}$-equivalence.
\end{cor}

\begin{proof}
The abelianization of $G$ has rank at least $n-1$, so $G$ is infinite.
By \cite[Theorem~1.1]{Son}, $G$ is sofic. By \cite[Theorem~4.2]{DL},
\[
\beta_{1}^{(2)}(G)=n-1-\frac{1}{m}.
\]
The formula for $\delta_{0}$ now follows from Theorem~\ref{thm:main}.
For $n=2$ the first $L^{2}$-Betti number vanishes precisely when
$m=1$, which by the results of \cite{KMS} is equivalent to $G$
being torsion-free (in this case, strong $1$-boundedness was already
proved in \cite[Corollary~7.10]{Jrank}). The remaining assertions
follow from Theorem~\ref{thm:invariance} and Corollary~\ref{cor:virtual}.
\end{proof}
We conclude with two applications of Theorem~\ref{thm:free}. Let
$G$ be a finitely presented ICC group with $\beta_{1}^{(2)}(G)>0$
and put $A=C_{r}^{*}(G)$.
\begin{cor}[Selflessness]
\label{cor:selfless} The algebra $A$ is completely selfless. In
particular, it has stable rank one and strict comparison of positive
elements.
\end{cor}

\begin{proof}
The point is that Theorem~\ref{thm:free} supplies a copy of $\mathcal{Q}$
in the norm ultrapower of $A$ free from $A$ itself. Indeed, let
$\varphi_{n}:A\to A*\mathcal{Q}$ be the isomorphisms of that theorem
and put $\theta_{n}=\varphi_{n}^{-1}$. For $a\in A$ we have
\[
\|\theta_{n}(a)-a\|=\|a-\varphi_{n}(a)\|\longrightarrow0.
\]
Thus for any free ultrafilter $\omega$ on $\mathbb{N}$ the trace-preserving
embedding into the norm ultrapower
\[
\theta:A*\mathcal{Q}\longrightarrow\prod_{\omega}A,\qquad x\longmapsto(\theta_{n}(x))_{\omega},
\]
restricts to the diagonal embedding of $A$. It follows that $\theta(\mathcal{Q})$
is free from the diagonal copy of $A$. This proves selflessness directly,
without appealing to a general result on selflessness of free products.
Moreover, for every $C^{*}$-algebra $B$ the maps $\theta_{n}\otimes\mathrm{id}_{B}$
are isometric for the minimal tensor norm. Thus the inclusion $A\subset A*\mathcal{Q}$
is completely existential, proving complete selflessness in the sense
of \cite[Section~6]{Ozawa}. The remaining assertions follow from
\cite[Theorem~3.1(ii)]{Robert}.
\end{proof}
If $G$ virtually surjects onto $\mathbb{Z}$, in particular if $G$
is residually finite, complete selflessness also follows from the
results of Osin \cite{Osin} and Ozawa \cite[Theorem~14 and Proposition~15]{Ozawa}.

Kunnawalkam Elayavalli \cite[Conjecture~0.1]{KE} asks whether every
selfless $C^{*}$-algebra admits a selfless inclusion of the Jiang--Su
algebra $\mathcal{Z}$. In our case we can take this copy to be freely
complemented.
\begin{cor}[The Jiang--Su algebra]
\label{cor:jiangsu} There is a trace-preserving isomorphism $A\cong\mathcal{Z}*A$.
Under this identification the inclusion $\mathcal{Z}\subset A$ is
selfless. In particular, every intermediate $C^{*}$-algebra is selfless.
\end{cor}

\begin{proof}
As shown in \cite[Section~5]{Semicirc} using the result of Hirshberg
and Phillips \cite[Theorem~3.1]{HP}, $\mathcal{Q}$ is the reduced
free product of countably many copies of $\mathcal{Z}$. Splitting
off the first copy and applying Theorem~\ref{thm:free} twice, we
get
\[
A\cong\mathcal{Q}*A\cong\mathcal{Z}*(\mathcal{Q}*A)\cong\mathcal{Z}*A.
\]
 Since $\mathcal{Z}$ is selfless \cite[Theorem~5.2(i)]{Robert},
the inclusion $\mathcal{Z}\subset\mathcal{Z}*A$ is selfless by \cite[Theorem~2.5(ii)]{HKEPR}.
Part (i) of the same theorem gives the last assertion.
\end{proof}
The weak closure of this copy of $\mathcal{Z}$ is a coarse hyperfinite
subfactor $R\subset L(G)$. Indeed, the reduced word decomposition
of $R*L(G)$ exhibits $L^{2}(R*L(G))\ominus L^{2}(R)$ as a direct
sum of copies of the coarse $R$-bimodule $L^{2}(R)\otimes L^{2}(R)$.

\end{document}